\documentclass[11pt,a4paper,reqno]{amsart}
\usepackage[T1]{fontenc}
\usepackage{lmodern}
\usepackage{mathrsfs}
\usepackage{booktabs}
\usepackage[width=155mm,top=28mm,bottom=28mm,headheight=14pt,headsep=7mm]{geometry}
\usepackage{amsmath,amssymb,mathtools}
\usepackage[protrusion=true,expansion=false]{microtype}
\usepackage{xcolor}
\definecolor{crossref}{RGB}{19,59,94}
\usepackage[unicode,bookmarksnumbered=true,colorlinks=true,linkcolor=crossref,
 citecolor=crossref,urlcolor=crossref,pdfdisplaydoctitle=true,
 pdftitle={Chen's conjecture for surfaces in Euclidean space},
 pdfsubject={Biharmonic isometric immersions of surfaces in arbitrary finite codimension},
 pdfkeywords={biharmonic immersion, minimal surface, Chen's conjecture, differential algebra}]{hyperref}
\usepackage{bookmark}

\author{Zihao Wang}
\address{School of Mathematical Sciences, Fudan University, Shanghai 200433, China}
\email{wangzh25@m.fudan.edu.cn}
\title[Chen's conjecture for surfaces]{Chen's conjecture for surfaces in Euclidean space}
\date{}

\numberwithin{equation}{section}
\newtheorem{theorem}{Theorem}[section]
\newtheorem{lemma}[theorem]{Lemma}
\newtheorem{proposition}[theorem]{Proposition}
\theoremstyle{definition}
\newtheorem{definition}[theorem]{Definition}
\theoremstyle{remark}
\newtheorem{remark}[theorem]{Remark}
\newcommand{\C}{\mathbb C}
\newcommand{\R}{\mathbb R}
\newcommand{\Q}{\mathbb Q}
\newcommand{\Z}{\mathbb Z}
\DeclareMathOperator{\tr}{tr}
\DeclareMathOperator{\Frac}{Frac}
\DeclareMathOperator{\ord}{ord}
\DeclareMathOperator{\Span}{span}
\DeclareMathOperator{\Mat}{Mat}
\DeclareMathOperator{\ad}{ad}
\newcommand{\arxiv}[1]{\href{https://arxiv.org/abs/#1}{arXiv:#1}}
\newcommand{\doi}[1]{\href{https://doi.org/#1}{doi:\nolinkurl{#1}}}
\hypersetup{bookmarksdepth=2}
\allowdisplaybreaks[2]

\begin{document}

\begin{abstract}
We prove that a smooth biharmonic isometric immersion of a surface
into a finite-dimensional Euclidean space is minimal. The proof
is local. In isothermal coordinates we complexify the derivative
of the immersion and study its separation rank. A specialization
in one variable, followed by conjugate specialization in the other,
shows that finite rank forces minimality. To prove finiteness, we
construct a differential system and bound the poles of the
coefficients of all iterated derivatives in one direction.
At a moving divisor the normality and metric identities determine
the only possible singular leading term. Two residue equations
force an exterior-product identity incompatible with the Euclidean
inner product. At a fixed divisor the remaining estimate follows
from a regular singular system and its residue endomorphism.
\end{abstract}
\maketitle
\tableofcontents

\section{Introduction and main theorem}\label{intro}

Chen's conjecture asks whether every biharmonic submanifold of a
Euclidean space is minimal \cite{Survey,CI}. For an isometric
immersion of a surface the equation has a useful local feature.
In any isothermal coordinate, the components of the mean curvature
vector of a biharmonic immersion are ordinary harmonic functions of
two real variables. The difficulty is to determine which such
vectors can occur as the mean curvature of the immersion that
defines the metric.

We use the convention \(\Delta_g=\operatorname{div}_g\nabla_g\)
and apply \(\Delta_g\) to each Euclidean component. With the
normalization \(H=\tfrac12\tr_g\mathrm{II}\) of the mean curvature
vector, one has \(\Delta_gX=2H\). Our result concerns surfaces
of arbitrary finite codimension.

\begin{theorem}\label{main}
Let \(X\colon(\Sigma^2,g)\to\R^N\) be a smooth isometric immersion
of a Riemannian surface, where \(2\le N<\infty\). Then
\[
                \Delta_g^2 X\equiv0
                  \quad\Longrightarrow\quad
                \Delta_g X\equiv0.
\]
Equivalently, if \(\Delta_g H=0\), then \(H\equiv0\).
\end{theorem}

\subsection{Previous results and scope}

Chen and Jiang independently established the assertion for surfaces
in \(\R^3\) \cite{Survey}. The hypersurface results of
Wang \cite[Corollary~1.5]{Wang} and Fu, Hong and Yang \cite{FHYhyp}
allow arbitrary source dimension in nonpositive space forms. For
a Euclidean surface the hypersurface condition fixes \(N=3\).
In arbitrary codimension, Akutagawa and Maeta \cite{AM} proved
minimality for complete, properly immersed submanifolds.

Several local results in higher codimension concern the normal
connection \(\nabla^\perp\). Chen \cite[Theorem~1]{Chen19} excluded
nonminimal biharmonic surfaces in Euclidean space under the condition
\(\nabla^\perp(H/|H|)=0\) where \(H\ne0\). Fu, Hong and Yang
\cite[Theorems~1.1 and~1.2]{FHY} treated this condition in
arbitrary dimension and codimension in nonpositive space forms.
They also proved minimality for surfaces with flat normal bundle
in four-dimensional nonpositive space forms. Maeta established
minimality for simple rotational surfaces in \(\R^4\)
\cite[Theorem~1.1]{Maeta} and for Wintgen ideal surfaces of
codimension one or two in nonpositive space forms
\cite[Theorem~1.1(1)]{MaetaWI}.

Theorem~\ref{main} fixes the source dimension at two and allows
every finite \(N\ge2\). For \(N\ge4\) the result imposes no condition
on the normal connection, the curvature ellipse or symmetries of
the immersion. The argument is local. If \(H(p)\ne0\), we work on
an isothermal disc \(U\ni p\) where \(|H|>0\). It suffices to prove
that \(H\) vanishes on a nonempty subdisc. Thus completeness,
properness and orientability are unnecessary.

\subsection{Contributions and reduction to separation rank}

Our proof has two main ingredients. We show that finite separation
rank of the complex derivative forces minimality, and we derive
this rank condition from uniform pole bounds for the immersion
equations. We describe the two steps separately.

On \(U\) write \(H=A(z)+\overline{A(z)}\), with \(A\) holomorphic.
Normality gives a linear equation for \(X_z\) in the
\(\bar z\)-direction. By Lemma~\ref{geo:analytic}, \(X_z\) has a
holomorphic extension \(Z(z,w)\) with independent variables \(z,w\)
and \(Z(z,\bar z)=X_z(z)\). We ask whether \(Z\) admits a local decomposition of the form
\[
 Z(z,w)=\sum_{\ell=1}^{m} f_\ell(z)g_\ell(w),
 \qquad f_\ell\colon U\to\C^N,\quad g_\ell\colon U^*\to\C,
 \qquad U^*=\{\bar z:z\in U\},
\]
where the factors are holomorphic, after restriction if necessary.
The least such \(m\) is the separation rank of \(X_z\), taken to be
infinite if no finite sum exists. This condition concerns products of
one-variable functions. The classical finite-type condition on an
immersion concerns a finite spectral decomposition of its position
vector for \(\Delta_g\) \cite{Survey}.

Let \(\mathcal K_z,\mathcal K_w\) be the fields of one-variable
meromorphic germs at the corresponding centers. Set
\[
 d_w(Z)=\dim_{\mathcal K_w}
     \Span_{\mathcal K_w}\{\partial_w^j Z:j\ge0\}.
\]
For a biharmonic immersion the two steps of the reduction are
\begin{equation}\label{intro:plan}
 \begin{aligned}
 r_{\mathrm{sep}}(X_z)&=d_w(Z)
     &&\text{(Proposition~\ref{rank:test})},\\
 r_{\mathrm{sep}}(X_z)<\infty&\ \Longrightarrow\ H=0
     &&\text{(Proposition~\ref{den:finite})}.
 \end{aligned}
\end{equation}
The equality in \eqref{intro:plan} is a rank criterion for
holomorphic maps. The implication uses the immersion equations. Its proof
specializes one factor to compare pole orders while retaining
differentiation in the other variable. A conjugate specialization
then gives a strictly positive coefficient and rules out the
cancellation that would otherwise be possible for a complex
bilinear pairing.

\subsection{From a finite differential system to separation}

The main task is to prove \(d_w(Z)<\infty\) on a subdisc.
Sections~\ref{diff} and~\ref{orbit} first give a column \(h\) of
\(r\) germs and matrices \(P_j\) such that
\[
 K=\Frac(\mathcal K_z\otimes_\C\mathcal K_w),\qquad
 \partial_w^jZ=P_jh,\qquad P_j\in K^{N\times r}\quad(j\ge0).
\]
Finite dimension over \(K\) need not imply finite dimension over
\(\mathcal K_w\). For
\(f=e^{w/z}\) near a point with \(z\ne0\), the derivatives
\(\partial_w^jf=z^{-j}f\) span a line over \(K\), while the
coefficients \(z^{-j}\) are linearly independent over \(\mathcal K_w\).
We prove that the immersion equations place the entries of all
\(P_j\) in a single finite-dimensional \(\mathcal K_w\)-space
(Proposition~\ref{den:separation}).

Section~\ref{form:divisors} reduces this assertion to bounds on pole
orders uniform in \(j\). At fixed prime divisors and at infinity,
Section~\ref{fixed:section} obtains the bounds by analyzing the
exceptional branches and their residue endomorphisms. At a moving
divisor we construct transverse expansions for every residue root
and choose independent solution columns, each satisfying the
quadratic identities of the immersion
(Sections~\ref{move:tay} and~\ref{form:solutions}). A linear
combination of solutions need not retain these identities.

To exclude poles at a moving divisor, we integrate in the two
coordinate directions separately. This produces a mixed moment
in the metric equation. Its sign, the arithmetic estimate of
Appendix~\ref{appendix:integer} and the normality equations force
any pole of the transformed metric coefficient \(\lambda\)
to have order \(d+2\), where \(d\) is the order of vanishing of
the squared chord of \(A\) along the diagonal
(Sections~\ref{mom:two} and~\ref{mom:critical}). Proposition~\ref{res:critical}
also determines the leading coefficient of this putative pole.

In Section~\ref{mom:res} we remove logarithms by averaging, retaining two
specified coefficients. We use only homogeneous linear equations for
the averaged column. The two endpoint residues yield a common scalar
differential equation (Lemma~\ref{res:common}) and hence constant exterior
products. The final quadratic pairing comes from the original chord
identities and complex conjugation. Over the original complex constants
it contradicts positivity. This proves
Proposition~\ref{mom:ordinary} for the original columns.
Section~\ref{den:section} converts their regularity into the uniform
bounds and completes the proof. Appendix~\ref{appendix:formal}
supplies the formal solutions with the two commuting derivations.

\subsection{Conventions}
All fields have characteristic zero. Unless otherwise specified,
vectors are columns, \(M^{\mathsf T}\) denotes the transpose of a
matrix, and conjugation acts entrywise. For \(V,W\in\C^N\) put
\[
        V\cdot W=V^{\mathsf T}W=\sum_{\alpha=1}^N V_\alpha W_\alpha,
        \qquad V^2=V\cdot V,\qquad |V|^2=V\cdot\overline V .
\]
We extend the bilinear pairing to arbitrary coefficient fields
containing \(\C\). Positivity is used only over the original complex
numbers. Write \(\Z_{\ge0}=\{0,1,\ldots\}\), and let
\([t^\nu]f\) denote the coefficient of \(t^\nu\), with any logarithmic
dependence retained. For a nonzero Laurent or Puiseux series set
\[
 \ord_t f=\min\{\nu:[t^\nu]f\ne0\},\qquad
 \operatorname{lc}_t(f)=[t^{\ord_t f}]f,\qquad
 \ord_t0=+\infty .
\]
For a polynomial \(p\) in \(\ell=\log t\),
\(\operatorname{lc}(p)\) means its leading coefficient in \(\ell\).
The ordering for general exponents is specified in
Sections~\ref{form:solutions} and~\ref{mom:two}.

\subsection{Notation used across sections}
The following table records the objects that enter more than one
part of the proof. For a vector field we use a subscript \(z\)
or \(w\) for a derivative and a numerical index for a component.
In Sections~\ref{move:tay}--\ref{mom:res}, \(A,B,Z,G,\lambda\)
denote the transformed fields specified in Section~\ref{move:tay}.
The star in \(P^*\) always acts before applying the Taylor embedding.

\begin{center}
\small
\renewcommand{\arraystretch}{1.17}
\begin{tabular}{@{}llr@{}}
\toprule
Symbol & Meaning & Section\\
\midrule
\(Z,G\) & Complexifications of \(X_z,X_{\bar z}\) & \ref{geo}\\
\(A,B\) & Holomorphic summands of \(H=A(z)+B(w)\) & \ref{geo}\\
\(s,\lambda\) & \(H\cdot H,\ Z\cdot G\) & \ref{geo}\\
\(d\) & Order of the squared chord of \(A\) & \ref{geo}\\
\(K,\mathcal M\) & Fraction field of separated germs and full germ field & \ref{geo}\\
\(d_w(Z)\) & Dimension of the derivative space over \(\mathcal K_w\) & \ref{geo}\\
\([f],\mathcal A\) & Mixed derivative space and ring of differentially finite germs & \ref{diff}\\
\(h,T,c\) & Basis column, fundamental matrix and initial value in \(h=Tc\) & \ref{orbit}\\
\(\Gamma_{\R}c\) & Real orbit of the initial column & \ref{orbit}\\
\(P_j\) & Coefficient matrix in \(\partial_w^jZ=P_jh\) & \ref{form:divisors}\\
\(F,E\) & Rational function field and finite extension \(E=F(\theta)\) & \ref{form:divisors}\\
\(\mathcal P,\mathscr U\) & Possible finite poles and all power-basis coordinates & \ref{form:divisors}\\
\(x,t\) & Midpoint \((\xi+\nu)/2\) and difference \(\nu-\xi\) & \ref{move:tay}\\
\(D,\ell\) & Extended coefficient field and formal logarithm of \(t\) & \ref{form:solutions}\\
\(\mathscr A,L_a\) & Parameters and coefficients of \(t^{-a-1}\) in \(\lambda\) & \ref{mom:two}\\
\(C,L\) & Leading coefficients of \(s,\lambda\) in the singular case & \ref{mom:critical}\\
\bottomrule
\end{tabular}
\end{center}

\section{Local equations and the separation rank}\label{geo}

\subsection{The mean curvature equation}
Let \(\nabla\) be the Levi-Civita connection of \(g\) and let
\(\nabla^0\) be the flat connection on \(X^*T\R^N\). The
normal space at \(x\) is \((dX_x(T_x\Sigma))^\perp\).

\begin{definition}
For tangent fields \(U,V\), the second fundamental form and the
mean curvature vector of \(X\) are
\[
 \mathrm{II}(U,V)=\nabla^0_U(dX(V))-dX(\nabla_U V),\qquad
 H=\tfrac12\tr_g\mathrm{II}.
\]
The immersion is \emph{minimal} if \(H=0\) and \emph{biharmonic}
if \(\Delta_g^2 X=0\).
\end{definition}

The tangential projection of \(\nabla^0\) induces a metric,
torsion-free connection, hence equals \(\nabla\) under \(dX\).
Thus \(\mathrm{II}(U,V)\) is normal. In an orthonormal frame
\((e_1,e_2)\), the componentwise Laplacian satisfies
\begin{equation}\label{geo:trace}
 \Delta_g X=\sum_{i=1}^2
  \bigl(\nabla^0_{e_i}(dX(e_i))-dX(\nabla_{e_i}e_i)\bigr)=2H,
 \qquad \Delta_g^2 X=2\Delta_g H.
\end{equation}

Assume \(\Delta_g H=0\) and choose an isothermal disc \(U\)
on which \(H\ne0\). Write \(z=x+iy\) and
\[
 g=e^{2\omega}(dx^2+dy^2),\quad
 \partial_z=\tfrac12(\partial_x-i\partial_y),\quad
 \partial_{\bar z}=\tfrac12(\partial_x+i\partial_y),\quad
 \Delta_g=4e^{-2\omega}\partial_z\partial_{\bar z}.
\]
Since \(\partial_{\bar z}H_z=0\), for a base point \(z_0\in U\)
the formula
\[
 A(z)=\tfrac12H(z_0)+\int_{z_0}^{z}H_z(\xi)\,d\xi
\]
defines a holomorphic vector independent of the path in \(U\).
The real vector \(H-A-\bar A\) has zero \(z\)-derivative and
vanishes at \(z_0\), whence \(H=A+\bar A\).

Put \(Z=X_z\). The equalities \(X_x^2=X_y^2=e^{2\omega}\)
and \(X_x\cdot X_y=0\) give
\[
 4Z^2=X_x^2-X_y^2-2iX_x\cdot X_y=0,\qquad
 \lambda:=Z\cdot\bar Z=\tfrac14(X_x^2+X_y^2)=\tfrac12e^{2\omega}.
\]
By \eqref{geo:trace} and normality, \(Z_{\bar z}=\lambda H\)
and \(Z\cdot H=0\). Differentiating the latter identity yields
\[
 0=\partial_{\bar z}(Z\cdot H)=\lambda H^2+Z\cdot H_{\bar z}.
\]
Here \(H^2=|H|^2>0\), so \(H_{\bar z}=\overline{A'}\) cannot
vanish. In particular \(A\) is nonconstant. Eliminating \(\lambda\)
gives
\begin{equation}\label{linear}
 Z_{\bar z}=-\frac{H H_{\bar z}^{\mathsf T}}{H^2}Z .
\end{equation}

\subsection{Complexification}
Set \(U^*=\{\bar z:z\in U\}\) and
\(\Delta_U=\{(z,\bar z):z\in U\}\subset U\times U^*\).
We call \(\Delta_U\) the real slice.
\begin{lemma}\label{geo:analytic}
The field \(Z\) is real analytic. Near each point \((z_0,\bar z_0)\)
of the real slice it extends uniquely to a holomorphic germ in
independent variables \(z,w\).
\end{lemma}
\begin{proof}
The matrix in \eqref{linear} is real analytic. Denote its holomorphic
extension by \(M(z,w)\) and solve
\[
 T_w=MT,\qquad T(z,\bar z_0)=I_N .
\]
Holomorphic dependence on \(z\) gives an invertible holomorphic matrix
on a sufficiently small bidisc. On \(w=\bar z\), the smooth vector
\(T^{-1}Z\) has zero \(\bar z\)-derivative. It is therefore a
holomorphic function \(a(z)\), so \(T(z,w)a(z)\) is the required
extension. For uniqueness, the complex linear change of coordinates
\((z,w)\mapsto((z+w)/2,(z-w)/(2i))\) takes the real slice to the
real plane. The one-variable identity theorem applied successively
in these coordinates proves the assertion.
\end{proof}

Shrink \(U\) so that the extension is defined on \(U\times U^*\).
For a holomorphic or meromorphic function there define
\[
 f^*(z,w)=\overline{f(\bar w,\bar z)},\qquad
 (\partial_z f)^*=\partial_w f^*,\qquad
 (\partial_w f)^*=\partial_z f^*.
\]
Use the same letters for the extended fields, and put
\(B(w)=A^*(w)\), \(G=Z^*\), \(s=H^2\) and \(\lambda=Z\cdot G\).
By uniqueness in Lemma~\ref{geo:analytic}, the equations on
\(\Delta_U\) and their conjugates give
\begin{equation}\label{geom:eq}
 \begin{gathered}
 H=A(z)+B(w),\qquad Z_w=G_z=\lambda H,\qquad \lambda=Z\cdot G,\\
 Z^2=G^2=Z\cdot H=G\cdot H=0,\qquad
 B'\cdot Z=A'\cdot G=-s\lambda .
 \end{gathered}
\end{equation}
Primes on one-variable functions denote ordinary derivatives. Both
\(s\) and \(\lambda\) are positive on the real slice, so we may
shrink the bidisc to ensure that neither vanishes.

\subsection{Normalization of the squared chord}
\begin{definition}
The \emph{chord order} of \(A\) is
\[
 d=\min\{j\ge2:[u^j]C_A(z,u)\not\equiv0\},\qquad
 C_A(z,u)=(A(z+u)-A(z))^2 ,
\]
where the coefficient is a holomorphic function of \(z\)
and \(\min\varnothing=\infty\).
\end{definition}

The value \(d=\infty\) can occur for a nonconstant curve because
the pairing is bilinear. In this case \(C_B\equiv0\) as well,
and we retain the given coordinate.

Suppose \(d<\infty\), and write \(D_A(z)\) for the leading coefficient.
Then \(d\ge2\), and \(C_A(z,u)=C_A(z+u,-u)\) implies
\(D_A(z)=(-1)^dD_A(z)\). Thus \(d\) is even. On a smaller disc where
\(D_A\ne0\), choose a holomorphic root and a coordinate \(\zeta\)
with \(d\zeta=D_A(z)^{1/d}\,dz\). The new leading coefficient is
\(D_A(z)(dz/d\zeta)^d\), since all terms of lower order vanish.
Relabelling \(\zeta\) and its conjugate coordinate as \(z,w\), we obtain
\begin{equation}\label{chords}
 \begin{aligned}
 (A(z+u)-A(z))^2&=u^d+O(u^{d+1}),\\
 (B(w+u)-B(w))^2&=u^d+O(u^{d+1}).
 \end{aligned}
\end{equation}
We use \(Z,G,\lambda\) in the new coordinate, so \eqref{geom:eq}
continues to hold.

\subsection{Meromorphic germs}
Fix \(w_0=\bar z_0\). For a point \(a\), denote the local ring
of holomorphic germs at \(a\) by \(\mathcal O_a\). Define
\[
 \begin{gathered}
 \mathcal K_z=\Frac\mathcal O_{z_0},\qquad
 \mathcal K_w=\Frac\mathcal O_{w_0},\qquad
 \mathcal M=\Frac\mathcal O_{(z_0,w_0)},\\
 \mathcal R=\mathcal K_z\otimes_\C\mathcal K_w,\qquad
 f\otimes g\longmapsto f(z)g(w)\in\mathcal M .
 \end{gathered}
\]
The following lemma allows us to put \(K=\Frac\mathcal R\).
\begin{lemma}\label{geo:germs}
Multiplication embeds \(\mathcal R\) in \(\mathcal M\).
The field \(K\subset\mathcal M\) is stable under both derivations
and under \( * \). In each of \(K,\mathcal M\) the field of
\(\partial_w\)-constants is \(\mathcal K_z\), and the field of joint
constants is \(\C\).
\end{lemma}
\begin{proof}
Write a tensor as \(\sum_i f_i\otimes g_i\) with the \(g_i\)
linearly independent over \(\C\). The vectors \((g_i(w))_i\) at
common regular points span the full coordinate space, since a
linear functional annihilating all of them would give a relation
of germs. Evaluating at points giving a basis shows that
\(\sum_i f_i(z)g_i(w)=0\) forces all \(f_i=0\). Stability follows
from the product and quotient rules and the exchange of the two
factors by \( * \).

Expansion in \(w-\bar z_0\) embeds \(\mathcal M\) into
\(\mathcal K_z((w-\bar z_0))\) compatibly with \(\partial_w\).
Indeed, expand the holomorphic numerator and denominator separately.
The first nonzero coefficient of the denominator is invertible in
\(\mathcal K_z\), even if it vanishes at \(z_0\). A Laurent series
annihilated by \(\partial_w\) has only its constant term. Taking
\(\partial_z\)-constants in \(\mathcal K_z\) now gives \(\C\).
\end{proof}

All germ fields depend on the choice of center. When changing the
center we continue a finite list of representatives and identities
on a common domain and form the germ fields anew. A finite list of
nonzero meromorphic germs can simultaneously be made regular and
nonvanishing at a nearby real-slice point. Indeed, the product of
their holomorphic numerators and denominators cannot vanish on an
open subset of the real slice by the uniqueness argument in
Lemma~\ref{geo:analytic}.

\subsection{Three descriptions of separation rank}
\begin{definition}\label{intro:rank}
For \(Y\colon U\to\C^N\), its \emph{separation rank}
\(r_{\mathrm{sep}}(Y)\) is the least \(m\in\Z_{\ge0}\) for which
there are holomorphic maps \(f_\ell\colon U\to\C^N\) and
\(v_\ell\colon U\to\C\), \(1\le\ell\le m\), such that
\begin{equation}\label{sep:def}
             Y(z)=\sum_{\ell=1}^m f_\ell(z)\overline{v_\ell(z)}
             \qquad (z\in U).
\end{equation}
The empty sum represents zero. If there is no such \(m\), the
rank is infinite.
\end{definition}

For \(Y=X_z\), a holomorphic coordinate change \(z=z(\zeta)\)
multiplies the first factors by \(dz/d\zeta\) after composition.
The inverse change gives equality of the two ranks on corresponding
domains. Restricting the disc always preserves finiteness.

Chen, Feng, Li, Singer and Watt \cite[Corollary~21]{CFL_SW}
characterize separability of a scalar differential operator with
rational coefficients in terms of its solution space. Here the
object is a single vector-valued holomorphic map. The following
criterion also determines the minimum number of separated terms.

\begin{proposition}\label{rank:test}
Let \(Z\colon U\times U^*\to\C^N\) be holomorphic and put
\(Y(z)=Z(z,\bar z)\). Define the slice space and the derivative
space by
\[
 \begin{aligned}
 \mathscr S(Z)&=\Span_\C\{Z_\alpha(a,\cdot):a\in U,\ 1\le\alpha\le N\}
                          \subset\mathcal O(U^*),\\
 \mathscr D_w(Z)&=\Span_{\mathcal K_w}\{\partial_w^jZ:j\ge0\}
                          \subset\mathcal M^N .
 \end{aligned}
\]
Here \(\mathcal O(U^*)\) denotes the space of holomorphic functions
on \(U^*\). At any real-slice center one has
\begin{equation}\label{rank:formula}
 r_{\mathrm{sep}}(Y)=\dim_\C\mathscr S(Z)
                   =\dim_{\mathcal K_w}\mathscr D_w(Z)=:d_w(Z),
\end{equation}
where all infinite dimensions are denoted by \(\infty\).
\end{proposition}
\begin{proof}
By uniqueness on the real slice, \eqref{sep:def} is equivalent to
\[
 Z(z,w)=\sum_{\ell=1}^m f_\ell(z)g_\ell(w),\qquad
 g_\ell(w)=\overline{v_\ell(\bar w)}.
\]
In such a representation the \(g_\ell\) span a space containing
all scalar slices, and the \(f_\ell\) span over \(\mathcal K_w\)
a space containing all \(\partial_w^j Z\). Both dimensions are
therefore bounded above by \(r_{\mathrm{sep}}(Y)\).

If \(s_1=\dim_\C\mathscr S(Z)<\infty\), choose a basis
\(g_1,\ldots,g_{s_1}\) of this space. The evaluation vectors
\((g_\ell(w))_{\ell=1}^{s_1}\) span \(\C^{s_1}\) by linear
independence. Hence there exist \(w_i\in U^*\) such that the
matrix \(T=(g_\ell(w_i))_{i,\ell=1}^{s_1}\) is invertible.
For each \(\alpha\) the unique slice coefficients are given by
\[
 (f_{\ell,\alpha}(z))_{\ell=1}^{s_1}
      =T^{-1}(Z_\alpha(z,w_i))_{i=1}^{s_1}.
\]
They are holomorphic in \(z\), giving \(r_{\mathrm{sep}}(Y)\le s_1\).

Finally suppose \(d_w(Z)<\infty\). If \(Z\ne0\), take the first
dependence of consecutive derivatives over \(\mathcal K_w\)
and divide by its leading coefficient. This gives
\[
 \partial_w^q Z+\sum_{i=0}^{q-1}b_i(w)\partial_w^i Z=0,\qquad
 b_i\in\mathcal K_w,\qquad 1\le q\le d_w(Z).
\]
On a small open disc \(V\subset U^*\) avoiding all poles, the
germ identity holds for \(z\) near \(z_0\), hence for every
\(z\in U\) by holomorphic continuation. Every element of
\(\mathscr S(Z)\) solves this scalar equation on \(V\).
For \(w_1\in V\), the map
\[
 \mathscr S(Z)\longrightarrow\C^q,\qquad
 g\longmapsto (g(w_1),g'(w_1),\ldots,g^{(q-1)}(w_1))
\]
is injective by uniqueness for the ordinary differential equation
on \(V\) and the identity theorem on \(U^*\). Thus \(s_1\le q\).
For \(Z=0\) all three numbers vanish. Combining these implications
proves \eqref{rank:formula}, including the infinite case.
\end{proof}

\section{Minimality under finite separation rank}\label{den:last}

We first isolate the consequence of separation that will be used at
the end of the proof. Only the identities in Section~\ref{geo} and
the real structure of the immersion are needed in this section.

\begin{proposition}\label{den:finite}
Let \(X\colon U\to\R^N\) be a biharmonic isometric immersion of a
surface patch with conformal coordinate \(z\). If \(X_z\) has finite
separation rank in the sense of Definition~\ref{intro:rank}, then
\(H\equiv0\) on \(U\).
\end{proposition}

\subsection{Specialization of one factor}
We will construct a pole of one component of \(A\) while keeping a
prescribed element of the coefficient algebra nonzero. We use the
Newton--Puiseux theorem in the following form. If \(L\) is an
algebraically closed field of characteristic zero, then
\(\bigcup_{q\ge1} L((T^{1/q}))\) is an algebraic closure of \(L((T))\).

\begin{lemma}\label{sp:pole}
Let \(\mathcal U\) be a finitely generated integral \(\C\)-algebra,
\(a\in\mathcal U\setminus\C\), and \(0\ne g\in\mathcal U\).
There are an integer \(e\ge1\) and a \(\C\)-algebra homomorphism
\[
 \rho\colon\mathcal U[g^{-1}]\longrightarrow\C((t)),
 \qquad \rho(a)=t^{-e}.
\]
\end{lemma}
\begin{proof}
Since \(\C\) is algebraically closed, \(a\) is transcendental over
\(\C\). Complete \(a_1=a\) to a transcendence basis
\(\mathbf a=(a_1,\ldots,a_q)\) of \(\Frac\mathcal U\).
Choose a primitive element \(\beta\) for the finite separable
extension of \(\C(\mathbf a)\), and let \(Q\) be its monic minimal
polynomial. Clear the denominators of the coefficients of \(Q\)
and of the coordinates of a finite set of algebra generators of
\(\mathcal U[g^{-1}]\) in the power basis of \(\beta\). Thus for
some \(0\ne P\in\C[\mathbf a]\) one has
\[
 D=\C[\mathbf a,P^{-1}],\qquad
 \mathcal U[g^{-1}]\subset D[\beta]\simeq D[Y]/(Q(Y)).
\]
The last isomorphism follows by division by the monic polynomial \(Q\).

Specialize \(a_2,\ldots,a_q\) to complex numbers so that \(P\)
remains a nonzero polynomial in \(a_1\). This is possible by keeping
one of its nonzero coefficients nonzero. Sending \(a_1\) to \(T^{-1}\)
now defines a homomorphism \(D\to\C((T))\). The specialized polynomial
\(Q\) is monic of the same degree. Choosing any of its Puiseux roots
gives a homomorphism on \(D[\beta]\) with values in
\(\C((T^{1/e}))\) for some \(e\ge1\). Set \(T=t^e\) and restrict
to \(\mathcal U[g^{-1}]\).
\end{proof}

\subsection{Pole degrees and conjugation}
\begin{definition}
Let \(\mathcal L=\C[[t,u]][t^{-1},u^{-1}]\).
For \(Y=\sum_{i,j}c_{ij}t^{-i}u^{-j}\in\mathcal L^N\), define
\[
  \iota Y=\sum_{i,j}\overline{c_{ij}}\,t^{-j}u^{-i},\qquad
  S_Y=\{(i,j)\in\Z^2:c_{ij}\ne0\}.
\]
The two partial pole degrees and the total pole degree are
\[
 \deg_tY=\max_{S_Y}i,\qquad
 \deg_uY=\max_{S_Y}j,\qquad
 \deg_{\mathrm{tot}}Y=\max_{S_Y}(i+j),
 \qquad \max\varnothing=-\infty .
\]
For a Laurent series in one variable use \(\deg_t=-\ord_t\).
\end{definition}

For nonzero scalars the pole degrees are additive under multiplication.
For a partial degree this follows by multiplying the leading
coefficients in the other variable. For the total degree it follows
because the highest homogeneous parts are Laurent polynomials over
a field. A dot product of vectors gives only an upper bound by the
sum of the degrees. The involution below gives equality in a special
case.

\begin{lemma}\label{sp:positive}
For every nonzero \(Y\in\mathcal L^N\),
\[
      \deg_{\mathrm{tot}}(Y\cdot\iota Y)
           =2\deg_{\mathrm{tot}}Y .
\]
\end{lemma}
\begin{proof}
The indices \(i,j\) of a series in \(\mathcal L\) are bounded
above separately. Thus the terms of highest total degree of \(Y\)
form a finite Laurent polynomial \(L\). On setting \(t=e^{i\alpha}\)
and \(u=e^{-i\alpha}\), its distinct monomials have distinct
frequencies \(j-i\), since \(i+j\) is fixed. Consequently \(L\)
does not vanish identically on this circle. The polynomial
\(L\cdot\iota L\) restricts there to the squared Hermitian norm of
\(L\), so it is nonzero. This proves the equality without evaluating
any infinite series on the circle.
\end{proof}

\subsection{Comparison of the leading coefficients}
\begin{proof}[Proof of Proposition~\ref{den:finite}]
If the patch is nonminimal, restrict to a disc on which \(H\) is
nowhere zero and use
\eqref{geom:eq}. In particular,
\begin{equation}\label{den:two}
        Z_w=\lambda H,\qquad B'\cdot Z=-\lambda s,
        \qquad s=(A+B)^2,\qquad \lambda=Z\cdot G.
\end{equation}
Since \(\lambda s>0\) on the real slice, \(B'\) cannot vanish
identically. Choose a nonconstant component \(A_j\) of \(A\).

\smallskip
\noindent\emph{Step 1. Specialize the \(z\)-factor.}
Fix \((z_*,w_*)\) on the real slice, so \(w_*=\bar z_*\).
Let \(\mathcal U\) be the algebra of holomorphic germs at \(z_*\)
generated over \(\C\) by the components of \(A\), the components
of the \(f_\ell\) in \eqref{sep:def}, and the \(v_\ell\).
Its conjugate algebra \(\overline{\mathcal U}\) consists of the germs
\(f^*(w)=\overline{f(\bar w)}\) for \(f\in\mathcal U\).
All components of \(H,Z,G,\lambda,s\) lie in
\(\mathcal U\otimes_\C\overline{\mathcal U}\).
To include the derivatives in \eqref{den:two}, enlarge the second
factor to the ring \(\mathcal O_{w_*}\) of holomorphic germs at
\(w_*\). The enlarged tensor product embeds in the ring of
two-variable germs by Lemma~\ref{geo:germs}.

Explicitly, \(Z=\sum_\ell f_\ell\otimes v_\ell^*\) and
\(G=\sum_\ell v_\ell\otimes f_\ell^*\), with the components of
each vector taken separately. On the enlarged algebra
\(\partial_w(h\otimes b)=h\otimes b'\).

The germ \(g=\lambda(\,\cdot\,,w_*)\) lies in \(\mathcal U\)
and satisfies \(g(z_*)>0\). Apply Lemma~\ref{sp:pole} to
\(A_j\) and \(g\). The map
\[
 \mathcal U[g^{-1}]\otimes_\C\mathcal O_{w_*}
   \longrightarrow\mathcal O_{w_*}((t)),\qquad
 h\otimes b\longmapsto\rho(h)b
\]
commutes with \(\partial_w\). The specialized \(\lambda\) is nonzero
because its value at \(w_*\) is the unit \(\rho(g)\).
Retain the same symbols for the images and write
\[
 A=t^{-a}h_0+\cdots,\qquad Z=t^{-k}Z_0(w)+\cdots,\qquad
 \lambda=t^{-p}\lambda_0(w)+\cdots ,
\]
where \(a>0\), \(0\ne h_0\in\C^N\), and the dots denote lower
degrees. Both \(Z_0\) and \(\lambda_0\) are nonzero and have entries
in \(\overline{\mathcal U}\). Indeed, they come from finite sums of
tensors. The leading coefficient of \(\lambda H\) is
\(\lambda_0h_0\) in degree \(p+a\). As \(\partial_w\) cannot
increase the \(t\)-degree, we obtain
\begin{equation}\label{den:ineq}
                      k\ge p+a.
\end{equation}

\smallskip
\noindent\emph{Step 2. Compare the two pole degrees.}
For the algebraic identities define the conjugate homomorphism by
\[
 \bar\rho(f^*)=\sum_i\bar c_i u^i
       \quad\text{if}\quad \rho(f)=\sum_i c_i t^i.
\]
This is a \(\C\)-algebra map
\(\overline{\mathcal U}\to\C((u))\) because conjugation occurs
in both the argument and the image. We apply it only to identities
in the original algebra. No compatibility of this second map with
differentiation is presumed.
Use a tilde for the images in \(\mathcal L\) under
\(\rho\otimes\bar\rho\) on the original tensor product.
Then \(\widetilde G=\iota\widetilde Z\) and
\(\iota\widetilde\lambda=\widetilde\lambda\).
Specializing the second factor can only lower the \(t\)-degree.
By symmetry both partial degrees of \(\widetilde\lambda\) are
at most \(p\). If \(\widetilde Z\ne0\), Lemma~\ref{sp:positive}
gives
\[
      2\deg_{\mathrm{tot}}\widetilde Z
       =\deg_{\mathrm{tot}}\widetilde\lambda\le2p .
\]
Since \([t^{-k}]\widetilde Z=\bar\rho(Z_0)\), each nonzero term
of the form \(t^{-k}u^{-j}\) in \(\widetilde Z\) satisfies
\(k+j\le p\). Thus \eqref{den:ineq} gives
\begin{equation}\label{den:decay}
             \deg_u\bar\rho(Z_0)\le p-k\le-a<0 .
\end{equation}
The estimate also holds if the second specialization annihilates
\(Z_0\) or even all of \(Z\).

\smallskip
\noindent\emph{Step 3. Determine the leading vector.}
We now use the differential equations with only the first factor
specialized. If \(k>p+a\), the degree-\(k\) term of \(Z_w=\lambda H\)
gives \(Z_0'=0\). This would make \(Z_0\) a nonzero constant vector,
contrary to \eqref{den:decay}. Hence \(k=p+a\) and
\(Z_0'=\lambda_0h_0\). Choose a linear functional \(L_0\) on
\(\C^N\) satisfying \(L_0(h_0)=1\) and put \(f=L_0(Z_0)\).
Then \(f'=\lambda_0\), and \(Z_0-fh_0\) is constant.
In fact \(\bar\rho(f)=L_0(\bar\rho(Z_0))\), since the coefficients
of \(L_0\) are complex constants.
Consequently \eqref{den:decay} gives
\[
 \bar\rho(Z_0-fh_0)=\bar\rho(Z_0)-L_0(\bar\rho(Z_0))h_0
                      \in u^a\C[[u]]^N .
\] Since \(\bar\rho\) fixes complex constants, we
obtain \(Z_0=fh_0\).

\smallskip
\noindent\emph{Step 4. Obtain a nonzero constant of negative pole degree.}
First verify that \(s\) survives the first specialization.
Since \(a>0\), we have
\[
 s_0=[t^{-a}]s=[t^{-a}]A^2+2h_0\cdot B(w).
\]
The first term is constant and
\(\bar\rho(B)=u^{-a}\bar h_0+\cdots\). Hence
\[
 [u^{-a}]\bar\rho(s_0)=2h_0\cdot\bar h_0>0,\qquad
 \deg_u\bar\rho(s_0)=a .
\]
Thus \(s_0\ne0\), and in particular \(s\ne0\). Return to the
identities with only the first factor specialized. The coefficient
ring is a domain, so
\[
    p+\deg_t s=\deg_t(\lambda s)
               =\deg_t(B'\cdot Z)\le k .
\]
This gives \(\deg_t s\le k-p=a\), with equality since \(s_0\ne0\).
Using \(s_0'=2h_0\cdot B'\) and comparing degree \(k=p+a\)
in \(B'\cdot Z=-\lambda s\), we obtain
\[
       f h_0\cdot B'=-f's_0,\qquad
       (f^2s_0)'=2f(f's_0+fh_0\cdot B')=0 .
\]
Since \(f'=\lambda_0\ne0\), the element \(f^2s_0\) of
\(\overline{\mathcal U}\) is a nonzero complex constant.
Its image under \(\bar\rho\) has degree at most \(-2a+a=-a<0\).
This contradiction proves the proposition.
\end{proof}

\section{Finite dimension over the coefficient field}\label{diff}

Throughout this section \(K\) and \(\mathcal M\) are the germ fields
of Lemma~\ref{geo:germs}. Both \(\partial_z\) and \(\partial_w\)
preserve \(K\). For a scalar germ \(f\in\mathcal M\) put
\[
 [f]=\Span_K\{\partial_z^i\partial_w^j f\mid i,j\in\Z_{\ge0}\}.
\]
This is the smallest \(K\)-subspace of \(\mathcal M\) containing \(f\)
and stable under both derivations. Indeed, stability follows from
the product rule for a coefficient in \(K\), and any such subspace
contains all the displayed derivatives.

\begin{definition}\label{dd:finite}
A germ \(f\) is \emph{differentially finite over \(K\)} if
\(\dim_K[f]<\infty\). For a finite tuple we require that the sum
of the spaces of its entries have finite dimension. We write
\[
 \mathcal A=\{f\in\mathcal M\mid \dim_K[f]<\infty\},
 \qquad F_{\partial}=\Frac\mathcal A\subset\mathcal M .
\]
\end{definition}

\begin{proposition}\label{finiteK}
There is a nonempty subdisc such that at each real-slice center
in it the components of \(Z,G,\lambda\) and all their mixed
derivatives span a finite-dimensional vector space over \(K\).
\end{proposition}

If \(f,g\in\mathcal A\), then \([f+g]\subset[f]+[g]\), and the
two-variable product rule gives
\[
 [fg]\subset\Span_K\{uv\mid u\in[f],\ v\in[g]\},
 \qquad \dim_K[fg]\le\dim_K[f]\dim_K[g].
\]
Also \([\partial_z f],[\partial_w f]\subset[f]\) and
\([f^*]=[f]^*\), since the involution interchanges the derivations.
Thus \(\mathcal A\) is a differential subring of \(\mathcal M\)
containing \(K\), stable under \( * \), and \(F_{\partial}\) is a
differential field by the quotient rule. We will need a separate
argument to pass from a quotient in \(F_{\partial}\) back to
\(\mathcal A\).

\subsection{The metric coefficient}

We first bound a space of mixed derivatives by using two equations
in single directions. We state the reduction for arbitrary commuting
derivations to allow the change of variable in Section~\ref{aux:space}.

\begin{lemma}\label{geo:rectangle}
Let \(\delta_1,\delta_2\) be commuting derivations of a field
preserving a subfield \(L\). Suppose that \(f\) in the larger field
satisfies
\[
 \delta_1^a f=\sum_{p=0}^{a-1}b_p\delta_1^p f,\qquad
 \delta_2^b f=\sum_{q=0}^{b-1}d_q\delta_2^q f,
 \qquad a,b\ge1,\quad b_p,d_q\in L .
\]
Then every \(\delta_1^i\delta_2^j f\), \(i,j\ge0\), belongs to
\[
 \Span_L\{\delta_1^p\delta_2^q f\mid 0\le p<a,\ 0\le q<b\}.
\]
\end{lemma}
\begin{proof}
Use induction on \(i+j\). If \(i\ge a\), applying
\(\delta_1^{i-a}\delta_2^j\) to the first equation gives
\[
 \delta_1^i\delta_2^j f
 =\sum_{p=0}^{a-1}\sum_{u=0}^{i-a}\sum_{v=0}^j
 \binom{i-a}{u}\binom{j}{v}
 (\delta_1^{i-a-u}\delta_2^{j-v} b_p)
 \delta_1^{p+u}\delta_2^v f .
\]
Each coefficient lies in \(L\), and \(p+u+v\le i+j-1\).
If \(i<a\) and \(j\ge b\), the second equation gives the bound
\(i+(j-b)+(b-1)=i+j-1\) in the same way. For \(i<a,\ j<b\)
the assertion holds by definition.
\end{proof}

Since \(s\ne0\), eliminating \(\lambda\) in \eqref{geom:eq} gives
\begin{equation}\label{linear:pair}
 Z_w=-\frac{HB'^{\mathsf T}}s Z,\qquad
 G_z=-\frac{HA'^{\mathsf T}}s G,\qquad
 \lambda=-\frac{B'\cdot Z}{s}=-\frac{A'\cdot G}{s}.
\end{equation}
All matrix and row coefficients lie in \(K\). To see the resulting
scalar equations, set
\[
 \begin{aligned}
 b_0&=-B'^{\mathsf T}/s,& b_{j+1}&=\partial_w b_j+(b_jH)b_0,\\
 a_0&=-A'^{\mathsf T}/s,& a_{i+1}&=\partial_z a_i+(a_iH)a_0 .
 \end{aligned}
\]
By induction \(\partial_w^j\lambda=b_j Z\) and
\(\partial_z^i\lambda=a_i G\). The \(N+1\) rows \(b_0,\ldots,b_N\)
are dependent in \(K^{1\times N}\). In a nontrivial relation divide
by the last nonzero coefficient and multiply on the right by \(Z\).
This gives a monic homogeneous equation for \(\lambda\) in
\(\partial_w\) of order at most \(N\), necessarily positive since
\(\lambda\ne0\). The rows \(a_i\) give such an equation in
\(\partial_z\). Lemma~\ref{geo:rectangle} yields
\(\dim_K[\lambda]\le N^2\). As \(H\in K^N\), every derivative of
each entry of \(\lambda H\) belongs to \([\lambda]\). Thus
\begin{equation}\label{finite:lambda}
 \lambda\in\mathcal A,\qquad
 \partial_z^i\partial_w^{j+1}Z
 =\partial_z^{i+1}\partial_w^jG
 =\partial_z^i\partial_w^j(\lambda H)\in\mathcal A^N
 \qquad(i,j\ge0).
\end{equation}
The derivatives still to be bounded are \(\partial_z^iZ\) and
\(\partial_w^iG\), including \(i=0\). They are interchanged by \( * \).

\subsection{Recovery from the metric pairing}

We record two facts about constants. The first will also be used
to descend polynomial relations among solutions of a linear system.

\begin{lemma}\label{geo:constants}
Let \(L\) be a field of characteristic zero with a family
\(\mathscr D\) of derivations and joint constant field
\(C_L=\bigcap_{\delta\in\mathscr D}\ker\delta\).
\begin{enumerate}
\item If an \(L\)-subspace \(W\subset L^n\) is stable under every
\(\delta\in\mathscr D\) acting coordinatewise, it has an \(L\)-basis
in \(C_L^n\).
\item If \(\mathscr D=\{\delta\}\), the elements
\(f_1,\ldots,f_m\in L\), \(m\ge1\), are independent over \(C_L\)
if and only if
\[
 W_\delta(f_1,\ldots,f_m)
 =\det(\delta^j f_i)_{0\le j<m,\ 1\le i\le m}\ne0 .
\]
\end{enumerate}
\end{lemma}
\begin{proof}
Write a basis of \(W\) as the rows of a matrix in reduced row
echelon form. Projection onto the pivot coordinates is injective
on \(W\). The derivative of each row belongs to \(W\) and has zero
pivot coordinates, so every row is constant for all of \(\mathscr D\).

For the second assertion, a dependence over \(C_L\) gives the same
dependence among the columns of the determinant. Conversely, assume
independence and use induction on \(m\), starting with \(m=1\).
For \(g_i=f_i/f_1\) the product rule factors the Wronskian matrix
as a lower triangular matrix with diagonal \(f_1\) times that of
the \(g_i\). Expanding along the column of \(g_1=1\) yields
\[
 W_\delta(f_1,\ldots,f_m)
   =f_1^m W_\delta(\delta g_2,\ldots,\delta g_m).
\]
If \(\sum_{i=2}^m c_i\delta g_i=0\) with \(c_i\in C_L\), then
\(\sum_{i=2}^m c_i g_i=c_1\in C_L\). Multiplication by \(f_1\)
forces all \(c_i=0\). The smaller determinant is nonzero by induction.
\end{proof}

To recover \(Z\), we will differentiate \(Z\cdot G=\lambda\) in
\(w\). The coefficient rows \((\partial_w^jG)^{\mathsf T}\) can
have a common kernel. We first determine the part of \(Z\) controlled
by the relations among the entries of \(G\).

\begin{lemma}\label{geo:recovery}
There exists a finitely generated field extension
\(E_{\partial}/F_{\partial}\) inside \(\mathcal M\) such that
\(Z\in E_{\partial}^N\) and \(\partial_z E_{\partial}\subset E_{\partial}\).
In particular all \(\partial_z^iZ\), \(i\ge0\), lie in \(E_{\partial}^N\).
\end{lemma}
\begin{proof}
The \(\partial_w\)-constants in \(\mathcal M\) are \(\mathcal K_z\).
Define
\[
 D=\{r\in\mathcal K_z^N\mid r\cdot G=0\},\qquad
 V_z=\Span_{\mathcal K_z}\{\partial_z^j r\mid r\in D,\ j\ge0\}.
\]
For \(r\in D\), differentiating \(r\cdot G=0\) \(j\) times in \(z\)
gives, for \(j\ge1\),
\[
 (\partial_z^j r)\cdot G
   =-\sum_{k=1}^j\binom{j}{k}
       (\partial_z^{j-k}r)\cdot\partial_z^kG\in\mathcal A .
\]
Here every factor involving \(r\) has entries in \(\mathcal K_z\),
and every displayed derivative of \(G\) lies in \(\mathcal A^N\)
by \eqref{finite:lambda}. The pairing is zero at \(j=0\). Taking
\(\mathcal K_z\)-linear combinations gives \(v\cdot G\in\mathcal A\)
for every \(v\in V_z\).

The product rule makes \(V_z\) stable under \(\partial_z\).
Applying Lemma~\ref{geo:constants} over \(\mathcal K_z\), whose
\(\partial_z\)-constants are \(\C\), gives
\[
 V=V_z\cap\C^N,\qquad V_z=\mathcal K_z V,\qquad
 v\cdot G,\ \bar v\cdot Z\in\mathcal A\quad(v\in V).
\]
The last pairing follows by applying \( * \) to the first.
Choose a Hermitian orthonormal basis \(v_1,\ldots,v_q\) of \(V\)
and put \(U=(\bar V)^\perp\), where \(\perp\) refers to the bilinear
dot product. Since \(v\cdot\bar v>0\) for \(v\ne0\), we have
\(\C^N=V\oplus U\). For a basis \(u_1,\ldots,u_m\) of \(U\) set
\begin{equation}\label{dd:projection}
 Z_*=\sum_{\alpha=1}^q(\bar v_\alpha\cdot Z)v_\alpha\in\mathcal A^N,
 \qquad Z=Z_*+\sum_{i=1}^m c_i u_i,\qquad c_i\in\mathcal M .
\end{equation}
Indeed \(\bar v_\alpha\cdot(Z-Z_*)=0\) for all \(\alpha\).
If \(m=0\) we may take \(E_{\partial}=F_{\partial}\).

For \(m>0\), suppose \(\sum_i b_i(u_i\cdot G)=0\) with
\(b_i\in\mathcal K_z\). Then
\[
 \sum_i b_i u_i\in\mathcal K_z U\cap D
 \subset\mathcal K_z U\cap\mathcal K_z V=\{0\},
\]
where the direct sum remains direct after extension of scalars.
Thus all \(b_i=0\). By Lemmas~\ref{geo:germs} and~\ref{geo:constants}
the matrix
\[
 W=\bigl(u_i\cdot\partial_w^jG\bigr)_{0\le j<m,\ 1\le i\le m}
\]
is invertible over \(\mathcal M\). To identify its right hand side,
first expand \(\partial_w^j(Z\cdot G)\), then substitute
\eqref{dd:projection} only in the term with undifferentiated \(Z\).
For \(0\le j<m\) this gives
\begin{equation}\label{dd:jet}
 \begin{aligned}
 \sum_{i=1}^m W_{ji}c_i
 &=\partial_w^j\lambda-Z_*\cdot\partial_w^jG\\
 &\quad-\sum_{k=1}^j\binom{j}{k}
            \partial_w^kZ\cdot\partial_w^{j-k}G .
 \end{aligned}
\end{equation}
In particular, derivatives of the unknowns \(c_i\) do not occur.
All positive \(w\)-derivatives of \(Z\) on the right belong to
\(\mathcal A^N\). Hence the entries of \(W\) and the right hand side
of \eqref{dd:jet} belong to the field \(E_{\partial}\) below.
Since \(\det W\ne0\), Cramer's rule gives \(c_i\in E_{\partial}\)
for every \(i\). Substituting in \eqref{dd:projection}, we obtain
\begin{equation}\label{recover}
 \begin{gathered}
 E_{\partial}=F_{\partial}
   \big((\partial_w^jG)_i\mid 0\le j<m,\ 1\le i\le N\big),\\
 Z\in E_{\partial}^N,\qquad \partial_z E_{\partial}\subset E_{\partial}.
 \end{gathered}
\end{equation}
For the last inclusion, each adjoined generator has \(z\)-derivative
\(\partial_w^j(\lambda H)_i\in\mathcal A\). The quotient rule and
stability of \(F_{\partial}\) prove the assertion for the whole field.
\end{proof}

\subsection{Descent from a field of primitives}

By \eqref{recover}, for each component \(f\) of \(Z\) the sequence \(x_j=\partial_z^j f\)
has two properties. Its terms lie in a field of finite transcendence
degree over \(F_{\partial}\), and \(\partial_w x_j\in\mathcal A\)
for every \(j\). We first use the second property over the field
\(F_{\partial}\), then over the ring \(\mathcal A\).

The next lemma is the antiderivative case of the
Kolchin--Ostrowski theorem. For the classical analytic version
in one complex variable see Ostrowski \cite[\S~2]{Ost}.
We give a proof with \(\mathcal K_z\) as the field of
\(\partial_w\)-constants.

\begin{lemma}[Dependence of primitives]\label{primitive}
If \(x_0,\ldots,x_l\in\mathcal M\) are algebraically dependent
over \(F_{\partial}\) and \(\partial_w x_i\in F_{\partial}\) for
every \(i\), there exist \(a_i\in\mathcal K_z\), not all zero,
such that \(\sum_i a_i x_i\in F_{\partial}\).
\end{lemma}
\begin{proof}
On \(F_{\partial}[T_0,\ldots,T_l]\) define the derivation
\[
 D=\partial_w+\sum_{i=0}^l(\partial_w x_i)\partial_{T_i},
\]
where the first term acts on coefficients. Evaluation \(T_i\mapsto x_i\)
intertwines \(D\) and \(\partial_w\) by the chain rule. Its kernel
contains a nonzero polynomial \(P\) with least leading monomial in
graded lexicographic order. Normalize its leading coefficient to \(1\).
Then \(DP\) belongs to the kernel. Differentiation of coefficients
kills the leading coefficient and the remaining terms of \(D\) lower
total degree. Thus \(DP=0\) by minimality.

Since \(\partial_w x_i\) belongs to the coefficient field, \(D\)
commutes with every \(\partial_{T_i}\). Consequently
\[
 \partial_w\big(P_{T_i}(x)\big)=(\partial_{T_i}DP)(x)=0,\qquad
 a_i=P_{T_i}(x)\in\mathcal K_z\subset F_{\partial}.
\]
The polynomial \(P_{T_i}-a_i\) vanishes at \(x\) and has smaller
degree than \(P\) if nonzero. Hence \(P_{T_i}=a_i\) identically.
In characteristic zero this implies
\(P=\sum_i a_iT_i+b\) with \(b\in F_{\partial}\).
A nonzero constant cannot belong to the kernel, so some \(a_i\ne0\).
\end{proof}

For the next step we use only \(\partial_w\). Its constant field
\(\mathcal K_z\) need not be algebraically closed. When the solution
field has no new constants, a fundamental matrix and its inverse
determinant generate a Picard--Vessiot ring
\cite[Proposition~1.1]{BHH}. We prove the required simplicity
directly. For background on fundamental matrices see
\cite[Chapter~1]{vdPS}.

\begin{lemma}[Differential simplicity]\label{simplicity}
Let \(T\in\operatorname{GL}_r(\mathcal M)\) satisfy \(T_w=LT\)
with \(L\in\Mat_r(K)\). The ring \(R=K[T,(\det T)^{-1}]\),
generated by the entries of \(T\) and the inverse determinant,
has no nonzero proper ideal stable under \(\partial_w\).
\end{lemma}
\begin{proof}
Write \(L_1=\Frac R\). Since \(K\subset L_1\subset\mathcal M\),
Lemma~\ref{geo:germs} gives \(L_1^{\partial_w}=\mathcal K_z\).
Suppose \(J\subsetneq R\) is a differential ideal, and write
\(\bar T\) for reduction modulo \(J\). The algebra
\[
 S=L_1\otimes_K(R/J),\qquad
 \partial_w(a\otimes b)=a_w\otimes b+a\otimes b_w
\]
is nonzero, since extension of scalars preserves nonzero vector spaces.
In \(S\) put
\[
 C_0=(T^{-1}\otimes1)(1\otimes\bar T).
\]
The two formulas \((T^{-1})_w=-T^{-1}L\) and
\(\bar T_w=L\bar T\) give \((C_0)_w=0\), since the entries of
\(L\) can be moved across the tensor sign. Also
\(1\otimes\bar T=(T\otimes1)C_0\), so \(S\) is generated over
\(L_1\) by \(C_0\) and \((\det C_0)^{-1}\), all constants.

For a matrix \(Y\) of indeterminates and one further indeterminate
\(b\), let \(\mathfrak a\) be the kernel of the surjection
\[
 L_1[Y,b]\longrightarrow S,\qquad
 (Y,b)\longmapsto(C_0,(\det C_0)^{-1}).
\]
For each degree bound the coefficient vectors of relations of at
most that degree form an \(L_1\)-subspace stable under coordinatewise
\(\partial_w\). Indeed the generators in \(S\) are constants.
Lemma~\ref{geo:constants} gives a basis over \(L_1\) with constant
entries. Taking all degree bounds proves
\[
 \mathfrak a=\mathfrak a_0 L_1[Y,b],\qquad
 \mathfrak a_0=\mathfrak a\cap\mathcal K_z[Y,b]\subsetneq\mathcal K_z[Y,b].
\]
Choose an algebraic closure \(\overline{\mathcal K_z}\) of
\(\mathcal K_z\) inside an algebraic closure of \(L_1\).
The Nullstellensatz gives a zero \((C_1,b_1)\) of \(\mathfrak a_0\)
over \(\overline{\mathcal K_z}\). In particular \(b_1\det C_1=1\).
All relations over \(L_1\) vanish there, giving a composite
\[
 R\longrightarrow R/J\longrightarrow S
 \longrightarrow L_1\overline{\mathcal K_z},\qquad
 T\longmapsto TC_1 .
\]
The image is a domain whose fraction field is \(K(TC_1)\).
Since the entries of \(C_1\) are algebraic over \(K\) and
\(K(TC_1,C_1)=K(T,C_1)\), the fields \(K(TC_1)\) and \(L_1\)
have the same transcendence degree over \(K\). A quotient of a
finitely generated domain over a field by a nonzero prime ideal
has strictly smaller transcendence degree. The kernel of this
composite is therefore zero. It contains \(J\), proving \(J=0\).
\end{proof}

\subsection{Removal of denominators and change of center}

A system \(h_z=Mh,\ h_w=Lh\) is called \emph{flat} if
\[
 M_w-L_z+ML-LM=0 .
\]
A \emph{fundamental matrix} is an invertible matrix \(T\) whose
columns solve both equations. We will use a fundamental matrix
at an ordinary point of a flat system to apply Lemma~\ref{simplicity}.

For one derivation, membership of a fraction in a Picard--Vessiot
ring is characterized by finite-dimensionality of the span of its
successive derivatives over the base field
\cite[Proposition~1.2]{BHH}. Here we must first find a common
center and a solution ring stable under both derivations. We then
clear the denominators using \(\partial_w\) alone.

\begin{lemma}[Removal of denominators]\label{denominator}
Let \(Y\in F_{\partial}\) and \(\partial_wY\in\mathcal A\).
After recentering on a nonempty subdisc, \(Y\in\mathcal A\) for
the new germ fields. A single center suffices for a finite list
of such germs.
\end{lemma}
\begin{proof}
Write the list as \(Y_\alpha=P_\alpha/Q_\alpha\), where
\(P_\alpha,Q_\alpha\in\mathcal A\) and \(Q_\alpha\ne0\). Take a column
\(h\) whose entries form a \(K\)-basis of
\[
 \sum_\alpha\big([P_\alpha]+[Q_\alpha]+[\partial_wY_\alpha]\big).
\]
The space is stable under both derivations, giving \(h_z=Mh\) and
\(h_w=Lh\) with matrices over \(K\). Subtracting the two mixed
derivatives gives
\[
 0=(h_z)_w-(h_w)_z=(M_w-L_z+ML-LM)h .
\]
Independence at the original center makes each row coefficient
zero. Thus flatness holds as a matrix identity.

Choose representatives of \(h,M,L\), the \(P_\alpha,Q_\alpha\),
the \(\partial_wY_\alpha\), and their coordinate rows in the basis
\(h\). For each coefficient in \(K\), retain a quotient of two
finite sums of products of one-variable representatives. There are
only finitely many denominators, including those of the representatives
themselves. By uniqueness on the real slice, a nearby point
\((z_1,\bar z_1)\) avoids all these poles and all zeros of the
\(Q_\alpha\). We may also avoid the zeros and poles of any additional
finite list of nonzero germs. On a smaller bidisc all the chosen
data are regular and the required denominators are units.
The quotient expressions belong to the new \(K\). The equations
for \(h\), the coordinate expressions and the flatness identity
persist there as identities of representatives. This does not require
independence of the entries of \(h\) over the new germ field.
In particular, if \(V_\alpha\) denotes the representative of
\(\partial_wY_\alpha\), the identity
\[
 Q_\alpha^2 V_\alpha
 =Q_\alpha\,\partial_w P_\alpha-P_\alpha\,\partial_w Q_\alpha
\]
persists. Since \(Q_\alpha\) is a unit at the new center, the
transported \(V_\alpha\) is the derivative of the transported quotient.

At the new center, solve \(T_z=MT\) along \(w=\bar z_1\) with
\(T(z_1,\bar z_1)=I\), then solve \(T_w=LT\) for each \(z\) with
these initial data. Holomorphic dependence on \(z\) gives a
holomorphic, locally invertible matrix. With \(S=T_z-MT\) we have
\[
 \begin{aligned}
 S_w&=L_zT+LT_z-M_wT-MLT\\
    &=LS+(L_z-M_w+LM-ML)T=LS,\qquad S(z,\bar z_1)=0 .
 \end{aligned}
\]
Uniqueness gives \(S=0\), so \(T\) is a fundamental matrix.
Both derivatives of \(T^{-1}h\) vanish, whence \(h=Tc\) for a
column \(c\) over \(\C\).

Use the germ fields at this center. The \(K\)-span of the entries
of \(T\) is stable under both derivations. Jacobi's determinant
formula gives, for \(d_T=(\det T)^{-1}\),
\[
 (d_T)_z=-(\tr M)d_T,\qquad (d_T)_w=-(\tr L)d_T .
\]
It follows that \(R=K[T,d_T]\subset\mathcal A\).
All \(P_\alpha,Q_\alpha,\partial_wY_\alpha\) belong to \(R\)
by their coordinate expressions in \(h=Tc\). For each \(\alpha\)
consider the ideal
\[
 I_\alpha=\{a\in R\mid aY_\alpha\in R\}.
\]
It contains \(Q_\alpha\ne0\), and for \(a\in I_\alpha\) we have
\[
 (\partial_w a)Y_\alpha
   =\partial_w(aY_\alpha)-a\,\partial_wY_\alpha\in R.
\]
Thus Lemma~\ref{simplicity} gives \(1\in I_\alpha\) and
\(Y_\alpha\in R\subset\mathcal A\) for every \(\alpha\).
\end{proof}

\begin{proof}[Proof of Proposition~\ref{finiteK}]
Let \(n=\operatorname{trdeg}_{F_{\partial}}E_{\partial}<\infty\).
For a component \(f=Z_\alpha\), the \(n+1\) germs
\(x_j=\partial_z^j f\), \(0\le j\le n\), are in \(E_{\partial}\)
by Lemma~\ref{geo:recovery}, and hence algebraically dependent over
\(F_{\partial}\). By \eqref{finite:lambda},
\(\partial_w x_j=\partial_z^j(\lambda H_\alpha)\in\mathcal A\).
Lemma~\ref{primitive} provides, with \(l\le n\),
\begin{equation}\label{dd:inhomogeneous}
 \begin{aligned}
 Y&=\sum_{j=0}^l a_j(z)\partial_z^j f\in F_{\partial},
      &a_j&\in\mathcal K_z,\qquad a_l\ne0,\\
 \partial_wY&=\sum_{j=0}^l a_j(z)\partial_z^j(\lambda H_\alpha)
             \in\mathcal A .
 \end{aligned}
\end{equation}
The second equality uses \(\partial_w a_j=0\). Apply
Lemma~\ref{denominator} to these \(Y\) for all components at once,
continuing \eqref{dd:inhomogeneous} to the same center and avoiding
all poles of the \(a_j\) and zeros of the leading coefficients.
Now \(Y\in\mathcal A\) for each component. At this center the
argument using \eqref{linear:pair} again proves
\(\dim_K[\lambda]\le N^2\).

If \(l=0\), then \(f=Y/a_0\in\mathcal A\). If \(l>0\), consider
\[
 W_\alpha=[Y]+[\lambda]+
       \Span_K\{\partial_z^j f\mid 0\le j<l\}.
\]
It is finite dimensional. The two formulas
\[
 \partial_z^l f=a_l^{-1}\left(Y-\sum_{j<l}a_j\partial_z^j f\right),
 \qquad
 \partial_w\partial_z^j f=\partial_z^j(\lambda H_\alpha)\in[\lambda]
 \quad(0\le j<l)
\]
show stability under both derivations, so \([f]\subset W_\alpha\).
This proves differential finiteness of \(Z\) in the sense of
Definition~\ref{dd:finite}. Applying \( * \) gives that of \(G\).

Finally take a basis of the derivative space of the triple at this
center. Its two system matrices and the coordinate rows of the
triple use finitely many coefficients of \(K\). Continue these
data and their one-variable representatives to a common subdisc.
At each center there the continued entries span a space containing
the triple and stable under both derivations. Its finite dimension
bounds that of the derivative space at the new center.
\end{proof}

\section{A bounded real orbit and elimination of logarithms}\label{orbit}

For a Laurent series the coefficient of \(t^{-1}\) in a derivative
is zero. A formal logarithm changes this conclusion because
\(\partial_t\log t=t^{-1}\). We will construct a solution column
independent of the logarithm while retaining specified coefficients
of the original column. The construction uses the quadratic metric
identity to bound a real orbit. The passage from this orbit to a
fixed vector will preserve homogeneous linear equations and certain
linear functions of the solution.

\subsection{A fundamental matrix compatible with conjugation}

At each real-slice center \(a=(z_0,\bar z_0)\) in the subdisc of
Proposition~\ref{finiteK}, let
\[
 \mathcal W_a=[\lambda]+\sum_{\alpha=1}^N
                  \big([Z_\alpha]+[G_\alpha]\big)
\]
with brackets taken over the field \(K_a\) at \(a\). Choose a
center where \(r=\dim_{K_a}\mathcal W_a\) is minimal. Such a center
exists since the dimensions are positive integers. Temporarily write
\(K=K_a\). The space \(\mathcal W_a\) is stable under both derivatives
and under \( * \). For each derivative \(f\) in the defining family,
the two elements
\[
 f_+=\tfrac12(f+f^*),\qquad f_-=\tfrac1{2i}(f-f^*)
\]
are fixed by \( * \), and \(f=f_++if_-\). Select a \(K\)-basis
from these elements and arrange it as a column \(h\) of length
\(r\). Thus \(h^*=h\). Write the system and the coordinates of the
triple as
\begin{equation}\label{connection}
 \begin{gathered}
 h_z=Mh,\qquad h_w=Lh,\qquad L=M^*,\qquad M_w-L_z+ML-LM=0,\\
 Z=Ph,\qquad G=P^*h,\qquad \lambda=p_\lambda h,\qquad
 p_\lambda^*=p_\lambda .
 \end{gathered}
\end{equation}
Here \(M,L\in\Mat_r(K)\), \(P\in K^{N\times r}\) and
\(p_\lambda\in K^{1\times r}\). The conjugation identities follow
from uniqueness of coordinates, since
\((h_z)^*=h_w,\ Z^*=G,\ \lambda^*=\lambda\). Comparing mixed
derivatives gives the flatness identity. We also fix the reverse
expressions, writing \(y=(Z^{\mathsf T},G^{\mathsf T},\lambda)^{\mathsf T}\)
and choosing a finite set \(I\subset\Z_{\ge0}^2\) and matrices
\(D_{ij}\in K^{r\times(2N+1)}\) with
\begin{equation}\label{dd:reverse}
 h=\sum_{(i,j)\in I}D_{ij}\,\partial_z^i\partial_w^j y .
\end{equation}

Choose a nearby real-slice center \(b\) in the same subdisc at which
these finitely many representatives, including the one-variable
factors of all coefficients and their conjugates, are regular.
Continue \eqref{connection} and \eqref{dd:reverse} to this center.
If \(H_b\) denotes the \(K_b\)-span of the continued entries of \(h\),
then \eqref{connection} makes \(H_b\) stable under both derivatives
and gives \(\mathcal W_b\subset H_b\). Conversely,
\eqref{dd:reverse} gives \(H_b\subset\mathcal W_b\). Consequently
\[
 r\le\dim_{K_b}\mathcal W_b=\dim_{K_b}H_b\le r ,
\]
where the first inequality uses minimality at \(a\). Thus \(h\)
remains a basis over the new field. We fix \(b\) henceforth and
write \(K,\mathcal M\) for its germ fields.

By the construction in Lemma~\ref{denominator} there is a unique
holomorphic fundamental matrix \(T\) with
\[
 T_z=MT,\qquad T_w=LT,\qquad T(b)=I_r .
\]
The matrix \(T^*\) satisfies the same equations and initial condition
because \(L=M^*\) and \(b\) lies on the real slice. Uniqueness and the
constancy of \(T^{-1}h\) give
\[
 T^*=T,\qquad h=Tc,\qquad c=h(b)\in\R^r .
\]
Set \(R=K[T,(\det T)^{-1}]\). Its fraction field has joint constants
\(\C\) by Lemma~\ref{geo:germs}.

\subsection{The real group and its orbit}

For an \(r\times r\) matrix \(Y=(Y_{ij})\) of indeterminates, let
\(\mathcal I=\ker(K[Y]\to R,\ f\mapsto f(T))\). For
\(g\in\operatorname{GL}_r(\R)\) define
\(\rho_g f(Y)=f(Yg)\). These substitutions satisfy
\(\rho_g\rho_{g'}=\rho_{gg'}\). The subgroup preserving all algebraic
relations of \(T\) is
\[
 \begin{aligned}
 \Gamma_{\R}
 &=\{g\in\operatorname{GL}_r(\R)\mid \rho_g\mathcal I=\mathcal I\}\\
 &=\{g\in\operatorname{GL}_r(\R)\mid
   f(Yg),f(Yg^{-1})\in\mathcal I\ \text{for every }f\in\mathcal I\}.
 \end{aligned}
\]
Each \(g\in\Gamma_{\R}\) induces an automorphism \(\sigma_g\) of
\(K[Y]/\mathcal I=K[T]\), and then of \(R\), by
\[
 \sigma_g(T)=Tg,\qquad
 \sigma_g((\det T)^{-1})=(\det g)^{-1}(\det T)^{-1}.
\]
It fixes \(K\) and commutes with \(\partial_z,\partial_w\) because
\(g\) is constant and \(Tg\) satisfies both equations. It commutes
with \( * \) because \(T^*=T\) and \(g\) is real.

Define the orbit of \(c\) and its real span by
\[
 \Gamma_{\R}c=\{gc\mid g\in\Gamma_{\R}\},\qquad
 V_{\R}=\Span_{\R}(\Gamma_{\R}c)\subset\R^r.
\]
The subspace \(V_{\R}\) is invariant under each group element.
For \(v\in V_{\R}\) put
\[
 Z_v=PTv,\qquad G_v=P^*Tv,\qquad \lambda_v=p_\lambda Tv,\qquad
 y_v=(Z_v^{\mathsf T},G_v^{\mathsf T},\lambda_v)^{\mathsf T}.
\]
If \(v=gc\), then \(y_v=\sigma_g(y)\). Thus every polynomial
identity over \(K\) among finitely many derivatives of \(y\) holds
for \(y_v\) on the orbit. In particular \eqref{geom:eq} holds
there, with \(A,B,H,s\) unchanged. A homogeneous linear differential
identity is an equality of the form
\(\sum_{i,j} C_{ij}\partial_z^i\partial_w^j y=0\) with finitely
many matrices over \(K\). Such an identity holds for \(y_v\) on
all of \(V_{\R}\) by real linearity. Applying the same reasoning
to \eqref{dd:reverse} gives
\begin{equation}\label{dd:orbitreverse}
 Tv=\sum_{(i,j)\in I}D_{ij}\,\partial_z^i\partial_w^j y_v
                  \qquad(v\in V_{\R}).
\end{equation}

\subsection{Boundedness on the real slice}

\begin{lemma}\label{geo:bounded}
The orbit \(\Gamma_{\R}c\) is bounded in \(V_{\R}\). The restrictions
of \(\Gamma_{\R}\) to \(V_{\R}\) have compact closure in
\(\operatorname{GL}(V_{\R})\).
\end{lemma}
\begin{proof}
For every real \(v\in V_{\R}\), \(G_v=Z_v^*\) since \(T^*=T\).
For \(v\in\Gamma_{\R}c\), the identities
\(\lambda_v=Z_v\cdot G_v\) and \(B'\cdot Z_v=-s\lambda_v\)
therefore imply on \(w=\bar z\) that
\begin{equation}\label{orbit:bound}
 \lambda_v=|Z_v|^2,\qquad
 s|Z_v|^2=-B'\cdot Z_v,\qquad |Z_v|\le |B'|/s .
\end{equation}
Indeed \(s>0\) there, and \(|B'\cdot Z_v|\le|B'||Z_v|\)
gives the estimate when \(Z_v\ne0\). It also holds at a zero.

Choose a closed disc \(\Delta\) of positive radius about the fixed
center in the real slice, inside a bidisc on which \(T\) is invertible
and \(P,P^*,p_\lambda,T,D_{ij}\) are regular. Shrink so that
\(s>0\) on \(\Delta\). All representatives defining \(y_v\) are
linear combinations of a fixed finite family of holomorphic functions.
The identities of germs thus extend to this same disc for every
\(v\) under consideration. Define
\[
 \|v\|_\Delta=\sup_{z\in\Delta}|Z_v(z,\bar z)|,\qquad
 C_\Delta=\max_{z\in\Delta}\frac{|B'(\bar z)|}{s(z,\bar z)}<\infty .
\]
This seminorm is a norm. If it vanishes, uniqueness on the real
slice gives \(Z_v=0\) as a germ, and hence \(G_v=0\). The linear
identity \(s\lambda_v=-B'\cdot Z_v\), valid throughout \(V_{\R}\),
gives \(\lambda_v=0\). Equation~\eqref{dd:orbitreverse} now yields
\(Tv=0\), so \(v=0\). On the orbit \eqref{orbit:bound} gives
\(\|v\|_\Delta\le C_\Delta\).

Choose a basis \(v_1,\ldots,v_p\) of \(V_{\R}\) from the orbit.
For any \(g\in\Gamma_{\R}\) and \(v=\sum_i a_i v_i\),
\[
 \|gv\|_\Delta\le C_\Delta\sum_i|a_i|
 \le C'\|v\|_\Delta ,
\]
where \(C'\) is independent of \(g\) by equivalence of norms in
finite dimension. Applying this to \(g^{-1}\) gives
\(\|gv\|_\Delta\ge(C')^{-1}\|v\|_\Delta\). Both estimates persist
under limits in \(\operatorname{End}(V_{\R})\), so the closure is
bounded and closed in finite dimension and consists of invertible maps.
\end{proof}

\subsection{Infinitesimal transformations after extension of constants}

Let \(\iota\colon R\hookrightarrow\mathcal E\) be a differential
embedding into a field with commuting derivations
\(\partial_z,\partial_w\). We identify \(K\) with its image, put
\(\widehat T=\iota(T)\), and write
\[
 F=\Frac(\iota(R)),\qquad
 C_*=\ker_{\mathcal E}\partial_z\cap\ker_{\mathcal E}\partial_w .
\]
The joint constants of \(F\) are \(\C\), while \(C_*\) may be larger.
The following independence statement allows us to compare equations
over these two constant fields.

\begin{lemma}\label{dd:constants}
The multiplication map \(F\otimes_{\C} C_*\to\mathcal E\) is
injective. In particular, a finite family in \(F\) linearly independent
over \(\C\) remains linearly independent over \(C_*\).
\end{lemma}
\begin{proof}
First suppose that a family of elements of \(C_*\) independent
over \(\C\) satisfies a relation over \(F\). Choose a relation of
smallest support and divide by a nonzero coefficient to write
\[
 b_1+\sum_{i=2}^m a_i b_i=0,\qquad b_i\in C_*,\quad a_i\in F .
\]
For \(\partial=\partial_z,\partial_w\) we get
\(\sum_{i=2}^m(\partial a_i)b_i=0\). Minimality forces
\(\partial a_i=0\) for both derivatives, so \(a_i\in\C\) for all
\(i\), a contradiction. Every tensor can be written
\(\sum_i a_i\otimes b_i\) with the \(b_i\) independent over \(\C\)
by choosing a basis of the span of its second factors. The preceding
argument proves injectivity.

For the stated implication, let \(f_1,\ldots,f_q\in F\) be independent
over \(\C\), and suppose \(\sum_j c_j f_j=0\) with \(c_j\in C_*\).
Expand \(c_j=\sum_i d_{ij} b_i\) in a complex basis of the span of
the \(c_j\). Independence of the \(b_i\) over \(F\) gives
\(\sum_j d_{ij} f_j=0\) for each \(i\). Thus every \(d_{ij}=0\).
\end{proof}

Suppose \(\mathcal D\) is a derivation on \(\mathcal E\) commuting
with \(\partial_z,\partial_w\) and annihilating \(K\) and \(C_*\).
Define \(Q=\widehat T^{-1}\mathcal D\widehat T\). For
\((\partial,A_\partial)=(\partial_z,M),(\partial_w,L)\) we have
\[
 \partial Q=-\widehat T^{-1}A_\partial\mathcal D\widehat T
       +\widehat T^{-1}\mathcal D(A_\partial\widehat T)=0 .
\]
Thus \(Q\in\Mat_r(C_*)\). To relate this matrix to
\(\Gamma_{\R}\), define \(\mathfrak l\subset\Mat_r(\C)\) by the
linear conditions
\begin{equation}\label{orbit:lie}
 \sum_{i,j=1}^r
 \frac{\partial f}{\partial Y_{ij}}(T)(TU)_{ij}=0
                       \qquad(f\in\mathcal I)
\end{equation}
on \(U\). Equivalently, the \(K\)-derivation
\[
 D_U f=\sum_{i,j=1}^r (YU)_{ij}\frac{\partial f}{\partial Y_{ij}}
 \quad\text{on }K[Y]
\]
satisfies \(D_U\mathcal I\subset\mathcal I\). In fact
\(\mathfrak l\) is a Lie algebra. The commutator of two derivations
preserving \(\mathcal I\) preserves it, and
\[
 [D_U,D_V](Y)=YUV-YVU=Y[U,V].
\]
Since the derivations kill \(K\), equality on \(Y\) gives
\([D_U,D_V]=D_{[U,V]}\) on the whole ring.

\begin{lemma}\label{geo:infinitesimal}
The complex Lie algebra \(\mathfrak l\) is spanned over \(\C\) by
its real matrices. For every real \(U\in\mathfrak l\) and every
\(x\in\R\), \(\exp(xU)\in\Gamma_{\R}\). Moreover,
\begin{equation}\label{orbit:ext}
 Q\in\mathfrak l\otimes_{\C}C_* .
\end{equation}
\end{lemma}
\begin{proof}
Apply \( * \) to coefficients of polynomials, fixing \(Y\).
Since \(T^*=T\), evaluation satisfies \(f^*(T)=f(T)^*\), and
\(\mathcal I\) is stable under this involution. The identity
\((D_U f)^*=D_{\bar U}(f^*)\) implies that \(\bar U\in\mathfrak l\)
whenever \(U\in\mathfrak l\). Both \((U+\bar U)/2\) and
\((U-\bar U)/(2i)\) are real elements of \(\mathfrak l\).

For a real \(U\in\mathfrak l\), differentiation of the matrix
exponential gives
\[
 \left.\frac{d^n}{dx^n} f(T\exp(xU))\right|_{x=0}
            =(D_U^n f)(T)=0
 \quad(n\ge0,\ f\in\mathcal I).
\]
Indeed \(d(T\exp(xU))/dx=(T\exp(xU))U\), and every iterate
\(D_U^n f\) belongs to \(\mathcal I\). For fixed \(f\), expand
\(f(T\exp(xU))\) as a finite sum of products of entire functions
of \(x\) with fixed elements of \(R\). Choosing a complex basis
for the span of these elements writes the expression uniquely as
a sum of independent elements times entire functions. Each scalar
function has zero Taylor series at \(0\), so the expression
vanishes identically. Taking both \(x\) and \(-x\) shows
\(\rho_{\exp(xU)}\mathcal I=\mathcal I\), as required.

For the scalar extension assertion, write the left hand side of
\eqref{orbit:lie} for fixed \(f\) as
\[
 \sum_{k,j=1}^r b^{(f)}_{kj}U_{kj},\qquad
 b^{(f)}_{kj}=\sum_{i=1}^r T_{ik}
                \frac{\partial f}{\partial Y_{ij}}(T)\in R .
\]
Choose a complex basis \(e_1,\ldots,e_m\) for the span of these
coefficients, depending on \(f\), and expand
\(b^{(f)}_{kj}=\sum_\nu b^{(f,\nu)}_{kj}e_\nu\) with complex
coefficients. The equation for \(f\) is equivalent over \(\C\) to
\[
 \sum_{k,j} b^{(f,\nu)}_{kj}U_{kj}=0\qquad(1\le\nu\le m).
\]
On the other hand \(\mathcal D\) kills all coefficients of \(f\)
and \(\mathcal D\widehat T=\widehat TQ\). Consequently
\[
 0=\mathcal D(f(\widehat T))
    =\sum_{k,j}\iota(b^{(f)}_{kj})Q_{kj}
    =\sum_\nu\iota(e_\nu)\sum_{k,j}b^{(f,\nu)}_{kj}Q_{kj}.
\]
The \(\iota(e_\nu)\) are independent over \(C_*\) by
Lemma~\ref{dd:constants}. Hence \(Q\) satisfies every one of the
same scalar equations. As \(f\) varies the rows lie in the dual of
\(\C^{r^2}\), so finitely many rows span them all. Row reduction
of this finite matrix over \(\C\) gives a basis of its kernel which
remains a basis after scalar extension to \(C_*\). This proves
\eqref{orbit:ext}.
\end{proof}

\subsection{Averaging while retaining selected coefficients}

\begin{lemma}[Averaging with prescribed coefficients]\label{average}
With \(\iota,\mathcal E,\mathcal D\) as above, let
\(\Phi_\nu\colon V_{\R}\to W_\nu\), \(1\le\nu\le k\), be real-linear
maps to real vector spaces. Suppose each \(\Phi_\nu(\Gamma_{\R}c)\)
is finite. There exists \(v_0\in V_{\R}\) such that
\[
 \Phi_\nu(v_0)=\Phi_\nu(c)\quad(1\le\nu\le k),\qquad
 \mathcal D(\widehat T v_0)=0 .
\]
The triple obtained from \(\widehat T v_0\) satisfies every homogeneous
linear differential identity over \(K\) of the original triple.
\end{lemma}
\begin{proof}
Write \(\mathfrak l_{\R}=\mathfrak l\cap\Mat_r(\R)\). Let \(J\)
be the group on \(V_{\R}\) generated by the restrictions of
\(\exp(xU)\) for \(U\in\mathfrak l_{\R}\), \(x\in\R\).
These restrictions are defined by Lemma~\ref{geo:infinitesimal},
and \(Jc\subset\Gamma_{\R}c\). Every point of \(Jc\) can be joined
to \(c\) inside \(Jc\) by a path
\[
 [0,1]\longrightarrow Jc,\qquad
 t\longmapsto\exp(tx_1U_1)\cdots\exp(tx_mU_m)c .
\]
Although \(W_\nu\) may have infinite dimension, the image
\(\Phi_\nu(V_{\R})\) is finite dimensional. In its usual real
vector space topology, \(\Phi_\nu\) is continuous. Its image on
the connected set \(Jc\) is finite, hence consists of \(\Phi_\nu(c)\)
alone.

Set \(B_0=\overline{\operatorname{conv}}(Jc)\) in \(V_{\R}\).
It is compact by Lemma~\ref{geo:bounded} and finite dimensionality.
Each affine fiber \(\Phi_\nu^{-1}(\Phi_\nu(c))\) is closed and
convex, so it contains \(B_0\). Also \(jB_0=B_0\) for every \(j\in J\)
because \(j(Jc)=Jc\) and \(j\) is a linear homeomorphism.
Let \(A_0\) be the affine hull of \(B_0\). If \(\dim A_0=0\), let
\(v_0\) be its only point. Otherwise choose Lebesgue measure \(\mu\)
on \(A_0\) and put
\[
 v_0=\frac{\int_{B_0} v\,d\mu(v)}{\mu(B_0)} .
\]
The denominator is finite and positive because \(B_0\) is compact
and contains a simplex of full dimension in \(A_0\). By closed
convexity \(v_0\in B_0\). Each \(j\in J\) maps \(A_0\) onto itself
with constant absolute Jacobian. Changing variables in the numerator
and denominator cancels this factor, giving \(jv_0=v_0\). The same
invariance is immediate in dimension zero.

For every \(U\in\mathfrak l_{\R}\) we may now differentiate
\(\exp(xU)v_0=v_0\) at \(x=0\) to get \(Uv_0=0\).
By Lemma~\ref{geo:infinitesimal}, \(Q\) is a \(C_*\)-linear
combination of these real matrices. Thus \(Qv_0=0\), and since
\(v_0\) has real entries,
\[
 \mathcal D(\widehat T v_0)=\widehat TQv_0=0 .
\]
The prescribed values hold on \(B_0\). Finally the triple in the
conclusion is \(\iota(y_{v_0})\), and the identities on \(V_{\R}\)
pass through the differential embedding.
\end{proof}

In the formal setting of Remark~\ref{form:log} the derivation will
be \(\mathcal D=\partial_\ell\), where \(\ell=\log t\). A coefficient
map may record the entire polynomial in \(\ell\) at a fixed power
of \(t\). If a chosen initial column is \(\widehat T g c\) with
\(g\in\Gamma_{\R}\), one uses the embedding \(\iota\circ\sigma_g\).
This replaces \(\widehat T\) by \(\widehat T g\) and leaves the set
of orbit columns unchanged since \(g\Gamma_{\R}=\Gamma_{\R}\).
In Lemma~\ref{res:average} the quadratic equations on these columns
will give the finite sets of coefficient values required above.
The averaged triple is used only in homogeneous linear equations.

\section{A criterion for uniform denominators}\label{form:divisors}

\subsection{The coefficient matrices}
Fix the germ center and the basis \(h=(h_1,\ldots,h_r)^{\mathsf T}\)
from Section~\ref{orbit}. For each \(j\ge0\), let \(P_j\) denote
the coefficient matrix of \(\partial_w^jZ\) in that basis.
The following recursion uses no \(z\)-derivative of a coefficient.
\begin{equation}\label{den:recurrence}
 \begin{gathered}
   Z=Ph,\qquad \partial_w^j Z=P_jh,\qquad P_j=R_jP,\\
   R_0=I_N,\qquad R_{j+1}=\partial_w R_j+R_jM_Z,\qquad
   M_Z=-\frac{H(B')^{\mathsf T}}s .
 \end{gathered}
\end{equation}
Indeed \(\partial_w Z=M_Z Z\) by \eqref{linear:pair}. If
\(\partial_w^jZ=R_j Z\), the product rule gives
\(\partial_w^{j+1}Z=(\partial_w R_j+R_j M_Z)Z\). Substituting
\(Z=Ph\) and using independence over \(K\) proves \(P_j=R_jP\).
In particular we may restrict the \(z\)-coefficients in this
recursion to a finitely generated field, even though the full
connection \eqref{connection} is defined over \(K\).

\subsection{Choice of a coefficient field}
Choose a maximal algebraically independent family \(X_1,\ldots,X_m\)
over \(\C\) among the components of \(A\). Since \(A\) is nonconstant
and \(\C\) is algebraically closed, \(m\ge1\). Let \(k\subset\mathcal K_z\)
be generated over \(\C\) by the components of \(A\), the finitely many
\(z\)-functions in fixed quotient expressions for \(P\), and, when
\(m=1\), the additional functions specified below.

\subsubsection{An auxiliary differential space for \texorpdfstring{\(m=1\)}{m = 1}}\label{aux:space}
The following choices precede the choice of a valuation. Assume \(m=1\)
and put
\[
 \begin{gathered}
 k_1=\C(A),\qquad E_1=k_1\mathcal K_w,\qquad
 \gamma=\partial_zX_1,\qquad D_1=\gamma^{-1}\partial_z,\\
 Z^\flat=\gamma^{-1}Z,\qquad \lambda^\flat=\gamma^{-1}\lambda .
 \end{gathered}
\]
Here \(\gamma\ne0\) and \(D_1X_1=1\). The extension
\(k_1/\C(X_1)\) is finite separable, so \(D_1\) restricts to the
unique extension of \(d/dX_1\) on \(k_1\). In particular \(D_1\)
preserves \(k_1\), even though \(\gamma\) need not lie in \(k_1\).
Since \(D_1\) kills \(\mathcal K_w\) and \(\partial_w\gamma=0\),
the derivations \(D_1,\partial_w\) commute and preserve \(E_1\).

\begin{lemma}\label{geo:auxiliary}
The \(E_1\)-vector space
\[
 W=\Span_{E_1}\{D_1^i\partial_w^j\lambda^\flat:i,j\ge0\}
\]
is finite dimensional and lies in the \(K\)-span of the entries of \(h\).
\end{lemma}
\begin{proof}
The rescaled equations are
\[
 D_1G=\partial_w Z^\flat=\lambda^\flat H,\qquad
 \lambda^\flat=-\frac{D_1A\cdot G}{s}
               =-\frac{B'\cdot Z^\flat}{s}.
\]
Their coefficients belong to \(E_1\). Thus all pure \(D_1\)-derivatives
of \(\lambda^\flat\) are \(E_1\)-linear forms in \(G\), and all pure
\(w\)-derivatives are \(E_1\)-linear forms in \(Z^\flat\). A monic
equation in each direction follows as in \eqref{linear:pair}.
Lemma~\ref{geo:rectangle} proves finite dimensionality. The \(K\)-span
of the entries of \(h\) contains \(\lambda^\flat\) and is stable under
both derivations by \eqref{connection}, proving the inclusion.
\end{proof}

Fix an \(E_1\)-basis of \(W\) and express its members as \(K\)-linear
combinations of the entries of \(h\). Include \(\gamma\) and all the
\(z\)-functions in these expressions among the generators of \(k\).
We retain the chosen basis and its expressions throughout. We shall
use independence only over \(E_1\).

\subsubsection{A power basis}
Extend \(X_1,\ldots,X_m\) to a transcendence basis
\(\mathbf X=(X_1,\ldots,X_n)\) of \(k/\C\). Choose a primitive
element \(\theta\) for the remaining finite separable extension and set
\[
 \begin{gathered}
 k=\C(\mathbf X)(\theta),\qquad b=[k:\C(\mathbf X)],\\
 D_0=\mathcal K_w[\mathbf X],\qquad F=\mathcal K_w(\mathbf X),
 \qquad E=F(\theta).
 \end{gathered}
\]
The \(X_i\) remain algebraically independent over \(\mathcal K_w\),
and \(1,\theta,\ldots,\theta^{b-1}\) remain linearly independent
over \(F\). Indeed, after clearing denominators a relation in either
case has finitely many coefficients in \(\mathcal K_w\). Expand these
in a complex basis of their span. Injectivity in Lemma~\ref{geo:germs}
then gives separate relations over \(\C\), which are trivial by
the choice of \(\mathbf X\) and \(\theta\). Thus \([E:F]=b\).
As \(\partial_w k=0\), the field \(E\) is stable under \(\partial_w\).
It contains the entries of \(P,M_Z\), hence those of every \(P_j\).
No stability of \(k\) under \(\partial_z\) is required.

\subsection{Prime divisors and coordinates}
Normalize each irreducible \(p\in D_0\) by making the coefficient of
a chosen monomial of highest total degree equal to \(1\). For
definiteness we may take the lexicographically largest such monomial.

\begin{definition}
A normalized irreducible \(p\) is \emph{fixed} if \(p\in\C[\mathbf X]\)
and \emph{moving} otherwise. For a moving \(p\), write
\[
 k_p=\Frac(D_0/(p)),\qquad \mathbf a=\mathbf X\bmod p .
\]
\end{definition}
For \(a,b_0\in D_0\setminus\{0\}\) set
\[
 \ord_p(a/b_0)=\operatorname{mult}_p(a)-\operatorname{mult}_p(b_0),
 \qquad v_\infty(a/b_0)=\deg b_0-\deg a.
\]
Here \(\operatorname{mult}_p\) is the exponent of \(p\) in the
factorization in \(D_0\), and \(\deg\) is total degree in
\(\mathbf X\). Both valuations are trivial on \(\mathcal K_w^\times\).
Extend a valuation \(v\) to zero by \(v(0)=+\infty\) and to
matrices by \(v(T)=\min_{\alpha,\ell}v(T_{\alpha\ell})\).
For compatible sizes,
\[
 v(T+S)\ge\min\{v(T),v(S)\},\qquad v(TS)\ge v(T)+v(S).
\]

For each \(1\le\alpha\le N\), \(1\le\ell\le r\) write
\begin{equation}\label{den:coordinates}
 y_j=(P_j)_{\alpha\ell}
      =\sum_{i=0}^{b-1}u_{ij}\theta^i,\qquad
 u_{ij}=u_{ij}^{\alpha\ell}\in F .
\end{equation}
We generally suppress \(\alpha,\ell\). Define
\[
 \begin{aligned}
 \mathscr U&=\{u_{ij}^{\alpha\ell}:0\le i<b,\ j\ge0,\
                       1\le\alpha\le N,\ 1\le\ell\le r\},\\
 L_P&=\Span_{\mathcal K_w}
     \{(P_j)_{\alpha\ell}:j\ge0,\ 1\le\alpha\le N,\ 1\le\ell\le r\}
     \subset E .
 \end{aligned}
\]

\begin{lemma}\label{den:localize}
There is a finite set \(\mathcal P\) of normalized irreducibles
in \(D_0\) such that \(\ord_p u\ge0\) for all \(u\in\mathscr U\)
and all \(p\notin\mathcal P\).
\end{lemma}
\begin{proof}
Let \(\mathcal P\) consist of the irreducible factors of the
denominators in the power-basis coordinates of \(P\), \(M_Z\)
and all products \(\theta^i\theta^l\), \(0\le i,l<b\).
Set \(D'=D_0[p^{-1}:p\in\mathcal P]\).
The identity \(\partial_w(p^{-1})=-p^{-2}\partial_w p\)
shows that differentiation can raise a pole order here but
introduces no additional irreducible denominator.
The multiplication table makes
\(\sum_{i=0}^{b-1}D'\theta^i\) a ring. It is closed under
\(\partial_w\), as \(\partial_w D'\subset D'\) and
\(\partial_w\theta=0\). Induction in \eqref{den:recurrence}
places every entry of \(R_j\), and then of \(P_j\), in this ring.
By uniqueness of the power-basis coordinates,
\(\mathscr U\subset D'\).
\end{proof}

\subsection{A finite-dimensionality criterion}
\begin{proposition}\label{crit:bound}
With \(\mathcal P\) as in Lemma~\ref{den:localize}, one has
\[
 \dim_{\mathcal K_w} L_P<\infty
 \quad\Longleftrightarrow\quad
 \forall v\in\{\ord_p:p\in\mathcal P\}\cup\{v_\infty\},\quad
                 \inf_{u\in\mathscr U}v(u)>-\infty.
\]
More precisely, suppose that \(b_p,b_\infty\in\R\) satisfy
\(\ord_p u\ge b_p\) for \(p\in\mathcal P\) and \(v_\infty(u)\ge b_\infty\)
for all \(u\in\mathscr U\). Then
\begin{equation}\label{crit:size}
 \begin{gathered}
 d_w(Z)\le Nr\dim_{\mathcal K_w}L_P\le Nrb\binom{n+L_*}{n},\\
 D_*:=\prod_{p\in\mathcal P}p^{\max(0,\lceil-b_p\rceil)},\qquad
 L_*:=\max\{0,\deg D_*-\lceil b_\infty\rceil\}.
 \end{gathered}
\end{equation}
\end{proposition}
\begin{proof}
If \(L_P\) is finite dimensional, apply the \(b\) coordinate
projections \(E\to F\) in the power basis to a finite basis of
\(L_P\). They are \(\mathcal K_w\)-linear, so their finitely
many values span a space containing \(\mathscr U\). At each of
the stated valuations the order of every nonzero scalar in
\(\mathcal K_w\) is zero. The minimum of the orders of the
spanning elements is therefore a lower bound.

Conversely, assume the stated lower bounds. By unique factorization
and Lemma~\ref{den:localize}, for each nonzero \(u\in\mathscr U\)
we have
\[
 D_*u\in D_0,\qquad
 \deg(D_*u)=\deg D_*-v_\infty(u)
             \le\deg D_*-\lceil b_\infty\rceil\le L_*.
\]
It follows from \eqref{den:coordinates} that
\[
 L_P\subseteq\Span_{\mathcal K_w}
 \left\{\frac{\mathbf X^\nu\theta^i}{D_*}:
      \nu\in\Z_{\ge0}^n,\ |\nu|\le L_*,\ 0\le i<b\right\}.
\]
Here \(\mathbf X^\nu=\prod_{k=1}^nX_k^{\nu_k}\) and
\(|\nu|=\sum_k\nu_k\). Counting monomials gives the second
inequality in \eqref{crit:size}. For the first, let
\(e_1,\ldots,e_N\) be the coordinate columns. By \eqref{den:recurrence},
\[
 \mathscr D_w(Z)\subseteq
       \sum_{\alpha=1}^N\sum_{\ell=1}^r e_\alpha h_\ell L_P .
\]
Each summand has dimension at most \(\dim_{\mathcal K_w}L_P\).
\end{proof}

It remains to bound the orders uniformly in the derivative index
\(j\). The next section treats fixed primes and infinity.
Sections~\ref{move:tay}--\ref{den:section} treat moving primes.

\section{Fixed primes and the valuation at infinity}\label{fixed:section}

\subsection{Extensions of the valuation}
We describe embeddings of \(F\) into Laurent series fields with
\(\partial_w t=0\). For a fixed \(p\in\mathcal P\), let
\(\mathbf a\) be the image of \(\mathbf X\) in
\(\Frac(D_0/(p))\). Choose \(i_0\) such that
\(p_{X_{i_0}}(\mathbf a)\ne0\). Such a partial derivative exists
in characteristic zero and has smaller degree than \(p\).
Use the substitution
\[
                    X_i=a_i+\delta_{ii_0}t .
\]
The order in \(t\) restricts to \(\ord_p\) on \(F\), since \(p\)
has a simple zero and every polynomial prime to \(p\) has nonzero
constant term. The induced derivation on the residue field kills the
\(a_i\), as \(\partial_w p=0\) and \(\partial_w X_i=0\).

At infinity take \(a_2,\ldots,a_n\) algebraically independent over
\(\mathcal K_w\) and constant for \(\partial_w\), and set
\[
            X_1=t^{-1},\qquad X_i=a_i t^{-1}\quad(2\le i\le n).
\]
The highest homogeneous part of any nonzero polynomial is nonzero
at \((1,a_2,\ldots,a_n)\). Thus \(v_\infty(f)=-\deg f\) on
\(D_0\setminus\{0\}\), where the degree is total degree in \(\mathbf X\).

\begin{definition}
In either construction let \(L_0\) be an algebraic closure of the
coefficient field. A \emph{branch} is an embedding of \(E\) into
\(\bigcup_{q\ge1}L_0((t^{1/q}))\) extending the given embedding
of \(F\). It is determined by the image of \(\theta\), a root of
its minimal polynomial. Write \(v\) for the order on this branch,
normalized by \(\ord_t t=1\).
\end{definition}

There are \(b\) such embeddings by separability and the
Newton--Puiseux theorem. Extend \(\partial_w\) to \(L_0\) and
then act coefficientwise on every series, killing \(t^{1/q}\).
On \(F\) this agrees with the given derivation by construction,
and uniqueness of the extension to the algebraic field \(E\)
gives the same conclusion on \(E\). Since differentiation of
a coefficient can only delete a term or preserve its exponent,
\[
              v(\partial_w f)\ge v(f)\qquad (f\in E).
\]
Let \(C_0\) be the constant field of the coefficient derivation.
All coefficients in the expansions of elements of \(k\) belong to
\(C_0\). Any finite \(\C\)-linearly independent family in
\(\mathcal K_w\) remains independent over \(C_0\), since its
\(w\)-Wronskian remains nonzero.
In detail, if \(g_1,\ldots,g_l\) are independent over \(\C\)
as meromorphic germs, the Wronskian criterion in characteristic
zero gives
\(\det(\partial_w^{i-1}g_j)_{i,j=1}^l\ne0\) in \(\mathcal K_w\).
A relation with coefficients in \(C_0\), differentiated \(0\)
through \(l-1\) times, would give a null vector of this matrix.

\subsection{Classification of the exceptional case}
\begin{lemma}\label{den:branches}
On every branch at infinity and at every fixed prime one has
\begin{equation}\label{den:regular}
             v(R_j)\ge0,\qquad v(P_j)\ge v(P)\quad(j\ge0),
\end{equation}
with the possible exception of branches at a fixed prime for which
\[
 v(A)\ge0,\qquad A_0=[t^0]A,\qquad (A_0+B)^2=0.
\]
In the exceptional case \(A_0\in\C^N\), \(m=1\), and
\(p=X_1-c_1\) for some \(c_1\in\C\).
\end{lemma}
\begin{proof}
Let \(V\subset\C^N\) be the span of the values of \(A'\), and
fix a value \(A_*\) of \(A\). Then \(A-A_*\) takes values in \(V\).
The values of \(B'\) span \(\bar V\), which pairs nondegenerately
with \(V\) because \(u\cdot\bar u>0\) for \(0\ne u\in V\).
For a basis \(u_1,\ldots,u_l\) of \(V\) the functions
\(u_i\cdot B'\) are therefore independent over \(\C\) and hence
over \(C_0\).

If \(\rho_A=v(A)<0\), then \(A_{\rho_A}=[t^{\rho_A}]A\) is a
nonzero element of \(C_0V\). Thus \(A_{\rho_A}\cdot B'\ne0\) and
\[
     v(s)\le v(\partial_w s)
          =v\bigl(2(A+B)\cdot B'\bigr)=\rho_A=v(H).
\]
This gives \(v(M_Z)\ge0\) and covers infinity, where \(v(X_1)=-1\).
If \(v(A)\ge0\) and \((A_0+B)^2\ne0\), then \(v(s)=0\) and again
\(v(M_Z)\ge0\). In both cases \eqref{den:regular} follows by
induction from \eqref{den:recurrence}. Indeed,
\[
 v(R_{j+1})\ge\min\{v(\partial_w R_j),v(R_j)+v(M_Z)\}
            \ge v(R_j),\qquad v(P_j)\ge v(R_j)+v(P).
\]

In the remaining case write \(A_0=A_*+\sum_i d_i u_i\) with
\(d_i\in C_0\). Differentiating \((A_0+B)^2=0\) with respect to
\(w\) gives
\[
               \sum_i d_i(u_i\cdot B')=-(A_*+B)\cdot B'.
\]
If the right-hand side were outside the complex span of the
\(u_i\cdot B'\), the enlarged list would remain independent over
\(C_0\). Hence there is a complex solution, and uniqueness gives
\(d_i\in\C\). The first \(m\) coordinates \(X_i\) therefore reduce
to constants \(c_i\) modulo \(p\). Since \(p\) divides all the
pairwise coprime polynomials \(X_i-c_i\), we have \(m=1\) and
\(p=X_1-c_1\).
\end{proof}

\subsection{The exceptional branch}
Suppose that \(v\) is exceptional in the sense of
Lemma~\ref{den:branches}. Thus \(m=1\) and \(p=X_1-c_1\).
We use the space \(W\) of Lemma~\ref{geo:auxiliary} over
\(E_1=k_1\mathcal K_w\), with \(k_1=\C(A)\). Recall that
\[
 \gamma=\partial_z X_1,\qquad D_1=\gamma^{-1}\partial_z,\qquad
 \lambda^\flat=\gamma^{-1}\lambda,\qquad
 D_1G=\lambda^\flat H,\qquad
 \lambda^\flat=-\frac{D_1 A\cdot G}{s}.
\]
Denote the previously chosen \(E_1\)-basis of \(W\) by \(h_*=Sh\),
written as a column. By the construction of \(k\) in
Section~\ref{aux:space}, \(S\) has entries in \(E\) and \(\gamma\in k\).

\begin{lemma}\label{den:restrict}
There is a uniformizer \(\tau\in k_1\) for \(v|_{k_1}\) such that
\(E_1\) embeds into \(\mathcal K_w((\tau))\) over \(\mathcal K_w\).
For \(e=v(\tau)>0\) one has \(v|_{E_1}=e\,v_1\), where
\(v_1=\ord_\tau\). Under this embedding the commuting derivations
\(\partial_w\) and \(\delta=(\tau/D_1\tau)D_1\) act coefficientwise
in \(w\) and as \(\tau\partial_\tau\), respectively.
\end{lemma}
\begin{proof}
The restriction of \(v\) to \(k_1\) is nontrivial since
\(v(X_1-c_1)>0\). The chosen Puiseux root for \(\theta\) has bounded
ramification, so this value group is discrete. Take \(\tau\in k_1\)
whose value \(e\) is its positive generator. Each element of
value zero in \(k_1\) has residue in \(\C\). Indeed, divide its
algebraic equation over \(\C(X_1)\) by a coefficient of least
value and reduce at \(X_1=c_1\). The resulting nonzero polynomial
over \(\C\) vanishes at the residue. If \(v(f)=ne\), subtracting
\(\tau^n\) times the residue of \(f/\tau^n\) increases the value
by at least \(e\). Iteration gives the Laurent expansion of \(f\)
in \(\C((\tau))\). Uniqueness of each coefficient makes this an
embedding of fields.

To extend it to \(E_1\), consider a finite sum \(\sum_i f_i g_i\)
with \(f_i\in k_1\) and \(g_i\in\mathcal K_w\). By collecting terms
we may assume that the \(g_i\) are linearly independent over \(\C\). If some \(f_i\ne0\), put \(n=\min_i v(f_i)/e\).
After division by \(\tau^n\) the residue in the given branch is
\[
                        \sum_i ([\tau^n]f_i)g_i\ne0,
\]
since \(v\) is trivial on \(\mathcal K_w\) and the coefficients
are complex and not all zero. Thus the orders agree up to the
factor \(e\) on finite sums and hence on their fractions.

The element \(\tau\) is nonconstant, so \(D_1\tau\ne0\).
As \(\tau/(D_1\tau)\in k_1\), the two derivations commute. On
\(\mathcal K_w(\tau)\) their actions are the ones asserted in
the lemma. Since \(k_1\) has transcendence degree one and is
finitely generated, \(E_1/\mathcal K_w(\tau)\) is finite separable.
Uniqueness of extension of derivations gives the assertion on \(E_1\).
\end{proof}

\subsection{A stable lattice}
Let \(\mathcal O\) denote the valuation ring of \(v_1\) in \(E_1\).
It is a discrete valuation ring with residue field \(\mathcal K_w\).
Both derivations preserve \(\mathcal O\), and \(\delta\) induces
zero on its residue field. On the ambient germ field \(\mathcal M\)
we use \(\delta=(\tau/D_1\tau)D_1\). Only elements of \(E_1\)
need Laurent expansions in \(\tau\).

\begin{definition}
An \(\mathcal O\)-\emph{lattice} in the finite-dimensional
\(E_1\)-space \(W\) is a finite free \(\mathcal O\)-submodule
\(\Lambda_0\subset W\) with \(E_1\Lambda_0=W\).
It is \(\delta\)-stable if \(\delta\Lambda_0\subseteq\Lambda_0\).
\end{definition}

\begin{lemma}\label{den:lattice}
The \(E_1\)-space \(W\) has a basis \(h_0\), written as a column,
such that \(\delta h_0=M_0h_0\) with
\(M_0\in\Mat_{r_0}(\mathcal O)\), where \(r_0=\dim_{E_1} W\).
\end{lemma}
\begin{proof}
Write \(A=A_0+c\tau^a+O(\tau^{a+1})\) with \(a\ge1\) and
\(0\ne c\in\C^N\). Such a coefficient exists since \(A\) is
nonconstant. We have \(c\in V\) for the space \(V\) used in
Lemma~\ref{den:branches}, since every linear functional annihilating
\(V\) is constant on \(A\). If \(c\cdot(A_0+B)=0\), differentiation
would give \(c\perp\bar V\), contrary to \(c\cdot\bar c>0\).
Consequently
\[
        s=2c\cdot(A_0+B)\tau^a+O(\tau^{a+1}),\qquad
        \delta A=ac\tau^a+O(\tau^{a+1}).
\]
It follows from the equations for \(G,\lambda^\flat\) that
\[
            \delta G=M_GG,\qquad
            M_G=-\frac{H(\delta A)^{\mathsf T}}{s}
                    \in\Mat_N(\mathcal O).
\]

Choose a monic differential equation for \(\lambda^\flat\) in
\(w\) over \(E_1\), of order \(b_1\ge1\).
Let \(\Lambda\subset\mathcal M\) be the \(\mathcal O\)-module
generated by the components of \(\partial_w^jG\), \(0\le j<b_1\).
For these indices,
\[
      \delta(\partial_w^jG)=
        \sum_{i=0}^j\binom ji(\partial_w^{j-i}M_G)\partial_w^iG ,
\]
so \(\delta\Lambda\subset\Lambda\).
The first \(b_1\) pure \(w\)-derivatives of \(\lambda^\flat\), starting
at order zero, lie in \(E_1\Lambda\) by its expression in terms of \(G\).
Their \(E_1\)-span is stable under \(\partial_w\) by the monic
equation. Hence all pure \(w\)-derivatives belong to \(E_1\Lambda\).
This space is also stable under \(\delta\) and therefore under
\(D_1\), proving \(W\subset E_1\Lambda\).

Set \(\Lambda_0=W\cap\Lambda\). For \(f\in W\), the inclusion
\(W\subset E_1\Lambda\) gives \(f=\sum_\nu c_\nu f_\nu\)
with \(f_\nu\in\Lambda\), \(c_\nu\in E_1\). Choose \(l\ge0\)
so that \(\tau^lc_\nu\in\mathcal O\) for every \(\nu\).
Then \(\tau^lf\in\Lambda_0\), so \(E_1\Lambda_0=W\).
As a submodule of a finite torsion-free module over a discrete
valuation ring, \(\Lambda_0\) is finite free.
Both factors of the intersection are stable under \(\delta\).
An \(\mathcal O\)-basis \(h_0\) of \(\Lambda_0\) is therefore the
required \(E_1\)-basis.
\end{proof}

\subsection{The residue endomorphism and a bound for all derivatives}
For the theory of regulating lattices in regular differential
modules see Kedlaya \cite[\S~2.2]{Ked}. We keep the
\(\delta\)-stable lattice just constructed and estimate derivatives
in its given basis. We obtain an explicit lower bound from the negative integer
eigenvalues of the commutator with the residue, taking zero when
there are none.

\begin{lemma}\label{den:exception}
For each exceptional branch there is a constant \(B_v\) such that
\(v(P_j)\ge B_v\) for every \(j\ge0\).
\end{lemma}
\begin{proof}
Choose \(h_0\) as in Lemma~\ref{den:lattice}. Since \(W\) is stable
under \(\partial_w\), we can write
\[
 \partial_w^j h_0=\Pi_j h_0,\qquad
 \Pi_j\in\Mat_{r_0}(E_1),\qquad \Pi_0=I_{r_0}.
\]
There is no need for \(\partial_w\) to preserve the lattice
\(\Lambda_0\). Let \(R\) be the reduction of \(M_0\) modulo \(\tau\).
Because \(\delta\) induces zero on the residue field and
\(\delta(\tau)=\tau\), the rule \([f]\mapsto[\delta f]\) on
\(\Lambda_0/\tau\Lambda_0\) is well defined and linear over
\(\mathcal K_w\). In the column convention above its action on
the basis is \(\delta h_0\bmod\tau=R(h_0\bmod\tau)\).
For a matrix \(M\) write \(\ad_M(C)=MC-CM\). Define
\[
 \beta=\min\bigl(\{0\}\cup
         (\Z_{<0}\cap\operatorname{Spec}(\ad_R))\bigr),
\]
where \(\ad_R\) acts on the finite-dimensional space
\(\Mat_{r_0}(\mathcal K_w)\). We claim \(v_1(\Pi_j)\ge\beta\)
for all \(j\).

This holds for \(j=0\). Suppose it holds for all \(i<j\).
The two expansions of the same column are
\[
 \begin{aligned}
 \delta(\partial_w^j h_0)&=(\delta\Pi_j+\Pi_j M_0)h_0,\\
 \partial_w^j(\delta h_0)&=
   \left(\sum_{i=0}^j\binom ji(\partial_w^{j-i}M_0)\Pi_i\right)h_0 .
 \end{aligned}
\]
The left sides agree since \([\delta,\partial_w]=0\).
By independence over \(E_1\), subtracting the \(i=j\) term gives
\begin{equation}\label{den:commutator}
 (\delta-\ad_{M_0})\Pi_j
    =\sum_{i=0}^{j-1}\binom ji(\partial_w^{j-i}M_0)\Pi_i .
\end{equation}
The right-hand side has order at least \(\beta\), since
\(\partial_w\mathcal O\subset\mathcal O\).
If \(v_1(\Pi_j)=n<\beta\), write
\(\Pi_j=\tau^n(C+O(\tau))\) with \(C\ne0\).
The coefficient of \(\tau^n\) in \eqref{den:commutator} gives
\(nC=RC-CR\), contrary to the choice of \(\beta\).
This proves the claim.
In particular, a negative integer eigenvalue equal to \(\beta\)
is allowed. The induction only rules out orders strictly below
\(\beta\), using the same residue matrix for every \(j\).

Write \(\lambda^\flat=f h_0\) for a row \(f\) over \(E_1\),
and let \(h_0=U h_*=US h\) with \(U\in\operatorname{GL}_{r_0}(E_1)\).
For \(j\ge1\), Leibniz's rule and \(\partial_w\gamma=0\) give
\[
 \begin{aligned}
 \partial_w^j Z&=\gamma\,\partial_w^{j-1}(H\lambda^\flat)
                =\gamma Q_{j-1}h_0,\\
 Q_{j-1}&=\sum_{i=0}^{j-1}\binom{j-1}{i}
                \partial_w^{j-1-i}(Hf)\,\Pi_i .
 \end{aligned}
\]
As \(H\) is regular and \(\partial_w\) does not decrease \(v_1\),
we have \(v_1(Q_{j-1})\ge v_1(f)+\beta\).
Substituting \(h_0=USh\) gives a representation with coefficients
in \(E\subset K\). Independence of the entries of \(h\) over \(K\)
and Lemma~\ref{den:restrict} now give
\[
 P_j=\gamma Q_{j-1}US,\qquad
 v(P_j)\ge v(\gamma)+e\bigl(v_1(f)+\beta\bigr)+v(US).
\]
Taking the minimum of this bound and \(v(P)\) proves the lemma.
\end{proof}

\subsection{Descent to the rational function field}
\begin{lemma}\label{fixed:coordinates}
For each fixed \(p\in\mathcal P\) there is \(b_p\in\R\) such that
\(\ord_p u\ge b_p\) for every \(u\in\mathscr U\).
There is also \(b_\infty\in\R\) such that \(v_\infty(u)\ge b_\infty\)
for every \(u\in\mathscr U\).
\end{lemma}
\begin{proof}
At a fixed prime or at infinity, extend the same embedding of \(F\)
to all \(b\) branches by taking the distinct Puiseux roots
\(\theta_\alpha\) in a common field. By Lemmas~\ref{den:branches}
and~\ref{den:exception}, each branch has a bound
\(\ord_t y_j(\theta_\alpha)\ge B_\alpha\) independent of \(j\)
and of the matrix entry in \eqref{den:coordinates}.
The Vandermonde matrix \(\mathcal V=(\theta_\alpha^i)_{\alpha,0\le i<b}\)
is invertible since the roots are distinct, even if some of their
leading terms agree. Thus
\[
 (u_{ij})_i=\mathcal V^{-1}\bigl(y_j(\theta_\alpha)\bigr)_\alpha,
 \qquad
 \min_i\ord_t u_{ij}\ge\ord_t(\mathcal V^{-1})+\min_\alpha B_\alpha .
\]
These orders are all measured in the original parameter \(t\).
On \(F\) this order equals \(\ord_p\) or \(v_\infty\),
respectively. Since \(\mathcal V\) is fixed before \(j\) varies,
the right side is the required lower bound.
\end{proof}

\section{Taylor expansions transverse to a moving divisor}\label{move:tay}

Fix a normalized moving prime \(p\) as in Section~\ref{form:divisors}.
We shall realize its order on \(F\) as the order of a Laurent series
in a new variable \(t\). We need this realization on the whole field
\(K\) in order to differentiate the connection. We also need a
separate realization for each residue value of \(\theta\) in order
to recover bounds in the power basis of \(E/F\).

\subsection{The generic point and the residue roots}

Recall that \(\mathbf a\) is the image of \(\mathbf X\) in \(k_p\).
The inclusion of \(\mathcal K_w\) in \(k_p\) is injective since every
nonzero element of \(\mathcal K_w\) is a unit of \(D_0\).

\begin{lemma}\label{geo:moving}
The coordinates of \(\mathbf a\) are algebraically independent over
\(\C\). Moreover, \((\partial_w p)(\mathbf a)\ne0\), where
\(\partial_w\) differentiates only the coefficients of \(p\).
\end{lemma}
\begin{proof}
An irreducible polynomial over \(\C\) remains irreducible over
\(\mathcal K_w\). Indeed, given a factorization over the larger field,
prescribe the two positive total degrees, use variables for the
coefficients of both factors and equate coefficients of their product.
For each factor choose a top-degree coefficient nonzero in the given
factorization and impose that its product with an extra variable be
one. These polynomial equations over \(\C\) generate a proper ideal
because they have a solution in the larger field. The Nullstellensatz
would give a factorization of the same degrees over \(\C\).

If \(0\ne f\in\C[\mathbf X]\) vanished at \(\mathbf a\), then
\(f\in(p)\) in \(D_0\). Primality implies that \(p\) divides an
irreducible factor of \(f\) over \(\C\). By the preceding argument
they are associates in \(D_0\), and the chosen normalization makes
\(p\) fixed. This proves the independence.

A moving prime has a coefficient outside the constant field
\(\C\) of \((\mathcal K_w,\partial_w)\), so \(\partial_w p\ne0\).
If \((\partial_w p)(\mathbf a)=0\), then \(p\mid\partial_w p\).
Comparison of total degrees gives \(\partial_w p=\gamma p\) with
\(\gamma\in\mathcal K_w\). The coefficient normalized to one has
derivative zero, forcing \(\gamma=0\), a contradiction.
\end{proof}

Let \(\mu(\mathbf X,Y)\in\C(\mathbf X)[Y]\) be the monic minimal
polynomial of \(\theta\). By Lemma~\ref{geo:moving} the substitution
\(\mathbf X\mapsto\mathbf a\) defines an embedding of
\(\C(\mathbf X)\) in \(k_p\). In particular all coefficient
denominators and the nonzero discriminant of \(\mu\) survive this
substitution. In an algebraically closed extension \(\Omega\) of
\(k_p\) the polynomial \(\mu(\mathbf a,Y)\) therefore has \(b\)
distinct roots. Each root \(\tau\) defines a field embedding
\[
 k\longrightarrow\Omega,\qquad
 \sum_{d=0}^{b-1} f_d(\mathbf X)\theta^d
      \longmapsto\sum_{d=0}^{b-1} f_d(\mathbf a)\tau^d ,
 \qquad f_d\in\C(\mathbf X).
\]
Indeed the map factors through the field
\(\C(\mathbf X)[Y]/(\mu)\) and takes one to one. Enlarge \(\Omega\)
to have sufficient transcendence degree. Map a transcendence basis
of \(\mathcal K_z/k\) to a family algebraically independent over
the image of \(k\) and extend across the remaining algebraic
extension by algebraic closedness. For each \(\tau\) fix one resulting
embedding \(\iota\colon\mathcal K_z\hookrightarrow\Omega\) for the
entire sequence \(P_j\). Keep the inclusion
\(\mathcal K_w\subset k_p\subset\Omega\) unchanged. The two images
in \(\Omega\) may have common elements outside \(\C\).

\subsection{Independent Taylor variables}

Fix one such \(\iota\). Define
\[
 \begin{aligned}
 \mathsf{Tay}_z(f)&=\sum_{i\ge0}\iota(\partial_z^i f)\frac{\xi^i}{i!}
       &&(f\in\mathcal K_z),\\
 \mathsf{Tay}_w(g)&=\sum_{j\ge0}(\partial_w^j g)\frac{\eta^j}{j!}
       &&(g\in\mathcal K_w).
 \end{aligned}
\]
All derivatives here are taken in the original fields of germs.
The binomial product rule makes these \(\C\)-algebra maps. They give
a well-defined map on the tensor product
\[
 \mathsf{Tay}\colon\mathcal R\longrightarrow\Omega[[\xi,\eta]],
 \qquad
 \sum_i f_i\otimes g_i\longmapsto
 \sum_i\mathsf{Tay}_z(f_i)\mathsf{Tay}_w(g_i).
\]
Termwise differentiation intertwines \(\partial_z,\partial_w\) with
\(\partial_\xi,\partial_\eta\), respectively. The latter kill all of
\(\Omega\), including the images of the original coefficients.

\begin{lemma}\label{geo:taylor}
The map \(u\mapsto\mathsf{Tay}(u)(\xi,0)\) is injective on
\(\mathcal R\). There is a nonzero \(\varphi\in\xi\Omega[[\xi]]\)
such that
\[
 \mathsf{Tay}(p)=(\eta-\varphi(\xi))U_0,\qquad
 U_0\in\Omega[[\xi,\eta]]^\times .
\]
\end{lemma}
\begin{proof}
The kernel of the indicated map is a proper \(\partial_z\)-stable
ideal. If nonzero, it contains a nonzero sum
\(\sum_{i=1}^d f_i\otimes g_i\) of minimal length. The \(g_i\) are
linearly independent over \(\C\), since a dependence would shorten
the sum. Multiplication by the unit \(f_1^{-1}\otimes1\) allows us
to take \(f_1=1\). The derivative is now a sum of length at most
\(d-1\) in the kernel and must be zero. Independence in the tensor
product gives \(\partial_z f_i=0\) for every \(i\). Thus all the
\(f_i\) belong to \(\C\) and the normalized sum belongs to
\(1\otimes\mathcal K_w\). Multiplication by a unit preserved both
nonvanishing and membership in the kernel. This contradicts
injectivity of evaluation on \(1\otimes\mathcal K_w\).

Put \(W=\mathsf{Tay}(p)\). Then \(W(0,0)=p(\mathbf a)=0\) and
\[
 d_0=\partial_\eta W(0,0)=(\partial_w p)(\mathbf a)\ne0
\]
by Lemma~\ref{geo:moving}. In \(W(\xi,\varphi(\xi))=0\) the
coefficient of \(\xi^n\), \(n\ge1\), determines
\([\xi^n]\varphi\) with multiplier \(d_0\) once the lower
coefficients are known and \(\varphi(0)=0\). This constructs the
formal implicit function. Expanding \(W(\xi,\eta)\) in
\(\eta-\varphi(\xi)\) gives the factorization with
\(U_0(0,0)=d_0\). The equality \(\varphi=0\) would give
\(W(\xi,0)=0\), contrary to injectivity.
\end{proof}

\subsection{Realization of the valuation}

First replace \(\eta\) by \(\varphi(\nu)\). The divisor now contains
the diagonal \(\nu=\xi\). Introduce midpoint and difference variables
\[
 x=(\xi+\nu)/2,\qquad t=\nu-\xi,\qquad
 \xi=x-t/2,\qquad \nu=x+t/2 .
\]
We use \(\mathsf{Tay}\) also for the composite map.

\begin{proposition}\label{geo:transverse}
For each chosen residue root \(\tau\) the substitutions induce an
embedding
\begin{equation}\label{form:valuation}
 K\hookrightarrow\mathcal C((t)),\qquad
 \mathcal C=\overline{\Omega((x))},\qquad
 \ord_t\mathsf{Tay}(p)=1 .
\end{equation}
For \(f\in F^\times\) we have
\(\ord_t\mathsf{Tay}(f)=\ord_p f\). The ring
\((D_0)_{(p)}[\theta]\) maps into \(\Omega[[x,t]]\). Evaluation at
\((x,t)=(0,0)\) on this ring reduces the coefficients modulo \(p\)
in \(k_p\) and sends \(\theta\) to \(\tau\).
\end{proposition}
\begin{proof}
If the first nonzero coefficient of a series in \(\eta\) over
\(\Omega[[\xi]]\) has index \(j\), the first nonzero power after
composition has \(\nu\)-degree \(j\ord_\nu\varphi\). Thus composition
is injective. The linear change of variables is invertible. By
Lemma~\ref{geo:taylor} we obtain an injection of \(\mathcal R\)
into \(\Omega[[x,t]]\). Include this ring in
\(\Omega((x))[[t]]\) by grouping terms of equal \(t\)-degree and
pass to fractions to obtain the asserted map on \(K\).

The factor \(U_0\) remains a unit, while
\[
 \varphi(x+t/2)-\varphi(x-t/2)=t\varphi'(x)+O(t^3).
\]
Since \(\varphi\) is nonconstant in characteristic zero,
\(\varphi'(x)\ne0\) in \(\Omega((x))\), even if \(\varphi'(0)=0\).
This proves the simple order in \(t\).

For \(f\in D_0\) the value at the origin is \(f(\mathbf a)\).
It is nonzero precisely when \(p\nmid f\), in which case the image
is a unit already in \(\Omega[[x,t]]\). Writing a nonzero element
of \(F\) as \(p^d f/g\), with \(d\in\Z\) and \(p\nmid fg\), gives
the equality of orders. On the local ring the value of \(f/g\)
for \(p\nmid g\) is \(f(\mathbf a)/g(\mathbf a)\).
Finally \(\theta\in\mathcal K_z\) has Taylor series with constant
coefficient \(\iota(\theta)=\tau\). This proves the evaluation
formula for every polynomial in \(\theta\) over the local ring.
\end{proof}

\subsection{The equations in midpoint coordinates}

On \(\Omega((x))\) use formal differentiation in \(x\), fixing
\(\Omega\). It extends uniquely to \(\mathcal C\) by separability.
For instance, if \(a\) has minimal polynomial \(m(Y)\), its derivative
is \(-(\partial_x m)(a)/m'(a)\), with \(\partial_x m\) acting on
coefficients. Extend this derivation coefficientwise in \(t\).
Put \(\kappa=\varphi'(\nu)\). On the embedded field the chain rule
gives
\begin{equation}\label{df:directions}
 \partial_z=\partial_\xi=\tfrac12\partial_x-\partial_t,\qquad
 \partial_w=\kappa^{-1}\partial_\nu
       =\kappa^{-1}\bigl(\tfrac12\partial_x+\partial_t\bigr).
\end{equation}
Indeed \(\partial_\xi\) holds \(\nu\) fixed and differentiation at
fixed \(\xi\) gives \(\partial_\nu=\kappa\partial_w\) on images.
The displayed operators commute because \(\partial_\xi\kappa=0\).
Both preserve \(\mathcal C[[t]]\), since the constant coefficient
of \(\kappa\) in \(t\) is \(\varphi'(x)\ne0\). However,
\(\kappa\) may fail to be a unit of \(\Omega[[x,t]]\).

Write \(A(\xi)=\mathsf{Tay}_z(A)(\xi)\) and
\(B(\nu)=\mathsf{Tay}_w(B)(\varphi(\nu))\), componentwise.
For any differential realization of the original solution, denote
its unscaled triple temporarily by \((Z^{\rm o},G^{\rm o},\lambda^{\rm o})\).
Set
\[
 Z=Z^{\rm o},\qquad G=\kappa G^{\rm o},\qquad
 \lambda=\kappa\lambda^{\rm o}.
\]
Then \(Z_\nu=\kappa\partial_w Z^{\rm o}\) and
\(G_\xi=\kappa\partial_zG^{\rm o}\), while
\(Z\cdot G=\kappa Z^{\rm o}\cdot G^{\rm o}\). Consequently the
transformed equations are
\begin{equation}\label{form:system}
 \begin{gathered}
 H=A(\xi)+B(\nu),\qquad s=H^2,\qquad q=\ord_t s\ge0,\\
 Z_\nu=G_\xi=\lambda H,\qquad H\cdot Z=H\cdot G=0,\\
 Z^2=G^2=0,\qquad Z\cdot G=\lambda .
 \end{gathered}
\end{equation}
The series \(s\) is nonzero by injectivity, so \(q\) is finite.
The construction thus far embeds \(K\). We next extend it to \(R\)
so as to retain every identity in \eqref{form:system}.

\section{Formal solutions at a moving divisor}\label{form:solutions}

Fix one embedding \eqref{form:valuation} and use it to identify \(K\)
with its image. We need \(r\) independent solutions of the linear
system \eqref{connection} for which \emph{each} column gives a triple
satisfying the quadratic identities in \eqref{form:system}. Arbitrary
linear combinations of solutions need not preserve those identities.
We first construct a fundamental matrix and then choose its constant
right factors by imposing all the relations of the solution ring
\(R\). The quadratic identities will exclude exponential factors from
the resulting triples.

For meromorphic parameters, Dreyfus
\cite[\S\S~1A--1B, Proposition~1.3]{Dre} describes parameter
derivations on formal solutions and proves a parametrized
Hukuhara--Turrittin theorem. Our coefficient field carries an
abstract derivation \(\partial_x\). We specify its action below
and construct the formal solutions in Appendix~\ref{appendix:formal}.
The further choice of columns preserving the immersion identities
is made in Proposition~\ref{form:columns}.

\subsection{The formal series used in the construction}

We record the operations needed here. Appendix~\ref{appendix:formal}
gives the construction and proofs. Fix a \(\Q\)-linear splitting
\(\mathcal C=\Q\oplus V\). Let \(D\) be an algebraically closed field
extending \(\mathcal C\) with an extension of \(\partial_x\), possibly
\(D=\mathcal C\). Put
\[
 \mathcal P_D=\bigcup_{e\ge1}D((t^{1/e})),\qquad
 \mathcal Q=\bigcup_{e\ge1}t^{-1/e}\mathcal C[t^{-1/e}].
\]
The first is the field of Puiseux series. The second is the additive
group of finite sums of strictly negative rational powers over
\(\mathcal C\). With \(\ell\) an indeterminate representing \(\log t\),
we use the group algebra and its fraction field
\[
 \mathfrak B_D=
 \bigoplus_{(Q,\alpha)\in\mathcal Q\oplus V}
      \mathcal P_D[\ell]\,E(Q)t^\alpha,\qquad
 \mathfrak S_D=\Frac\mathfrak B_D .
\]
The support of an element of \(\mathfrak B_D\) is the finite set of
indices with nonzero coefficient in this direct sum. Products add
indices, so \(E(Q)t^\alpha E(Q')t^{\alpha'}=E(Q+Q')t^{\alpha+\alpha'}\).
For \(\beta=a+\alpha\) with \(a\in\Q\), \(\alpha\in V\), the rational
power \(t^a\) of \(t^\beta\) goes into the Puiseux coefficient.
This convention separates distinct indices even after ramification.

Write \(\delta=t\partial_t\). On Puiseux series \(\delta\) multiplies
each term by its exponent and \(\partial_x\) differentiates coefficients.
The rules on the other generators are
\[
 \begin{gathered}
 \delta\ell=1,\qquad \partial_x\ell=0,\\
 \frac{\delta(E(Q)t^\alpha)}{E(Q)t^\alpha}=\delta Q+\alpha,\qquad
 \frac{\partial_x(E(Q)t^\alpha)}{E(Q)t^\alpha}
      =\partial_xQ+(\partial_x\alpha)\ell .
 \end{gathered}
\]
The two derivations commute and preserve each group index.
By Lemma~\ref{form:constants} the constants of \(\mathfrak S_D\) are
\[
 \mathfrak S_D^{\partial_t}=D,\qquad
 \mathfrak S_D^{\partial_t,\partial_x}=D^{\partial_x}=:C_* ,
\]
with \(C_*\) algebraically closed. By Lemma~\ref{form:existence}
every linear \(t\)-system over \(\mathcal C((t))\) has a fundamental
matrix with entries in \(\mathfrak B_{\mathcal C}\).

\subsection{A fundamental matrix in both directions}

Recall \(\kappa=\varphi'(\nu)\) and set
\[
 M_t=\tfrac12(-M+\kappa L),\qquad M_x=M+\kappa L .
\]
The subscripts on these two matrices specify the direction of the
equation. In \(\mathcal C((t))\otimes_K R\) first extend
\(\partial_z,\partial_w\) by the tensor product rule, then set
\(\partial_x=\partial_z+\kappa\partial_w\) and
\(\partial_t=(\kappa\partial_w-\partial_z)/2\).
By \eqref{df:directions} the extended column \(h_{\rm ext}=1\otimes h\)
satisfies \(\partial_t h_{\rm ext}=M_t h_{\rm ext}\) and
\(\partial_x h_{\rm ext}=M_x h_{\rm ext}\).
No embedding of \(R\) in a formal differential field has been
chosen yet. The flatness identity is
\[
 \partial_x M_t-\partial_t M_x+M_tM_x-M_xM_t
    =-\kappa(M_w-L_z+ML-LM)=0 .
\]
Indeed \(\partial_t\kappa=\tfrac12\partial_x\kappa\), the terms
differentiating \(\kappa\) cancel, and \eqref{connection} gives the
last equality.

Take a fundamental matrix \(F_0\) for the \(t\)-equation as above.
For \(W=\partial_xF_0-M_xF_0\) we have
\[
 \partial_t W-M_t W
   =(\partial_xM_t-\partial_tM_x+M_tM_x-M_xM_t)F_0=0 .
\]
Hence \(\partial_t(F_0^{-1}W)=0\) and
\(C_0=F_0^{-1}W\in\Mat_r(\mathcal C)\).
Adjoin \(r^2\) algebraically independent variables as the entries of
a matrix \(U\) over \(\mathcal C\). Assigning
\(\partial_x U=-C_0 U\) defines a derivation on the polynomial ring
and then on its fraction field. Let \(D\) be the algebraic closure of
this field with the unique extension of that derivation. In
\(\mathfrak S_D\) we have \(\partial_t U=0\) and \(\det U\ne0\) by
algebraic independence. Thus
\[
 F_*=F_0U\in\operatorname{GL}_r(\mathfrak S_D),\qquad
 \partial_t F_*=M_tF_*,\qquad \partial_x F_*=M_xF_* ,
\]
since \(WU+F_0\partial_x U=0\). Its entries lie in \(\mathfrak B_D\).

\subsection{Specialization preserving the solution identities}

\begin{proposition}\label{form:columns}
There are differential embeddings
\(\iota_i\colon R\hookrightarrow\mathfrak S_D\), \(1\le i\le r\),
extending \eqref{form:valuation}, such that
\[
 \widehat T_i=\iota_i(T)\in\Mat_r(\mathfrak B_D),\qquad
 \mathcal Y=(\widehat T_1c,\ldots,\widehat T_rc)
       \in\operatorname{GL}_r(\mathfrak S_D).
\]
For every \(i\) and \(g\in\Gamma_{\R}\) the column
\(y=\widehat T_i g c\) gives a triple satisfying \eqref{form:system}
by the formulas
\begin{equation}\label{df:triple}
 Z=Py,\qquad G=\kappa P^*y,\qquad \lambda=\kappa p_\lambda y .
\end{equation}
Here \(P^*\) is formed in the original coefficient field before
embedding.
\end{proposition}
\begin{proof}
\emph{Extension of scalars.}
Write \(\mathfrak S=\mathfrak S_D\) and
\(\mathfrak T=\mathfrak S\otimes_K R\). On \(\mathfrak S\) use
\eqref{df:directions} to define \(\partial_z,\partial_w\).
For either derivation the rule
\[
 \partial(a\otimes b)=(\partial a)\otimes b+a\otimes(\partial b)
\]
respects the tensor relations because the two actions agree on \(K\).
On \(\mathfrak T\) now put
\[
 \partial_x=\partial_z+\kappa\partial_w,\qquad
 \partial_t=\tfrac12(\kappa\partial_w-\partial_z).
\]
Defining the operators in this order allows multiplication by
\(\kappa\) through the first factor even if \(\kappa\notin K\).
They commute since \(\partial_z\kappa=0\), and they restrict to
the given operators on \(\mathfrak S\). The change of directions is
invertible, so the two pairs have the same joint constants on
\(\mathfrak S\), namely \(C_*\).

\emph{Descent of the relations to constants.}
The two matrices \(1\otimes T\) and \(F_*\) in \(\mathfrak T\)
solve the same equations in both directions. Therefore
\[
 C_T=F_*^{-1}(1\otimes T),\qquad
 \partial_t C_T=\partial_x C_T=0 .
\]
Its entries together with \((\det C_T)^{-1}\) generate
\(\mathfrak T\) over \(\mathfrak S\), since \(1\otimes T=F_*C_T\).
For a variable matrix \(\mathbf U\) and a scalar variable \(v\)
let \(J\) be the kernel of the surjection
\[
 \mathfrak S[\mathbf U,v]\longrightarrow\mathfrak T,\qquad
 (\mathbf U,v)\longmapsto(C_T,(\det C_T)^{-1}).
\]
The variables are constants for both derivations, so \(J\) is
stable under coefficient differentiation. Set
\(J_0=J\cap C_*[\mathbf U,v]\).
In any fixed degree bound, list the finitely many monomials and
form the \(\mathfrak S\)-space of coefficient rows of relations in
that bound. Differentiating any row of its reduced echelon basis
gives a row in the same space with zeros in every pivot position,
because all pivot entries of the basis are zero or one. The
projection onto the pivot coordinates is injective on the row
space. Thus both derivatives annihilate every basis row. Taking
all degree bounds proves \(J=\mathfrak S[\mathbf U,v]J_0\) and
\begin{equation}\label{df:descent}
 \mathfrak T\simeq\mathfrak S\otimes_{C_*}
       \bigl(C_*[\mathbf U,v]/J_0\bigr),
\end{equation}
with derivations on the first factor. The ideal \(J_0\) is proper
since \(R\ne0\) and scalar extension over \(K\) is faithful.

\emph{Reducedness.}
Tensoring the injection \(R\hookrightarrow\Frac R\) with
\(\mathfrak S\) over \(K\) is injective. The finitely generated field
\(\Frac R\) has a transcendence basis \(\mathbf d\) over \(K\) and
is a finite separable extension of \(K(\mathbf d)\).
Choose a primitive element with monic minimal polynomial \(f(Y)\).
With \(A_0=\mathfrak S\otimes_K K(\mathbf d)\), we have
\[
 \mathfrak T\hookrightarrow A_0[Y]/(f)
     \hookrightarrow(\Frac A_0)[Y]/(f).
\]
Indeed \(A_0\) is a localization of the polynomial ring over
\(\mathfrak S\) in the variables \(\mathbf d\) at the nonzero
polynomials over \(K\). The second injection follows from freeness
in the power basis for a monic polynomial. A B\'ezout identity for
\(f,f'\) over \(K(\mathbf d)\) survives in \(\Frac A_0\), so the
last quotient is a product of fields. It follows that
\(\mathfrak T\) is reduced, \(J\) is radical, and so is \(J_0\) by
contraction.

\emph{Independence before evaluation.}
Every \(C_*\)-point of \(J_0\) has the form
\((C,(\det C)^{-1})\) with \(C\in\operatorname{GL}_r(C_*)\), since
\(v\det\mathbf U-1\in J_0\). We claim the columns \(Cc\) for these
points span \(C_*^r\). Otherwise some nonzero row \(u\in C_*^{1\times r}\)
annihilates all of them. The polynomial \(u\mathbf Uc\) then lies in
\(J_0\) by the Nullstellensatz, radicality and algebraic closedness
of \(C_*\). In \(\mathfrak T\) this gives
\[
 0=uC_Tc=uF_*^{-1}(1\otimes h).
\]
The entries of \(h\) in \(R\) are \(K\)-linearly independent.
Tensoring the injective map \(K^r\to R\) sending the standard basis
to these entries with \(\mathfrak S\) preserves injectivity. The
display therefore forces \(uF_*^{-1}=0\), an impossibility.

Choose \(r\) points with columns \(C_1c,\ldots,C_rc\) forming a
basis. In \eqref{df:descent} evaluation at each point on the second
factor defines an \(\mathfrak S\)-algebra map
\(\mathfrak T\to\mathfrak S\) commuting with both pairs of
derivations. Restriction along \(b\mapsto1\otimes b\) gives a
differential map \(\iota_i\) on \(R\) with
\(\widehat T_i=F_*C_i\). Its kernel is a proper
\(\partial_w\)-stable ideal, zero by Lemma~\ref{simplicity}. Thus
\[
 \mathcal Y=F_*(C_1c,\ldots,C_rc)
\]
is invertible, and \(\widehat T_i\) has entries in \(\mathfrak B_D\).
Precompose \(\iota_i\) with the differential automorphism \(T\mapsto Tg\)
of \(R\). All identities of the original triple hold in the image.
Rescaling \(G,\lambda\) as in Section~\ref{move:tay} yields
\eqref{df:triple} and \eqref{form:system}.
\end{proof}

\begin{remark}\label{form:log}
For a group index \((Q,\alpha)\) occurring in \(\widehat T_i\)
write its coefficient as \(\sum_{j=0}^m A_j\ell^j\) with
\(A_m\ne0\) over \(\mathcal P_D\). In
\(\partial_x\widehat T_i=M_x\widehat T_i\), multiplication by
\(M_x\) preserves the index and cannot increase the degree in
\(\ell\). At that index the coefficient of \(\ell^{m+1}\) gives
\[
 (\partial_x\alpha)A_m=0 .
\]
Hence every such \(\alpha\) is constant under \(\partial_x\).

Let \(\mathfrak H\) be the field generated over \(\mathcal P_D\)
by the monomials occurring in all the \(\widehat T_i\). Their two
logarithmic derivatives lie in \(\mathcal P_D\), so \(\mathfrak H\)
is a differential field. The independence of the group basis makes
\(\ell\) transcendental over \(\mathfrak H\), as one sees by clearing
denominators in a proposed relation and collecting indices.
The field \(\mathfrak H(\ell)\) contains every \(\iota_i(R)\) and
has joint constants \(C_*\) because it lies in \(\mathfrak S_D\)
and contains \(D\). On this field the derivation \(\partial_\ell\)
fixing \(\mathfrak H\) and sending \(\ell\) to one has kernel
\(\mathfrak H\). It commutes with \(\partial_x,\partial_t\) on the
generators and hence on the field. It kills \(\kappa\), \(K\) and
\(C_*\), so it also commutes with \(\partial_z,\partial_w\).
The restriction on the exponents matters because in the full field
one has
\[
 [\partial_\ell,\partial_x]t^\alpha=(\partial_x\alpha)t^\alpha .
\]
Lemma~\ref{average} thus applies with \(\mathcal D=\partial_\ell\).
We postpone averaging until after using the quadratic relations at
individual points of the orbit.
\end{remark}

\subsection{Exclusion of exponential factors}

\begin{lemma}\label{fs:exponential}
For every column \(\widehat T_i g c\) in
Proposition~\ref{form:columns}, the entries of \(Z,G,\lambda\) are
finite sums of \(t^\beta f_\beta\) with
\(\beta\in\mathcal C\), \(\partial_x\beta=0\) and
\(f_\beta\in D((t))[\ell]\).
\end{lemma}
\begin{proof}
\emph{An extreme index.}
By \eqref{df:triple} the entries lie in \(\mathfrak B_D\) and all
their indices satisfy Remark~\ref{form:log}. Take the union of the
supports of these entries. Suppose some index has \(Q\ne0\).
Choose a real-valued additive weight on the rational span of the
finite support whose maximum is positive and attained at a unique
index \((Q,\alpha)\) with \(Q\ne0\). To do so, take a rational-linear
functional on the span of the exponential parts that is positive
on one nonzero part and pull it back by projection. Its maximum is
positive and all indices with exponential part zero have weight
zero. A sufficiently small perturbation on the full span retains
this strict separation from the maximum. We can avoid all ties by
avoiding the finitely many proper hyperplanes defined by pairwise
differences of indices.

Let \(Z_*,G_*,\lambda_*\) be the coefficients at this maximizing
index, some possibly zero. In the product \(Z\cdot G\) a pair
contributing to \((2Q,2\alpha)\) must have both weights maximal by
additivity, so its two indices both equal \((Q,\alpha)\).
The doubled index has weight greater than the maximum and is absent
from \(\lambda\). Consequently \(Z_*\cdot G_*=0\).
The linear equations can be read at the maximizing index itself,
since \(H\) has index zero and derivatives preserve indices.
Dividing out the monomial and using \(\partial_x\alpha=0\) gives
\begin{equation}\label{form:top}
 \begin{gathered}
 H\cdot Z_*=H\cdot G_*=Z_*\cdot G_*=0,\\
 D_\nu Z_*=\lambda_*H,\qquad D_\xi G_*=\lambda_*H,\\
 D_\nu=\tfrac12(\partial_x+Q_x)+(\partial_t+Q_t+\alpha/t),\\
 D_\xi=\tfrac12(\partial_x+Q_x)-(\partial_t+Q_t+\alpha/t).
 \end{gathered}
\end{equation}
Here \(Q_x,Q_t\) denote ordinary derivatives of the finite Puiseux
polynomial \(Q\) and act by multiplication in the operators.

\emph{Inverting the two operators.}
Choose a common ramification index \(e\) for these coefficients and
\(Q\). We work temporarily in \(D[\ell]((t^{1/e}))\), which is
complete for the order \(v=\ord_t\) and allows the degrees in
\(\ell\) to grow with the exponent. The order of zero is \(+\infty\),
and the order of a vector is the minimum of its component orders.
Write \(v(Q_t)=-m\). Since \(Q\) is nonzero with strictly negative
exponents, \(m>1\) and \(v(Q_x)\ge v(Q)=1-m\).
Set \(D_+=D_\nu\), \(D_-=D_\xi\), and decompose
\[
 D_\pm=A_\pm+B_\pm,\qquad A_\pm f=\pm Q_t f,\qquad
 \mathcal N_\pm=A_\pm^{-1}B_\pm .
\]
The operators \(A_\pm\) are invertible since \(Q_t\) is a nonzero
Puiseux series. On a term \(t^p P(\ell)\) differentiation in \(t\)
gives \(t^{p-1}(pP+\partial_\ell P)\), and \(\partial_x\) acts only
on the coefficients of \(P\). Thus
\[
 \begin{aligned}
 v(B_\pm f)&\ge v(f)+\min\{0,1-m,-1\},\\
 v(\mathcal N_\pm f)&\ge v(f)+\varepsilon,\qquad
       \varepsilon=\min\{m-1,1\}>0 .
 \end{aligned}
\]
Since \(D_\pm=A_\pm(I+\mathcal N_\pm)\), the two-sided inverse is
\[
 D_\pm^{-1}=\sum_{k\ge0}(-\mathcal N_\pm)^k A_\pm^{-1},\qquad
 v(D_\pm^{-1}f)=v(f)+m\quad(f\ne0).
\]
Indeed multiplying the partial geometric sum through \(k=n\) on
either side by \(I+\mathcal N_\pm\) gives
\(I-(-\mathcal N_\pm)^{n+1}\). The error tends coefficientwise to
zero by the strict increase of order. All operators involved are
continuous for this order by the estimates, and only the first
summand contributes at order \(v(f)+m\).

\emph{Expansion in derivatives of \(H\).}
If \(\lambda_*=0\), invertibility in \eqref{form:top} forces
\(Z_*=G_*=0\), contradicting the choice of index. Put
\[
 \rho=v(\lambda_*),\qquad
 u_i=(-1)^iD_\nu^{-i-1}\lambda_*,\qquad
 v_j=(-1)^jD_\xi^{-j-1}\lambda_*\qquad(i,j\ge0).
\]
Repeated inversion gives \(v(u_i)=\rho+(i+1)m\) and
\(v(v_j)=\rho+(j+1)m\). We claim
\begin{equation}\label{df:expansion}
 Z_*=\sum_{i\ge0}u_i\partial_\nu^i H,\qquad
 G_*=\sum_{j\ge0}v_j\partial_\xi^j H .
\end{equation}
All derivatives of \(H\) are regular by its power series expansion
and \eqref{df:directions}. Hence the sums converge in the stated
ring. The multiplication terms in \(D_\nu\) act once in
\(D_\nu(uf)=(D_\nu u)f+u\partial_\nu f\). Since
\(D_\nu u_0=\lambda_*\) and \(D_\nu u_i=-u_{i-1}\) for \(i\ge1\),
successive terms cancel to give
\[
 D_\nu\left(\sum_{i=0}^k u_i\partial_\nu^iH\right)
      =\lambda_*H+u_k\partial_\nu^{k+1}H .
\]
The error has order at least \(\rho+(k+1)m\), tending to infinity.
For the other sum \(D_\xi v_0=\lambda_*\) and
\(D_\xi v_j=-v_{j-1}\) give the error \(v_k\partial_\xi^{k+1}H\)
with the same estimate. Uniqueness under inversion proves
\eqref{df:expansion}.

\emph{Comparison of the orders.}
The first line of \eqref{form:top} yields
\[
 (Z_*-u_0H)\cdot(G_*-v_0H)=u_0v_0s .
\]
The right side has order exactly \(2\rho+2m+q\).
By \eqref{df:expansion} the left side is a sum over \(i,j\ge1\).
In \(s=A(\xi)^2+2A(\xi)\cdot B(\nu)+B(\nu)^2\), only the mixed
term contributes to a derivative involving both variables. Hence
\[
 2\partial_\nu^iH\cdot\partial_\xi^jH
      =\partial_\nu^i\partial_\xi^j s,\qquad i,j\ge1 .
\]
Each differentiation lowers order by at most one. The summand
with indices \(i,j\) has order at least
\[
 2\rho+(i+j+2)m+q-i-j
      =2\rho+2m+q+(m-1)(i+j)>2\rho+2m+q .
\]
These bounds tend to infinity with \(i+j\), so their sum cannot
have the order of the right side. This contradiction excludes all
nonzero \(Q\). Finally, for \(Q=0\), group the Puiseux powers
\(t^{j/e}\) by \(j\) modulo \(e\). Each class contributes a term
\(t^{\alpha+a/e}f_{\alpha+a/e}\) with \(0\le a<e\) and
\(f_{\alpha+a/e}\in D((t))[\ell]\). The new exponent is still
constant under \(\partial_x\).
\end{proof}

\subsection{A criterion for uniform pole bounds}

Take a \(\Q\)-linear map \(\chi\) from the rational span of \(1\)
and the exponents into \(\R\), with \(\chi(1)=1\). Expand the
Laurent coefficients of Lemma~\ref{fs:exponential} and collect equal
powers to write \(f=\sum_\beta t^\beta P_\beta(\ell)\). We compare
coefficients at distinct exponents separately, even when the exponents
have equal \(\chi\)-values. Define
\[
 v_\chi(f)=\min_{P_\beta\ne0}\chi(\beta),\qquad
 v_\chi(0)=+\infty .
\]
For vectors use the minimum over components. The support is contained
in finitely many classes modulo \(\Z\), each bounded below in integer
steps. Thus every nonempty subset of the support has a least order.
At each exponent a product coefficient is a finite sum, because
there are finitely many pairs of classes and in each pair both
integer indices are bounded below. In particular
\(v_\chi(fg)\ge v_\chi(f)+v_\chi(g)\).
Call a nonzero term \emph{ordinary} if its exponent is a nonnegative
integer and its coefficient is independent of \(\ell\).

\begin{lemma}\label{form:regular}
If \(\lambda\) for an orbit column \(\widehat T_i g c\) has no term
of negative order, then \(Z,G,\lambda\) have entries in \(D[[t]]\).
If the hypothesis holds for all \(r\) columns of \(\mathcal Y\), the
\(t\)-adic valuations of all entries of \(P_j\) under
\eqref{form:valuation} have a common lower bound for \(j\ge0\).
\end{lemma}
\begin{proof}
Suppose \(Z\) or \(G\) has a term of negative order and choose
\(t^\beta P(\ell)\) of least order in that vector. The exponent
\(\beta\) is nonzero, so the transverse part of the corresponding
derivative \(Z_\nu\) or \(G_\xi\) contributes
\[
 \pm t^{\beta-1}\bigl(\beta P+\partial_\ell P\bigr)\ne0 .
\]
Indeed the leading coefficient of \(P\) is multiplied by \(\beta\).
No other exponent shifts to \(\beta-1\). The tangential derivative
\(\partial_x/2\) cannot contribute at this lower order, since all
exponents are \(\partial_x\)-constant. This contradicts
\(Z_\nu=G_\xi=\lambda H\), whose right side has nonnegative order.
Thus both vectors have nonnegative order.

If either vector has a nonordinary term, take the least order \(b\)
of all such terms in the two vectors. Every nonordinary term in
\((Z\cdot G)H\) has order at least \(b\), since products of ordinary
terms are ordinary and every factor has nonnegative order.
Differentiation in \(t\) of a nonordinary term of order \(b\) gives
a nonordinary term of order \(b-1\). Indeed a nonintegral exponent
remains nonintegral, a positive integer exponent preserves positive
logarithmic degree, and at exponent zero a nonconstant polynomial
has nonzero derivative multiplying \(t^{-1}\). No other transverse
derivative can cancel this term. Ordinary terms have ordinary
derivatives, and the tangential derivative of a nonordinary term
cannot have order below \(b\). This contradicts
\(Z_\nu=G_\xi=(Z\cdot G)H\). Thus \(Z,G\) are ordinary and so is
\(\lambda=Z\cdot G\).

Now take the original \(r\) columns with \(g=I_r\).
Undoing the factors \(\kappa\) in \(G,\lambda\) preserves \(D[[t]]\)
because \(\kappa\) is a unit there. Both original derivations in
\eqref{df:directions} preserve that ring. The fixed expressions for
\(h\) involve finitely many derivatives of the unscaled triple with
coefficients in \(K\subset D((t))\). Thus
\(\mathcal Y=(\iota_1(h),\ldots,\iota_r(h))\) has entries in
\(D((t))\). It is invertible over that field by
Proposition~\ref{form:columns} and the determinant formula.
All the embeddings agree on \(K\), so applying them to
\(\partial_w^jZ=P_j h\) gives, before any averaging,
\[
 P_j\mathcal Y=
 \bigl(\partial_w^j\iota_1(Z),\ldots,\partial_w^j\iota_r(Z)\bigr)
     \in D[[t]]^{N\times r}.
\]
Right multiplication by the fixed inverse yields
\[
 \min_{i,k}\ord_t(P_j)_{ik}
      \ge\min_{i,k}\ord_t(\mathcal Y^{-1})_{ik}
                  \qquad(j\ge0).
\]
This bound is uniform in \(j\) for the chosen transverse embedding.
\end{proof}

\section{Two primitives and the leading exponent}\label{mom:two}

\begin{proposition}[Regularity at a moving divisor]\label{mom:ordinary}
For every embedding \eqref{form:valuation}, every \(i\), and every
\(g\in\Gamma_{\R}\), the triple \(Z,G,\lambda\) associated with
the column \(\widehat T_i g c\) of Proposition~\ref{form:columns}
has all its entries in \(D[[t]]\).
\end{proposition}

By Lemma~\ref{form:regular} it suffices to exclude negative order
in \(\lambda\). We shall prove the proposition in three steps.
In this section we integrate the two vector equations separately.
Normality determines the order of contact, and the metric identity
expresses each coefficient of \(\lambda\) in terms of pairs of
parameters. In Section~\ref{mom:critical} we use these two constraints
to show that a singular column would have leading exponent \(-d-2\).
We call this the \emph{critical pole}. The argument still permits
logarithms at higher powers of \(t\). Section~\ref{mom:res} will
use two coefficients of \(\lambda\), Lemma~\ref{average}, and a
residue calculation to exclude the critical pole.

\subsection{A common order and the support of a column}

Fix the transverse embedding. The order must apply simultaneously
to all the real translates of \(c\) and to the \(r\) embeddings of
Proposition~\ref{form:columns}. Choose a basis \(v_1,\dots,v_h\)
of \(V_{\R}\) in \(\Gamma_{\R}c\). For each pair \(i,j\) choose
one representative of each exponent class modulo \(\Z\) in the
triple of \(\widehat T_i v_j\). Lemma~\ref{fs:exponential} makes
the union \(S_{\mathrm{exp}}\) of these sets finite. Set
\[
                     K_{\mathrm{exp}}=\Q(S_{\mathrm{exp}}).
\]
Every exponent of any orbit triple belongs to \(S_{\mathrm{exp}}+\Z\), since
forming a linear combination can only remove exponents from the
union of the supports. In particular all these exponents and
their integer translates lie in \(K_{\mathrm{exp}}\).

Choose an embedding \(\jmath\colon K_{\mathrm{exp}}\hookrightarrow\C\).
Indeed, a finite transcendence basis can be sent to algebraically
independent complex numbers, and the resulting embedding extends
over the algebraic part since \(\C\) is algebraically closed.
Write \(\Re a=\Re\jmath(a)\), \(\Im a=\Im\jmath(a)\). The map
\(\Re\) is additive and sends \(1\) to \(1\), as required in
Lemma~\ref{form:regular}. For generalized series in this and
the next two sections, \(\ord_t f\) means \(v_\chi(f)\)
with \(\chi(a)=\operatorname{Re}(\jmath(a))\). This agrees with the usual
order on Laurent and Puiseux series. For \(m\in\Z\),
\[
        \jmath(a)-\jmath(b)=m\quad\Longleftrightarrow\quad a-b=m.
\]
The map \(\jmath\) need not fix the complex constants in its domain.
We use it on the exponent field alone. The coefficients in \(D\)
and the real orbit vectors retain their original meanings.

Fix one column. In the coordinates
\[
 \xi=x-t/2,\qquad \nu=x+t/2,\qquad x=(\xi+\nu)/2,\qquad t=\nu-\xi
\]
we write \(B(\nu)\) for the result of the substitution
\(\eta=\varphi(\nu)\) and put
\[
 H=H(\xi,\nu)=A(\xi)+B(\nu),\qquad
 s=s(\xi,\nu)=H\cdot H,\qquad q=\ord_t s.
\]
Here and below we abbreviate \(U\cdot U\) to \(U^2\) for vectors.
The equations used in this section are
\begin{equation}\label{mom:system}
 Z_\nu=G_\xi=\lambda H,\qquad Z\cdot H=G\cdot H=0,
 \qquad Z\cdot G=\lambda .
\end{equation}

\begin{definition}\label{fs:parameter}
Combine equal powers of \(t\) and put
\(L_a=[t^{-a-1}]\lambda\in D[\ell]\). Write
\[
 \mathscr A=\{a\in K_{\mathrm{exp}}\mid L_a\ne0\},\qquad
 \lambda=\sum_{a\in\mathscr A} t^{-a-1}L_a(\ell).
\]
An element of \(\mathscr A\) is a \emph{parameter}. A parameter \(a\)
is \emph{leading in its class} if
\(\mathscr A\cap(a+\Z)\subseteq a-\Z_{\ge0}\).
For \(a\in\mathscr A\) let \(m_a=\deg_\ell L_a\) and
\(\operatorname{lc}(L_a)=[\ell^{m_a}]L_a\).
\end{definition}

Each nonempty class in Definition~\ref{fs:parameter} has a unique
leading parameter. In fact the
Laurent series for a single class has exponents bounded below by
an integer translate of its representative, and the shift
\(a\mapsto-a-1\) reverses the order in that class. Since there
are only finitely many classes, every nonempty subset of
\(\mathscr A\) has a largest real part, attained at finitely many
parameters. Distinct classes can attain the same real part.
Throughout the proof by contradiction we assume
\begin{equation}\label{fs:negative}
                 A_*=\max_{a\in\mathscr A}\Re a>-1 .
\end{equation}
In particular \(\lambda\ne0\) and \(\ord_t\lambda=-A_*-1<0\).

\subsection{Endpoint coordinates and formal primitives}

All series operations below take place on finite sums of the
expressions \(t^\beta f_\beta\) of Lemma~\ref{fs:exponential},
where \(f_\beta\in D((t))[\ell]\) and integer shifts of \(\beta\)
are absorbed into \(f_\beta\). Multiplication adds the exponents.
For each pair of classes, the coefficient of a given power is a
finite Laurent convolution. The \(x\)-derivation acts on coefficients,
and the \(t\)-derivation is given by
\begin{equation}\label{dm:deltat}
 \partial_t\big(t^\gamma P(\ell)\big)
     =t^{\gamma-1}(\partial_\ell+\gamma)P(\ell).
\end{equation}
In particular, a polynomial coefficient at one exponent includes
\emph{all} logarithmic powers at that exponent.

For a choice of sign define
\[
 T_\pm F=\exp(\pm t\partial_x/2)F
        =\sum_{k\ge0}\frac{(\pm1)^k t^k}{2^k k!}\partial_x^kF .
\]
The coefficient of \(t^\gamma\) uses only terms of \(F\) at
\(\gamma-k\), \(k\ge0\). There are finitely many such terms, and
the logarithmic degrees remain bounded. Leibniz's formula gives
\(T_\pm(FG)=(T_\pm F)(T_\pm G)\), and the binomial formula gives
\(T_+T_-=T_-T_+=1\). Differentiating the external \(t^k\) as well
as the input series gives
\[
 \partial_t T_\pm=T_\pm(\partial_t\pm\tfrac12\partial_x),
 \qquad
 \partial_tT_+=T_+\partial_\nu,\qquad
 \partial_tT_-=-T_-\partial_\xi .
\]
In particular \(T_+H=A(x)+B(x+t)\) and
\(T_-H=A(x-t)+B(x)\). The variable \(x\) on the right denotes
the fixed endpoint, respectively \(\xi\) and \(\nu\).

For \(P\in D[\ell]\) and \(c\ne0\) set
\[
 J_cP=\sum_{h\ge0}(-1)^hc^{-h-1}\partial_\ell^hP,\qquad
 J_0\!\left(\sum_{h\ge0}p_h\ell^h\right)
          =\sum_{h\ge0}\frac{p_h}{h+1}\ell^{h+1}.
\]
The sums terminate. For \(c\ne0\), cancellation of consecutive
terms gives \((\partial_\ell+c)J_c=J_c(\partial_\ell+c)=1\).
For \(c=0\) we have \(\partial_\ell J_0=1\) and
\(J_0\partial_\ell P=P-P(0)\). Define a primitive in the variable
\(u\), with output variable \(t\), by
\begin{equation}\label{dm:primitive}
 \mathcal I_u\big(u^{j-a-1}P(\ell_u)\big)
       =t^{j-a}(J_{j-a}P)(\ell),\qquad \ell_u=\log u .
\end{equation}
For a nonzero input polynomial of degree \(m\), the output
polynomial has degree \(m\) and leading coefficient
\(\operatorname{lc}(P)/(j-a)\) if \(j\ne a\). We call \(j=a\)
a \emph{resonance}. In this case the degree is \(m+1\), the
leading coefficient is \(\operatorname{lc}(P)/(m+1)\), and the
constant coefficient is zero. Equation~\eqref{dm:deltat} verifies
the primitive term by term. It increases the exponent by one and
the logarithmic degree by at most one, hence stays in the same
ring. Its only ambiguity at a fixed endpoint is addition of an
element of \(D\), by Lemma~\ref{form:constants}. On translating back
to the midpoint, such an element becomes a series in \(D[[t]]\).

\subsection{Elimination of the two vector primitives}

Take primitives \(\sigma_\nu=\lambda,\ \tau_\xi=\lambda\) with
the constant set equal to zero at the respective fixed endpoint.
Put \(Y=Z-\sigma H,\ W=G-\tau H\). The cross terms in
\(Y\cdot W\) vanish by normality in \eqref{mom:system}, so
\begin{equation}\label{mom:shift}
                       \lambda=Y\cdot W-\sigma\tau s .
\end{equation}
To evaluate both integrals at the same midpoint, set
\[
 \begin{aligned}
 \Lambda_+&=\sum_{a\in\mathscr A}
        u^{-a-1}e^{(u-t)\partial_x/2} L_a(\ell_u),\\
 \Lambda_-&=\sum_{b\in\mathscr A}
        v^{-b-1}e^{(t-v)\partial_x/2} L_b(\ell_v).
 \end{aligned}
\]
These exponentials are formal Taylor series. For instance, the
degree \(h\) term of the first translation acts on \(L_a\) by
\((u-t)^h\partial_x^h/(2^hh!)\). An integral in \(u\) treats
\(t,\ell,v,\ell_v\) as external variables. In particular,
\begin{equation}\label{dm:separate}
 \begin{aligned}
 &\mathcal I_u\mathcal I_v
    \big(u^{i-a-1}v^{j-b-1}t^kP(\ell_u)Q(\ell_v)\big)\\
 &\qquad=t^{i+j+k-a-b}(J_{i-a}P)(\ell)(J_{j-b}Q)(\ell).
 \end{aligned}
\end{equation}
This identity is symmetric under interchange of the two integrations.
If \(i=a,\ j=b\), the logarithmic factor for
\(P(\ell_u)=\ell_u^p,\ Q(\ell_v)=\ell_v^r\) is
\(\ell^{p+r+2}/((p+1)(r+1))\). The two logarithms are identified
only after their respective primitives have been taken.

\begin{lemma}\label{fs:kernel}
The part of the right side of \eqref{mom:shift} involving two
integrations is
\begin{equation}\label{mom:double}
 \begin{aligned}
 &-\tfrac12\mathcal I_u\mathcal I_v
                    \big(\Lambda_+\Lambda_-\mathscr K\big),\\
 \mathscr K={}&s(\nu-v,\xi+u)-s(\xi,\xi+u)\\
              &{}-s(\nu-v,\nu)-s(\xi,\nu).
 \end{aligned}
\end{equation}
For an ordered pair \(a,b\in\mathscr A\) the possible exponents
belong to \(q-a-b+\Z_{\ge0}\). A term with one integration constant
and parameter \(a\) has order at least \(1-\Re a\). A term with
two constants has order at least zero. Consequently
\begin{equation}\label{mom:bound}
              \text{under \eqref{fs:negative},}\qquad A_*\ge q+1 .
\end{equation}
\end{lemma}

\begin{proof}
At fixed \(\xi\), the pair of endpoints at separation \(u\) is
\((\xi,\xi+u)\) with midpoint \(x+(u-t)/2\). At fixed \(\nu\) the
corresponding pair is \((\nu-v,\nu)\) with midpoint \(x+(t-v)/2\).
Thus applying \(T_+\) before taking the first primitive and \(T_-\)
afterwards gives \(\sigma=\mathcal I_u\Lambda_+\). In reverse order
the identity \(\partial_tT_-=-T_-\partial_\xi\) gives
\(\tau=-\mathcal I_v\Lambda_-\).
The same calculation for \(\lambda H\) gives
\[
 \begin{aligned}
 Z&=T_-z_0+\mathcal I_u\big(\Lambda_+H(\xi,\xi+u)\big),\\
 G&=T_+g_0-\mathcal I_v\big(\Lambda_-H(\nu-v,\nu)\big),
                 \qquad z_0,g_0\in D^N .
 \end{aligned}
\]
Subtracting the multiples of \(H(\xi,\nu)\) removes the fixed
summands \(A(\xi)\) and \(B(\nu)\), respectively. Hence
\[
 \begin{aligned}
 Y&=T_-z_0+\mathcal I_u(\Lambda_+\Delta B),
 &\Delta B&=B(\xi+u)-B(\nu),\\
 W&=T_+g_0-\mathcal I_v(\Lambda_-\Delta A),
 &\Delta A&=A(\nu-v)-A(\xi).
 \end{aligned}
\]
By \eqref{dm:separate}, the two terms with two integrations in
\eqref{mom:shift} have combined integrand
\(\Lambda_+\Lambda_-(s-\Delta A\cdot\Delta B)\).
The identity
\[
 \begin{aligned}
 2\Delta A\cdot\Delta B
 &=(H+\Delta A+\Delta B)^2-(H+\Delta A)^2\\
 &\qquad{}-(H+\Delta B)^2+H^2
 \end{aligned}
\]
shows that \(2\Delta A\cdot\Delta B-2s=\mathscr K\), including the
minus sign on the last term of \eqref{mom:double}.

To justify the combination coefficientwise, fix two classes with
leading parameters \(a',b'\). A Taylor monomial \(u^iv^jt^k\)
in the product of the kernel and the translations can contribute
to \(t^{k'-a'-b'}\) only if
\[
                  (a'-a)+(b'-b)+i+j+k=k'.
\]
The five summands are nonnegative integers. For a given \(k'\)
there are finitely many choices, each involving finitely many
Taylor coefficients, and there are finitely many pairs of classes.
This argument also applies when either integration is resonant.

In midpoint coordinates \(s\) is divisible by \(t^q\) already
in \(\Omega[[x,t]]\), since every lower coefficient in
\(\Omega[[x]]\) vanishes in the coefficient field. The inverse
linear substitution gives
\[
 s(\xi,\nu)=(\nu-\xi)^q S(\xi,\nu),
 \qquad S\in\Omega[[\xi,\nu]],\qquad S(x,x)\ne0.
\]
The differences of the two arguments of \(s\) in
\eqref{mom:double} are \(u+v-t,\ u,\ v,\ t\), respectively.
The total degree in \(u,v,t\) of each summand is at least \(q\),
and translation adds only nonnegative degrees. Formula
\eqref{dm:separate} now gives the asserted set of exponents.
Similarly \(\Delta B\) is divisible by \(u-t\) and \(\Delta A\)
by \(t-v\). The terms with one constant therefore have exponents
in \(1-a+\Z_{\ge0}\), and \(T_-z_0\cdot T_+g_0\) is ordinary.

Under \eqref{fs:negative} we have
\(-A_*-1<\min(0,1-A_*)\). To produce any term of least order
on the left of \eqref{mom:shift}, some double integral must reach
that order. Thus \(q-2A_*\le -A_*-1\), proving \eqref{mom:bound}.
\end{proof}

\subsection{Normality and the squared chords}

Write \(C=S(x,x)\) for the nonzero diagonal coefficient in the
factorization of \(s\) above. Equivalently,
\[
 C=[t^q]s(x,x+t)=[t^q]s(x-t,x)
   =[t^q]s(x-t/2,x+t/2).
\]
Indeed, the three substitutions give the same constant term in
the factor \(S\). Let \(d\) denote the order in \(h\) of
\((A(x+h)-A(x))^2\), with \(d=\infty\) if the square vanishes
identically. For finite \(d\), the order is at least two, and
interchanging the two arguments preserves the square and
multiplies its leading coefficient by \((-1)^d\). Thus \(d\)
is even. By \eqref{chords} the two squared chords have the same
order, and in the finite case their leading coefficients are
\[
 D_A=[h^d](A(x+h)-A(x))^2=1,\qquad
 D_B=[h^d](B(x+h)-B(x))^2=\varphi'(x)^d .
\]
The change of parameter in \(B\) replaces the original difference
by \(\varphi(x+h)-\varphi(x)=h\varphi'(x)+O(h^2)\).
Here \(\varphi'(x)\ne0\) in \(\Omega((x))\).

\begin{lemma}\label{fs:normality}
Under \eqref{fs:negative} one has \(q=d<\infty\). Every leading
parameter \(a\) such that \(d-a\notin\Z_{\ge0}\) satisfies
\begin{equation}\label{mom:R}
 R_d(a):=\frac{(2a-d)\prod_{j=1}^{d-1}(a-j)}{d!}
        =\frac{D_B}{C}=\frac{D_A}{C}=\frac1C .
\end{equation}
In particular \(C\in K_{\mathrm{exp}}\) and
\(\varphi(x)=\epsilon x\) with \(\epsilon\in\C,\ \epsilon^d=1\).
\end{lemma}

\begin{proof}
At fixed \(\xi\), twice the scalar product in the integral for
\(Z\cdot H\) has kernel
\[
 \begin{aligned}
 K_B(u,t)&=2H(\xi,\xi+u)\cdot H(\xi,\xi+t)\\
         &=s(\xi,\xi+u)+s(\xi,\xi+t)
                    -(B(\xi+u)-B(\xi+t))^2.
 \end{aligned}
\]
The corresponding kernel \(K_A(v,t)\) for \(G\cdot H\) at fixed
\(\nu\) is
\[
 K_A(v,t)=s(\nu-v,\nu)+s(\nu-t,\nu)
                   -(A(\nu-v)-A(\nu-t))^2.
\]
Set \(r_0=\min(q,d)\). Both kernels have total degree at least
\(r_0\). For \(K_B\) write the part of degree \(r_0\) as
\(\sum_{j=0}^{r_0}k_j u^jt^{r_0-j}\) and set
\(P_B(y)=\sum_j k_j y^j\). The factorization of \(s\) and the
analogous factorization of the squared chord give
\[
 P_B(y)=
 \begin{cases}
 C(y^q+1),&q<d,\\
 -D_B(y-1)^d,&d<q,\\
 C(y^d+1)-D_B(y-1)^d,&q=d.
 \end{cases}
\]
For \(P_A\) the formula is identical with \(D_A\) in place of
\(D_B\), since the chord there has difference \(t-v\) and the
finite order \(d\) is even.

Fix a leading parameter \(a\) with \(r_0-a\notin\Z_{\ge0}\).
Consider the coefficient of \(t^{r_0-a}\) in twice the first
normality equation at the fixed endpoint. The integration constant
paired with \(H\) has only nonnegative integral exponents. An
input \(b\) to the integral can contribute only at
\(r_0-b+k\), with \(k\ge0\) integral. Equality of exponents forces
\(b=a+k\). Since \(a\) leads its class, we have \(b=a,\ k=0\).
This also forces the translation of \(L_a\) to have degree zero.
It follows that
\[
                   \sum_{j=0}^{r_0} k_j J_{j-a}L_a=0 .
\]
The restriction on \(r_0-a\) excludes every resonance \(a=j\)
for \(0\le j\le r_0\). Take the coefficient of \(\ell^{m_a}\)
and divide by \(-\operatorname{lc}(L_a)/a\). The result is
\(\mathcal E_a(P_B)=0\), where the linear functional on polynomials
of degree at most \(r_0\) is determined by
\begin{equation}\label{dm:moment}
 \mathcal E_a(y^j)=\frac{a}{a-j},\qquad
 \mathcal E_a((y-1)^m)=\frac{m!}{\prod_{j=1}^m(a-j)} .
\end{equation}
For the second identity, first take a real variable \(a>r_0\).
Integration against \(ay^{-a-1}\,dy\) on \([1,\infty)\) gives
the stated monomial values. Integration by parts \(m\) times
gives the displayed value on \((y-1)^m\), with empty product
one for \(m=0\). Both expressions are rational in \(a\), so the
identity holds in the coefficient field wherever the denominators
are nonzero. The second normality equation changes the sign of
the entire primitive and gives \(\mathcal E_a(P_A)=0\).

Choose \(a\) with \(\Re a=A_*\). It leads its class, and
\(\Re a\ge q+1>r_0\) by \eqref{mom:bound}. If \(q<d\), including
\(d=\infty\), the first equation reads
\[
                 0=C\left(1+\frac a{a-q}\right),
\]
which forces \(2a=q\), contradicting the lower bound. If \(d<q\)
the equation becomes \(0=-D_Bd!/\prod_{j=1}^d(a-j)\), also
impossible. Thus \(q=d<\infty\).

Return to any leading \(a\) with \(d-a\notin\Z_{\ge0}\).
For each \(D_0\in\{D_A,D_B\}\) the moment equation is now
\[
 C\,\frac{2a-d}{a-d}=D_0\,\frac{d!}{\prod_{j=1}^d(a-j)} .
\]
Multiplication by the denominator gives \eqref{mom:R}. At a
maximal parameter this gives \(C=1/R_d(a)\in K_{\mathrm{exp}}\)
and \(\varphi'(x)^d=D_B=D_A=1\). This last equality holds in
\(\Omega((x))\), where \(T^d-1\) splits into linear factors over
the original field \(\C\). One of these factors vanishes at
\(\varphi'(x)\), so \(\varphi'(x)=\epsilon\in\C\).
Since \(\varphi(0)=0\), formal integration gives
\(\varphi(x)=\epsilon x\).
\end{proof}

\subsection{The mixed moment}

We use falling factorials, with \((z)_0=1\) and
\((z)_i=\prod_{h=0}^{i-1}(z-h)\) for \(i\ge1\).
For every integer \(m\ge2\), of either parity, define the rational
function
\begin{equation}\label{dm:mixeddef}
 M_m(a,b)=\sum_{\substack{i,j\ge1\\i+j\le m}}
           \frac{(m)_{i+j}}{(a-1)_i(b-1)_j},\qquad M=M_d .
\end{equation}
It is symmetric in \(a,b\). The two copies of \(\lambda\) in
\eqref{mom:double} are indexed independently, so distinct parameters
give two ordered pairs, whereas equal parameters give one.

\begin{lemma}\label{fs:mixed}
Assume \eqref{fs:negative} and take parameters \(a,b\) outside
\(\{0,\ldots,d-1\}\). At \(t^{d-a-b}\) the contribution of the
ordered pair \((a,b)\) in \eqref{mom:double} has logarithmic degree
at most \(m_a+m_b\). Its coefficient at \(\ell^{m_a+m_b}\) is
\begin{equation}\label{mom:top}
 -\frac{C}{2ab}\big(M(a,b)-2\big)
                  \operatorname{lc}(L_a)\operatorname{lc}(L_b).
\end{equation}
\end{lemma}

\begin{proof}
We have \(q=d\) by Lemma~\ref{fs:normality}. At the specified
exponent only the homogeneous part of degree \(d\) of
\(\mathscr K\) and the degree zero terms of the translations enter.
Replacing \(u,v\) by \(ty,ty'\) in this homogeneous polynomial
and removing \(t^d\) gives
\[
                 C\big((y+y'-1)^d-y^d-(y')^d-1\big).
\]
In particular the pure terms of degree \(d\) cancel before
integration. The degree in each variable is at most \(d-1\),
so the hypotheses exclude resonance even when \(a=d\) or \(b=d\).
Put \(p=y-1,\ p'=y'-1\). The polynomial inside the parentheses is
\[
 (1+p+p')^d-(1+p)^d-(1+p')^d-1
   =-2+\sum_{\substack{i,j\ge1\\i+j\le d}}
                  \frac{(d)_{i+j}}{i!j!}p^i(p')^j .
\]
Equation~\eqref{dm:separate} bounds the logarithmic degree by
\(m_a+m_b\). At that degree, the two primitives act by
\(-\operatorname{lc}(L_a)\mathcal E_a/a\) and
\(-\operatorname{lc}(L_b)\mathcal E_b/b\) in their own variables.
Using \eqref{dm:moment} in degree at most \(d-1\) gives
\(\mathcal E_a\mathcal E_b\) of the last display equal to
\(M_d(a,b)-2\). The remaining factor is \(-C/2\) from
\eqref{mom:double}, proving \eqref{mom:top}.
\end{proof}

\section{Determination of the critical pole}\label{mom:critical}

Continue to assume \eqref{fs:negative}. We know that
\[
          q=d\in2\Z_{\ge1},\qquad A_*\ge d+1,\qquad
          C\in K_{\mathrm{exp}}^\times .
\]
Our first task is to distinguish parameters of the same real part.
For this we need two sign properties of the rational function
\eqref{dm:mixeddef}. In the analytic calculations below we evaluate
the parameters in \(\C\) by the fixed embedding \(\jmath\). Whenever
we compare logarithmic coefficients we first work in \(D\) and
cancel the nonzero leading coefficients there. Only the resulting
identities in \(K_{\mathrm{exp}}\) are transported to \(\C\).

\subsection{Signs of the mixed moment}

\begin{lemma}\label{mom:sign}
For real \(a\ge d+1\) one has the partial fraction expansion
\[
 M(a,b)=\sum_{j=1}^{d-1}\frac{c_j(a)}{b-j},
 \qquad c_j(a)=\frac{d!}{(j-1)!(a-1)_{d-j}}>0 .
\]
Consequently \(\Im M(a,b)\) and \(\Im b\) have opposite signs
when \(\Im b\ne0\). On the diagonal one has
\[
              a=x+i\omega,\quad x\ge d+1,\quad\omega>0
                 \quad\Longrightarrow\quad \Im M(a,a)<0 .
\]
\end{lemma}

\begin{proof}
\emph{Integral representation.}
For real \(a,b>d\) let \(Y,V\) be independent random variables on
\([1,\infty)\) with respective densities \(ay^{-a-1},bv^{-b-1}\).
For
\[
                    F(y,v)=(y+v-1)^d-y^d-v^d+1
\]
the expansion in \(y-1,v-1\) contains only mixed monomials.
By \eqref{dm:moment}, taking their expectations gives
\(\mathbb E[F(Y,V)]=M(a,b)\). Since \(F(y,1)=F(1,v)=0\),
\[
 F(Y,V)=\int_1^Y\!\!\int_1^V
                  d(d-1)(y+v-1)^{d-2}\,dv\,dy .
\]
The integrand is nonnegative. Interchanging integration and
expectation and using
\(\mathbb P(Y\ge y,V\ge v)=y^{-a}v^{-b}\) gives
\begin{equation}\label{mom:int}
 M(a,b)=d(d-1)\int_1^\infty\!\!\int_1^\infty
             y^{-a}v^{-b}(y+v-1)^{d-2}\,dy\,dv .
\end{equation}
For \(\Re a,\Re b>d\), absolute convergence follows by expanding
the polynomial and integrating each monomial in absolute value.
The same expansion expresses the integral as a rational function
of \(a,b\). Its equality with \(M(a,b)\) on the real open rectangle
therefore proves \eqref{mom:int} throughout this complex domain.

To relate this moment to the literature, put
\(r_a=a-d+1\), \(r_b=b-d+1\). With \(u=1-y^{-1}\) and
\(v_1=1-v^{-1}\), formula~\eqref{mom:int} becomes
\[
 \begin{aligned}
 \frac{M_d(a,b)}{d(d-1)}
  &=\int_0^1\!\!\int_0^1
      (1-u)^{r_a-1}(1-v_1)^{r_b-1}(1-uv_1)^{d-2}\,du\,dv_1\\
  &=\frac{1}{r_ar_b}\,
    {}_3F_2\!\left(\begin{matrix}1,1,2-d\\r_a+1,r_b+1\end{matrix};1\right).
 \end{aligned}
\]
The last equality follows from the Euler integral formula in
\cite[Eq.~(3.2)]{KR}. The series terminates at degree \(d-2\).
Indeed, expanding the last factor and using
\(\int_0^1 u^k(1-u)^{r-1}\,du=k!/\prod_{j=0}^{k}(r+j)\)
for \(\Re r>0\) gives the same formula directly.
For integral \(a,b>d\) the double integral is
\(I(0,r_a-1,r_b-1,0,r_a+r_b+d-3)\) in the notation of
Rhin and Viola \cite[Eq.~(1.4)]{RV}. We use the integral to
determine the sign of the imaginary part on the complex diagonal.

\emph{One real argument.}
Expand the last power in \eqref{mom:int} as
\[
 (y+v-1)^{d-2}=\sum_{j=1}^{d-1}
        \binom{d-2}{j-1}(y-1)^{d-1-j}v^{j-1}.
\]
The integral in \(v\) of the \(j\)-th weighted monomial equals
\(1/(b-j)\). In the other factor the substitution \(z=1/y\)
and integration by parts yield
\[
 \begin{aligned}
 \int_1^\infty y^{-a}(y-1)^{d-1-j}\,dy
  &=\int_0^1 z^{a-d+j-1}(1-z)^{d-1-j}\,dz\\
  &=\frac{(d-1-j)!}{(a-1)_{d-j}} .
 \end{aligned}
\]
Multiplying by \(d(d-1)\binom{d-2}{j-1}\) gives \(c_j(a)\).
This proves the partial fraction identity as a rational identity
in \(b\). For real \(a\ge d+1\) every \(c_j(a)\) is positive, so
\[
 \Im M(a,b)=-(\Im b)\sum_{j=1}^{d-1}\frac{c_j(a)}{|b-j|^2}
                 \qquad(\Im b\ne0).
\]

\emph{Two equal arguments.}
Take \(a=b=x+i\omega\) as in the lemma and put \(c=x-d+1\ge2\).
In \eqref{mom:int} use \(r=\log y+\log v,\ u=(\log y)/r\).
The point \(r=0\) has measure zero. For \(0<u<1,\ r>0\) we have
\[
 y=e^{ur},\quad v=e^{(1-u)r},\quad dy\,dv=re^r\,du\,dr,\quad
 y+v-1=e^rh_u(r),
\]
where we extend \(h_u\) evenly to \(\R\) by
\[
 \begin{aligned}
 h_u(r)&=e^{-u|r|}+e^{-(1-u)|r|}-e^{-|r|}\\
       &=1-(1-e^{-u|r|})(1-e^{-(1-u)|r|}).
 \end{aligned}
\]
Thus \(0\le h_u\le1\), and with \(f_u(r)=e^{-c|r|}h_u(r)^{d-2}\)
we obtain
\[
 \frac{M(a,a)}{d(d-1)}
    =\int_0^1\!\int_0^\infty r e^{-i\omega r}f_u(r)\,dr\,du .
\]
Use \(\widehat f(\omega)=\int_{\R}f(r)e^{-i\omega r}\,dr\).
Evenness and the bound \(|rf_u(r)|\le |r|e^{-2|r|}\) give
\[
 \tfrac12\widehat f_u'(\omega)
    =-\int_0^\infty r\sin(\omega r) f_u(r)\,dr
    =\Im\int_0^\infty r e^{-i\omega r} f_u(r)\,dr .
\]
The bound is independent of \(u\), so differentiation and
integration in \(u\) are both justified.

The Fourier transforms of \(e^{-c|r|}\) and \(h_u\), respectively,
are
\[
 F_c(\omega)=\frac{2c}{c^2+\omega^2},\qquad
 H_u(\omega)=2\left(\frac{u}{u^2+\omega^2}
       +\frac{1-u}{(1-u)^2+\omega^2}-\frac1{1+\omega^2}\right).
\]
Both are positive, even and integrable. Their derivatives are
bounded and integrable and are strictly negative for \(\omega>0\).
Here and in the convolution argument we fix \(0<u<1\).
The subsequent integration in \(u\) uses the bound on \(rf_u\)
above and requires no uniform estimate on \(H_u'\).
For \(H_u\), positivity and the derivative sign follow, respectively,
by taking \(p=1\) and \(p=2\) in
\[
 \frac{u}{(u^2+\omega^2)^p}
 +\frac{1-u}{((1-u)^2+\omega^2)^p}
       >\frac1{(1+\omega^2)^p}.
\]
Indeed both denominators on the left are smaller than the one on
the right and the weights sum to one.

If \(F,G\) have these properties and are continuously differentiable,
their convolution is again positive, even and integrable. Boundedness
of \(F'\) allows differentiation under the integral, and
\((F*G)'=F'*G\) is bounded and integrable by the corresponding
bounds on \(F'\) and integrability of \(G\). Since \(F'\) is odd,
\[
 (F*G)'(\omega)=\int_0^\infty F'(r)
                 \big(G(\omega-r)-G(\omega+r)\big)\,dr<0
                      \qquad(\omega>0).
\]
In fact \(|\omega-r|<\omega+r\) for positive \(r,\omega\), so
evenness and strict decrease of \(G\) make the bracket positive.
The Fourier product formula expresses \(\widehat f_u\) as the
convolution of \(F_c\) with \(d-2\) copies of \(H_u\), multiplied
by \((2\pi)^{-(d-2)}\). The factors and their transforms are
integrable for every \(0<u<1\). Thus \(\widehat f_u'(\omega)<0\),
also for \(d=2\) when \(\widehat f_u=F_c\). Integration over \(u\)
proves the diagonal assertion.
\end{proof}

\subsection{Uniqueness at the largest real part}

\begin{lemma}\label{res:dominant}
Under \eqref{fs:negative} there is exactly one parameter \(a\) with
\(\Re a=A_*\). It is an integer \(a\ge d+1\), and \(C=1/R_d(a)\).
If \(a>d+1\), then \(M(a,a)=2\).
\end{lemma}

\begin{proof}
By Lemma~\ref{fs:kernel}, an exponent \(\gamma\) on the right
of \eqref{mom:shift} with
\(\Re\gamma<\min(0,1-A_*)\) must arise from a pair satisfying
\begin{equation}\label{dm:pairs}
 \gamma=d-b-b'+k,\qquad b,b'\in\mathscr A,\qquad k\in\Z_{\ge0}.
\end{equation}
We will use exact equality of exponents in addition to the
inequality of real parts.

\emph{Excluding a nonreal maximal parameter.}
Suppose the finite set of parameters with real part \(A_*\)
contains a nonreal member. Choose \(a\) in that set maximizing
\(|\Im a|>0\) and set \(\gamma=d-2a\). Then
\[
 \Re\gamma=d-2A_*\le -A_*-1<\min(0,1-A_*).
\]
For a pair in \eqref{dm:pairs} we have
\[
             (A_*-\Re b)+(A_*-\Re b')+k=0.
\]
All three summands vanish. The equation
\(\Im b+\Im b'=2\Im a\) now forces both imaginary parts to equal
\(\Im a\), since each has absolute value at most \(|\Im a|\).
Injectivity of \(\jmath\) leaves just \((a,a)\).

On the left of \eqref{mom:shift} the exponent \(\gamma\) would
require the parameter \(2a-d-1\). If \(A_*>d+1\) its real part
exceeds \(A_*\). If \(A_*=d+1\) its real part is \(A_*\) and its
imaginary part has absolute value \(2|\Im a|\). Both possibilities
are excluded. Thus \eqref{mom:top} at degree \(2m_a\) gives
\[
        0=-\frac{C}{2a^2}\big(M(a,a)-2\big)
                              \operatorname{lc}(L_a)^2 .
\]
All factors except \(M(a,a)-2\) are nonzero. The resulting equality
\(M(a,a)=2\) contradicts Lemma~\ref{mom:sign} for \(\Im a>0\),
and also for \(\Im a<0\) by complex conjugation of the rational
function. Hence every maximal parameter is real. They all have
the same image \(A_*\), so there is exactly one, denoted by \(a\).
It leads its class, and \eqref{mom:R} yields \(C=1/R_d(a)\).

If \(a=d+1\) the conclusion follows. Assume henceforth \(a>d+1\).
At \(d-2a<-a-1\) the same real-part comparison leaves only
\((a,a)\), with no term on the left, so again \(M(a,a)=2\).

\emph{Parameters above the threshold.}
Suppose that some nonreal parameter has real part at least \(d+1\).
Choose such a \(b\) of largest real part. Then \(\Re b<a\).
At \(\gamma=d-a-b\) we have \(\Re\gamma\le-a-1\), and a pair in
\eqref{dm:pairs} must contain a nonreal parameter because
\(\Im\gamma\ne0\). Denote that parameter by \(p\) and its partner
by \(p'\). We obtain
\[
              a+\Re b+k=\Re p+\Re p'\le\Re b+a .
\]
Thus \(k=0\), \(p'=a\) by uniqueness, and \(p=b\) by equality of
the exponents. Both orders of this pair occur. The required
parameter on the left would be \(a+b-d-1\), which either has real
part greater than \(a\) or is nonreal with real part \(a\). It is
absent. Summing the two equal contributions in \eqref{mom:top}
and cancelling the leading coefficients gives \(M(a,b)=2\),
contrary to the first sign assertion of Lemma~\ref{mom:sign}.

Every class containing a parameter of real part at least \(d+1\)
therefore has a real leading parameter \(p\ge d+1\).
Equation~\eqref{mom:R} gives \(R_d(p)=R_d(a)\).
All factors \(2p-d,p-1,\ldots,p-d+1\) are positive and strictly
increasing on this interval. Hence \(p=a\), and all parameters
of real part at least \(d+1\) lie in \(a+\Z\).

\emph{The integer constraint.}
The nonzero coefficient \(L_a\) on the left of \eqref{mom:shift}
requires at least one pair in \eqref{dm:pairs} with
\(\gamma=-a-1\). For that pair,
\[
        \Re b+\Re b'=a+d+1+k,\qquad
        \max(\Re b,\Re b')\le a .
\]
Both real parts are at least \(d+1\). Thus \(b,b'\in a+\Z\),
so \(-a-1=d-b-b'+k\in-2a+\Z\). This implies \(a\in\Z\).
\end{proof}

\subsection{The critical coefficient and the remaining exponents}

The only alternative to \(a=d+1\) in Lemma~\ref{res:dominant}
requires an integer \(a>d+1\) with \(M_d(a,a)=2\).
Lemma~\ref{mom:integer} in Appendix~\ref{appendix:integer} excludes
this possibility for every even \(d\ge2\). We next determine the
whole polynomial at the leading power and the support below the
leading parameter.

\begin{proposition}[Form of a singular column]\label{res:critical}
If \(\lambda\) has negative order, then \(Z,G,\lambda\) have only
integral exponents. The unique parameter of maximal real part is
\(a=d+1\), and \(C=1/(d+2)\). The coefficient of \(t^{-d-2}\)
in \(\lambda\) is the nonzero rational constant
\begin{equation}\label{mom:L}
                   L=-\frac{2a^2}{C(M(a,a)-2)} .
\end{equation}
\end{proposition}

\begin{proof}
Lemmas~\ref{res:dominant} and~\ref{mom:integer} give \(a=d+1\).
Since \(\jmath\) is injective and fixes \(\Q\), this identity holds
in the original exponent field. Evaluating \eqref{mom:R} there gives
\[
           C^{-1}=R_d(d+1)
                =\frac{(d+2)\prod_{j=2}^{d}j}{d!}=d+2 .
\]

\emph{The diagonal coefficient.}
When \(a=d+1\), cancellation of \((d)_i\) in \eqref{dm:mixeddef}
reduces the sum for fixed \(i\) to
\(\sum_{j=1}^{d-i}(d-i)_j/(d)_j\).
For \(m=d-i\) the binomial identity
\[
 \sum_{j=1}^m\frac{(m)_j}{(d)_j}
   =\frac{\sum_{j=1}^m\binom{d-j}{d-m}}{\binom d{d-m}}
   =\frac{\binom d{d-m+1}}{\binom d{d-m}}
   =\frac{m}{d-m+1}
\]
follows by summing Pascal's identity. Consequently
\begin{equation}\label{dm:diagonal}
 M(a,a)-2=\sum_{i=1}^{d-1}\frac{d-i}{i+1}-2
          \begin{cases}
          {}=-3/2,&d=2,\\
          {}\ge5/12,&d\ge4 .
          \end{cases}
\end{equation}
Indeed the value at \(d=4\) is \(3/2+2/3+1/4-2=5/12\).
Increasing \(d\) increases every existing summand and adds a
positive summand.

At exponent \(-a-1=d-2a\) the order estimates exclude the terms
with constants, and \eqref{dm:pairs} forces \(k=0\) and both
parameters to be \(a\). In view of \eqref{dm:diagonal} the
coefficient in \eqref{mom:top} is nonzero. The logarithmic degree
on the right is therefore exactly \(2m_a\), whereas the degree on
the left is \(m_a\). Thus \(m_a=0\). With \(L=L_a\in D^\times\)
the entire coefficient equation is
\[
               L=-\frac{C}{2a^2}\big(M(a,a)-2\big)L^2 .
\]
Cancelling \(L\) gives \eqref{mom:L}, which belongs to \(\Q^\times\).

\emph{Exclusion of other exponent classes.}
Suppose \(\mathscr A\setminus\Z\ne\varnothing\), and choose
\(b\) in this set of maximal real part. Then \(\Re b<a\) and
\(b\) leads its class, since a larger member of the class would
again be nonintegral. As \(d-b\notin\Z\), normality gives
\begin{equation}\label{dm:remaining}
                         R_d(b)=d+2 .
\end{equation}
This applies even if \(\Re b\le d\).

At exponent \(-b-1\) in \eqref{mom:shift}, a term involving only
integral parameters and constants is impossible. A single integral
with a nonintegral parameter \(p\) has order at least
\(1-\Re p\ge1-\Re b>-1-\Re b\). For a double integral designate
one nonintegral input by \(p\), and its partner by \(p'\). Then
\[
       d-p-p'+k=-b-1,\qquad
       a+\Re b+k=\Re p+\Re p'\le\Re b+a .
\]
Equality forces \(k=0,\ p'=a,\ p=b\). Both \((a,b)\) and \((b,a)\)
are nonresonant at this power by Lemma~\ref{fs:mixed}. As \(m_a=0\),
comparison at degree \(m_b\) gives
\[
 \operatorname{lc}(L_b)=
 -\frac{CL}{ab}\big(M(a,b)-2\big)\operatorname{lc}(L_b).
\]
Cancel the leading coefficient and use \eqref{mom:L} to obtain
\begin{equation}\label{dm:nondiagonal}
 1=-\frac{CL}{ab}\big(M(a,b)-2\big),\qquad
 M(a,b)-2=\frac{b}{2a}\big(M(a,a)-2\big).
\end{equation}
For \(d=2\), equation \eqref{dm:remaining} reads
\((b-1)^2=4\), so both possibilities are integers.
For \(d\ge4\) the real multiplier of \(b\) on the right of the
second identity in \eqref{dm:nondiagonal} is positive by
\eqref{dm:diagonal}. If \(b\) were nonreal, the imaginary part
on the left would have the opposite sign by Lemma~\ref{mom:sign}.
Hence \(b\) must be real.

For even \(d\), replacing \(b\) by \(d-b\) in \(R_d\) reverses
the factors \(b-j\) and introduces \(d\) minus signs. Thus
\(R_d(d-b)=R_d(b)\). On \([d,\infty)\) the factors are positive
and strictly increasing, so \(d+1\) is the unique solution of
\eqref{dm:remaining} there. The unique solution on
\((-\infty,0]\) is consequently \(-1\). For \(b\in[k,k+1]\)
with \(0\le k\le d-1\) integral, the factors with \(j\le k\)
satisfy \(|b-j|\le k+1-j\), and those with \(j>k\) satisfy
\(|b-j|\le j-k\). Since \(|2b-d|\le d\), we get
\[
 |R_d(b)|\le\frac{d\,k!(d-1-k)!}{d!}
           =\binom{d-1}{k}^{-1}\le1 .
\]
This covers \([0,d]\) and excludes every other real root.
Injectivity of \(\jmath\) now contradicts \(b\notin\Z\).

Thus \(\lambda\) has only integral powers. Multiplication by \(H\),
endpoint translations, and the primitive \eqref{dm:primitive}
all preserve integrality of the exponents. The two constants give
ordinary series. The formulas for \(Z,G\) in the proof of
Lemma~\ref{fs:kernel} therefore give the asserted integrality for
both vectors. Resonant primitives may still introduce logarithms
at higher powers of \(t\).
\end{proof}

\section{Residues and the real structure}\label{mom:res}

We now exclude the pole of Proposition~\ref{res:critical}.
The two endpoint residues will give a pair of formally adjoint
equations. To take these residues we must first remove logarithms
while preserving the first two coefficients of \(\lambda\).
The letter \(L\) in this section denotes the scalar in
\eqref{mom:L}. We assume \eqref{fs:negative} for a chosen column until we reach
a contradiction. In particular \(d\ge2\) is even, \(C=1/(d+2)\),
\(L\ne0\), and the two highest pole orders to be considered are
\(d+2\) and \(d+1\). We keep \(t=\nu-\xi\) at both endpoints.

\subsection{The first correction}

\begin{lemma}\label{res:correction}
Under the negative-order hypothesis, at fixed \(\xi\) one has
\[
 s(\xi,\xi+t)=Ct^d+O(t^{d+2}),\qquad
 \lambda(\xi,\xi+t)=Lt^{-d-2}\big(1+O(t^2)\big),
\]
where the remainder in the second expansion may contain polynomial
coefficients in \(\ell\). The same assertions hold at fixed \(\nu\)
and at fixed midpoint.
\end{lemma}

\begin{proof}
At fixed \(\xi\) write
\[
 \begin{aligned}
 s(\xi,\xi+t)&=Ct^d+C_1(\xi)t^{d+1}+O(t^{d+2}),\\
 \lambda(\xi,\xi+u)&=Lu^{-d-2}\big(1+u p_1(\log u)+O(u^2)\big).
 \end{aligned}
\]
Since \(C,L\) are constants, translating the coefficients to the
midpoint or to the other endpoint leaves \(C_1,p_1\) unchanged.
Indeed the first correction to a coefficient \(F(x)\) under
either shift is \(\pm t\partial_x F/2\). At the order under
consideration the only new terms would therefore be multiples
of \(C'\) or \(L'\), both zero.
Each squared chord is even in the difference at fixed midpoint.
Its leading coefficient is one by \eqref{chords} and
\(\varphi'{}^d=1\), so the term of degree \(d+1\) also vanishes
after translation. Consequently the kernel for \(Z\cdot H=0\)
satisfies
\[
 \begin{aligned}
 2H(\xi,\xi+u)\cdot H(\xi,\xi+t)
   ={}& C(u^d+t^d)-(u-t)^d\\
    &+C_1(\xi)(u^{d+1}+t^{d+1})+O_{\rm tot}(d+2).
 \end{aligned}
\]
Here the remainder has total degree at least \(d+2\) in \(u,t\).
At fixed \(\xi\), the primitive defining \(Z\) integrates
\(\lambda(\xi,\xi+u)H(\xi,\xi+u)\) in \(u\). The factor
\(u^{-1}(\log u)^m\) contributes \(\ell^{m+1}/(m+1)\)
at the upper endpoint.
If \(p_1\) has degree \(m>0\), the coefficient of \(t^0\ell^{m+1}\)
in \(Z\cdot H\) is
\[
 \frac{L(C-1)}{2(m+1)}\operatorname{lc}(p_1)\ne0.
\]
Indeed, only the factor \((C-1)u^d\) can give a resonant integral
with the correction term of \(\lambda\). The leading term gives at
most one logarithm, all later terms have positive output order,
and the integration constant contributes no logarithms. This
contradiction gives \(p_1=l(\xi)\) independent of \(\ell\). At
\(t^0\ell\) there are now two resonant products, from \(C_1u^{d+1}\)
and \((C-1)u^d\). Their sum has coefficient \(L(C_1+(C-1)l)/2\),
whence
\begin{equation}\label{mom:res0}
                         C_1=(1-C)l .
\end{equation}

\smallskip
\noindent\emph{The mixed coefficient of order \(-d-1\).}
Put \(a_0=d+1\) and \(\mathcal D_m(u,v)=M_m(u,v)-2\), with the same
finite sum for the odd index \(m=d+1\). We next compare the
coefficient of \(t^{-d-1}\) in \eqref{mom:shift}. For the degree
\(d\) part of \(\mathscr{K}\) the only pairs are \((a_0,d)\) and \((d,a_0)\).
For the degree \(d+1\) part only \((a_0,a_0)\) contributes. Indeed,
\(L\) is constant and every translation term involving a derivative
of \(l\) gains at least one further degree. These terms, pairs of
two subleading inputs, and all terms involving later inputs or
integration constants have order at least \(-d\) by the estimates
following \eqref{mom:double}.
More explicitly, for a homogeneous term of degree \(h\)
the order to be matched before any extra translations is
\(h-a-b=-d-1\). The possibilities are
\[
 \begin{array}{c|c|c}
 h &(a,b)& \text{product of input coefficients}\\ \hline
 d &(d+1,d),\ (d,d+1)&L^2l\\
 d+1 &(d+1,d+1)&L^2 .
 \end{array}
\]
A degree-one translation acting on the leading coefficients
contributes zero.
Since \(C\) is constant, the degree \(d+1\) part of
\(\mathscr{K}\) after scaling
is
\[
 C_1t^{d+1}\big((y+y'-1)^{d+1}-y^{d+1}-(y')^{d+1}-1\big).
\]
It has degree at most \(d\) in each variable, while the leading
kernel has degree at most \(d-1\) in each variable. Both bounds
are strictly below the respective input parameters. There is
therefore no resonance. For both \(m=d,d+1\) we use
\[
 (y+y'-1)^m-y^m-(y')^m-1
 =-2+\sum_{\substack{i,j\ge1\\i+j\le m}}
       \frac{(m)_{i+j}}{i!\,j!}(y-1)^i(y'-1)^j .
\]
This is the multinomial expansion at \((1,1)\) and does not
require \(m\) even. Applying \eqref{dm:moment} in the two
variables gives \(\mathcal D_m(a,b)\). Inserting the prefactors
of \eqref{mom:top}, with both orders of the first pair, gives
\[
 Ll=-\frac{CL^2l}{a_0d}\mathcal D_d(a_0,d)
       -\frac{C_1L^2}{2a_0^2}\mathcal D_{d+1}(a_0,a_0).
\]
Using \eqref{mom:L} and \(C_1/C=a_0l\) from \eqref{mom:res0} gives
\[
 \left[\frac{2a_0}{d}\mathcal D_d(a_0,d)-\mathcal D_d(a_0,a_0)
             +a_0\mathcal D_{d+1}(a_0,a_0)\right]l=0.
\]
For \(d\ge4\), equation~\eqref{dm:diagonal} gives
\(\mathcal D_d(a_0,a_0)\ge5/12>0\).
Decreasing the second argument from \(a_0\) to \(d\) decreases
every denominator, while increasing the index from \(d\) to
\(d+1\) increases every numerator and adds positive summands.
Thus
\(\mathcal D_d(a_0,d)>\mathcal D_d(a_0,a_0)>0\) and
\(\mathcal D_{d+1}(a_0,a_0)>\mathcal D_d(a_0,a_0)\).
For \(d=2\) the three values in order are \(-1,-3/2,5/2\), so the
bracket is six. Thus \(l=C_1=0\).
\end{proof}

\subsection{Removal of logarithms}

\begin{lemma}\label{res:average}
Suppose some column \(\widehat T g c\), \(g\in\Gamma_{\R}\), gives
a metric component of negative order. Then there are Laurent
series \(Z,G,\lambda\) over \(D\) satisfying
\[
 Z_\nu=G_\xi=\lambda H,\qquad
 \lambda=Lt^{-d-2}\big(1+O(t^2)\big)
\]
with the same \(H\) and \(L\) as for that column.
\end{lemma}

\begin{proof}
Precompose the embedding \(T\mapsto\widehat T\) by the automorphism
\(T\mapsto Tg\). Its image still lies in the differential subfield
of Remark~\ref{form:log}. For \(v\in V_{\R}\) write \(\lambda[v]\) for
the metric component obtained from \(\widehat T g v\), including
the unit \(\varphi'(\nu)\). Consider the real-linear maps
\[
      v\longmapsto [t^j]\lambda[v]\in D[\ell],
                       \qquad j=-d-2,\ -d-1 .
\]
Since \(g\Gamma_{\R}=\Gamma_{\R}\), every point of \(\Gamma_{\R}c\)
gives an orbit column for the original embedding. If its metric
component has no negative order, the triple is ordinary by
Lemma~\ref{form:regular}. Otherwise Proposition~\ref{res:critical}
and Lemma~\ref{res:correction} apply with the same \(d,C,L\).
The two maps therefore take values in \(\{0,L\}\) and \(\{0\}\),
respectively, on the orbit. Since the orbit spans \(V_{\R}\),
all nonintegral exponents in the three fields and all exponents
below \(-d-2\) in \(\lambda[v]\) are absent throughout \(V_{\R}\).
The selected column corresponds to \(c\) after precomposition.
The values \(L\) and \(0\) at \(c\) can therefore be prescribed
simultaneously in the averaging argument.
Apply Lemma~\ref{average} with \(\mathcal D=\partial_\ell\) as in
Remark~\ref{form:log}. It gives \(v_0\) retaining the values \(L,0\)
at \(c\) and satisfying \(\partial_\ell(\widehat T g v_0)=0\).
The coefficient rows and \(\varphi'(\nu)\) are also annihilated
by \(\partial_\ell\), so the resulting triple belongs to \(D((t))\)
componentwise. The two differential equations hold by linearity.
More explicitly, write each entry as a finite sum
\(\sum_{m=0}^{m_0} f_m(t)\ell^m\) with \(f_m(t)\in D((t))\).
This is possible by integrality of the exponents and the finite
logarithmic degree of each of the finitely many orbit columns
used to express \(v_0\). The derivation fixes \(D((t))\), so its
vanishing forces \(mf_m=0\) for all \(m>0\). This argument gives
no quadratic metric identity for the average.
\end{proof}

In the rest of this section \(Z,G,\lambda\) denote this averaged
triple. We use only the linear equations in Lemma~\ref{res:average}.
The identities for \(H\) and its derivatives come from the original
chords and the expansion of \(s\).
In particular no identity involving a product of two entries
of the averaged triple will be needed.

\subsection{Diagonal pairings and endpoint residues}

On the diagonal we use \(x\) as the independent variable. We now
reserve \(a,b\) for the derivatives of the two curves and put
\[
 \begin{gathered}
 U=A+B,\qquad a=A',\qquad b=B',\qquad c_0=d!/2,\\
 \beta=(C-1)c_0,\qquad g_{aa}=g_{bb}=1,\qquad g_{ab}=g_{ba}=-C .
 \end{gathered}
\]
Here \(A,B\) are the Taylor images of Section~\ref{move:tay}.
A prime on a diagonal coefficient denotes \(\partial_x\), and
\(A(x+t)=\sum_{j\ge0}t^j\partial_x^j A(x)/j!\), with the same
convention for \(B\).
\begin{lemma}\label{res:pairings}
For \(y,z\in\{a,b\}\) and nonnegative indices in the indicated
ranges we have
\begin{equation}\label{mom:gram}
 \begin{aligned}
 y^{(i)}\cdot z^{(j)}
  &=\begin{cases}
      0 & i+j<d-2\ \text{or}\ i+j=d-1,\\
      (-1)^i c_0g_{yz}& i+j=d-2,
    \end{cases}\\
 U\cdot y^{(i)}
  &=\begin{cases}
      0 &0\le i\le d-2,\\
      \beta&i=d-1 .
    \end{cases}
 \end{aligned}
\end{equation}
\end{lemma}

\begin{proof}
The mixed derivative in \(\xi,\nu\) of each squared chord is
\(-2y(\xi)\cdot y(\nu)\), while \(s_{\xi\nu}=2a(\xi)\cdot b(\nu)\).
Apply \(\partial_\xi^i\partial_\nu^j\) and restrict to the diagonal.
By Lemma~\ref{res:correction} and the chord expansions in its
proof, only constant multiples of \((\nu-\xi)^d\) contribute up
to total order \(d+1\). Their contribution is \((-1)^{i+1}d!\)
times the respective coefficient if \(i+j=d-2\) and zero otherwise.
Interchanging endpoints gives the reversed mixed pairing.
For the second identity, use \(U^2=0\) to write
\[
 \begin{aligned}
 2U(\xi)\cdot H(\xi,\xi+t)&=s(\xi,\xi+t)-(B(\xi+t)-B(\xi))^2,\\
 2U(\xi)\cdot H(\xi+t,\xi)&=s(\xi+t,\xi)-(A(\xi+t)-A(\xi))^2.
 \end{aligned}
\]
In both cases the right side is
\((C-1)t^d+O(t^{d+2})\) since \(d\) is even. Comparing the coefficient
of \(t^{i+1}\) gives the stated pairings.
\end{proof}

\subsection{The two adjoint equations}
\begin{definition}
For a scalar or vector Laurent series \(F\) with coefficients in
\(D\), put \(\operatorname{Res}_{t=0}(F\,dt)=[t^{-1}]F\).
Let \(\partial=\partial_x\). In the ring \(D[\partial]\)
multiplication means composition, with
\(\partial\circ f=f\partial+f'\). Define the formal adjoint by
\[
  \left(\sum_{j=0}^m a_j\partial^j\right)^\dagger
       =\sum_{j=0}^m(-\partial)^j\circ a_j .
\]
\end{definition}
The adjoint fixes each scalar and sends \(\partial\) to
\(-\partial\). Reversing the defining relation gives
\(-f\partial=-\partial\circ f+f'\). Hence reversal is compatible
with the relation and \((PQ)^\dagger=Q^\dagger P^\dagger\).
There is no complex conjugation in this operation. At fixed
\(\xi\), define
\[
 f_i=[t^i](t^{d+2}T_+\lambda/L)\quad (i\ge0),\qquad
 \mathscr P=(d+1)!\sum_{j=0}^{d+1}\frac{f_{d+1-j}}{j!}\partial^j .
\]
Thus \(f_0=1,\ f_1=0\), by Lemma~\ref{res:average}.

\begin{lemma}\label{res:operators}
There are monic operators \(L_a,L_b\) of order \(d\) with vanishing
coefficient of \(\partial^{d-1}\) and scalars \(q_a,q_b\) such that
\begin{equation}\label{mom:resid}
 \begin{gathered}
 \mathscr{P}=L_b\partial+q_b,\qquad -\mathscr{P}^\dagger=L_a\partial+q_a,\\
 L_y y=-q_yU\qquad (y=a,b).
 \end{gathered}
\end{equation}
\end{lemma}

\begin{proof}
For a Laurent series \(F=\sum_j F_jt^j\), the coefficient of
\(t^{-1}\) in \(\partial_t F=\sum_j jF_jt^{j-1}\) is zero.
The absence of logarithms is essential here. At fixed \(\xi\),
\(\partial_t(T_+Z)=T_+(\lambda H)\). Taking the residue and
dividing by \(L\) gives
\[
 0=[t^{d+1}]\sum_{i\ge0}t^i f_i(A+e^{t\partial}B)
   =\frac{\mathscr{P} B+\mathscr{P}(1)A}{(d+1)!}.
\]
At the other endpoint, \(\partial_t(T_-G)=-T_-(\lambda H)\).
The change between endpoint expansions is
\(T_-T_+^{-1}=\exp(-t\partial)\). It carries each product
\(f_i(A+e^{t\partial}B)\) to
\[
          e^{-t\partial}(f_iA)+(e^{-t\partial}f_i)B ,
\]
since \(e^{-t\partial}\) preserves products and
\(e^{-t\partial}e^{t\partial}B=B\). It fixes \(t\), so the
coefficient sought comes from the terms with \(i+j=d+1\).
The vanishing of the second residue gives
\[
 \begin{aligned}
  0&=[t^{d+1}]\sum_{i\ge0}t^i
    \left(e^{-t\partial}(f_i A)+B\,e^{-t\partial}f_i\right)\\
   &=\frac{\mathscr{P}^\dagger A+\mathscr{P}^\dagger(1)B}{(d+1)!}.
 \end{aligned}
\]
In the first term all derivatives act on the entire product \(f_iA\),
which accounts for the adjoint. Put
\[
 q_b=\mathscr P(1),\quad q_a=-\mathscr P^\dagger(1),\qquad
 L_b\partial=\mathscr P-q_b,\quad
 L_a\partial=-\mathscr P^\dagger-q_a .
\]
These right factorizations exist and are unique because both
differences have zero constant coefficient. For example,
\(\mathscr P B+\mathscr P(1)A=L_b b+q_bU\).
The corresponding identity for \(a\) follows after multiplication
of the second residue equation by \(-1\).
Since \(f_0=1\), \(f_1=0\) and \(d\) is even, both \(\mathscr{P}\) and
\(-\mathscr{P}^\dagger\) have leading term \(\partial^{d+1}\) and vanishing
coefficient of \(\partial^d\). This proves the order assertions.
\end{proof}

\subsection{A common scalar equation}

We first construct an operator of one lower order from each of
the two Gram matrices. Its formal skew-adjointness will allow us
to compare the two equations in \eqref{mom:resid}.

A related criterion for formal adjoints uses a horizontal pairing
on a cyclic differential module \cite[Theorem~1.2 and Lemma~1.3]{YuPair}.
Yu works over a rational function field with the Euler derivation.
In our differential field the vector \(R_y y\) need not vanish.
Its orthogonality to the preceding derivatives will give the
compatibility equation for the Gram matrix. The antidiagonal
pairings are constant and the order is odd, leading to the sign below.

\begin{lemma}\label{res:skew}
Set \(n=d-1\). For each \(y\in\{a,b\}\) there is a unique monic
operator \(R_y\) of order \(n\) such that
\[
 \rho_y=R_y y,\qquad \rho_y\cdot y^{(j)}=0\quad(0\le j<n).
\]
It has zero coefficient at \(\partial^{n-1}\) and satisfies
\(R_y^\dagger=-R_y\).
\end{lemma}

\begin{proof}
By \eqref{mom:gram} the matrix
\(G_y=(y^{(i)}\cdot y^{(j)})_{0\le i,j<n}\) vanishes before the
antidiagonal and has entries \((-1)^ic_0\) on it. Reversing the
columns makes it triangular, so
\[
  \det G_y=(-1)^{n(n-1)/2}\prod_{i=0}^{n-1}\big((-1)^ic_0\big)=c_0^n\ne0 .
\]
Thus the linear system
\[
   G_y(r_i)_{i=0}^{n-1}
       =-\bigl(y^{(j)}\cdot y^{(n)}\bigr)_{j=0}^{n-1}
\]
uniquely determines the coefficients of
\[
 R_y=\partial^n+\sum_{i=0}^{n-1} r_i\partial^i .
\]
Pairing \(R_y y\) with \(y\) gives \(r_{n-1}=0\), since
\(y^{(n)}\cdot y=0\) and \(y^{(n-1)}\cdot y=c_0\).

Let \(J\) be the companion matrix of \(R_y\). Its last row is
\((-r_0,\ldots,-r_{n-1})\) and its superdiagonal entries are one. Let \(Y\) be the matrix with
rows \((y^{(i)})^{\mathsf T}\) for \(0\le i<n\). With the same indexing
of the coordinate vectors \(e_i\), we have
\[
 Y'=JY+e_{n-1}\rho_y^{\mathsf T},\qquad G_y=YY^{\mathsf T}.
\]
Since \(Y\rho_y=0\), differentiation gives
\(G_y'=JG_y+G_yJ^{\mathsf T}\). As an identity of matrix differential
operators this reads
\begin{equation}\label{res:companion}
 (\partial I-J)G_y=G_y(\partial I+J^{\mathsf T}).
\end{equation}
Here \(G_y\) stands for multiplication by that matrix. Indeed
\((\partial I)\circ G_y=G_y(\partial I)+G_y'\), so the
terms of order zero in \eqref{res:companion} are precisely
\(G_y'-JG_y=G_yJ^{\mathsf T}\).
Define a column \(v\) of scalar operators recursively by
\[
 v_{n-1}=1,\qquad
 v_{i-1}=r_i-\partial\circ v_i\quad(i=n-1,\ldots,1).
\]
For \(1\le i<n\) the \(i\)th entry of
\((\partial I+J^{\mathsf T})v\) is
\(\partial\circ v_i+v_{i-1}-r_i v_{n-1}=0\).
Expanding the recursion in the first entry gives
\[
 \partial\circ v_0-r_0
 =-(-\partial)^n-\sum_{i=0}^{n-1}(-\partial)^i\circ r_i
 =-R_y^\dagger .
\]
Put \(w=G_yv\). The first row and column of \(G_y\) give
\(w_0=c_0\) and \(G_y e_0=c_0e_{n-1}\), since \(n\) is odd. Hence
\eqref{res:companion} yields
\[
 (\partial I-J)w=-c_0e_{n-1}R_y^\dagger .
\]
The first \(n-1\) rows imply \(w_i=c_0\partial^i\), and the last
gives \(c_0R_y=-c_0R_y^\dagger\). The argument includes \(n=1\),
when only the last row is present.
\end{proof}

\begin{lemma}\label{res:common}
The operators in \eqref{mom:resid} satisfy \(L_a=L_b\) and
\(q_a=q_b=0\). In particular both \(a\) and \(b\) solve the same monic
equation of order \(d\) with zero coefficient at \(\partial^{d-1}\).
\end{lemma}

\begin{proof}
For \(0\le j\le d-3\), differentiation of the orthogonality conditions
in Lemma~\ref{res:skew} gives
\[
 \rho_y'\cdot y^{(j)}=-\rho_y\cdot y^{(j+1)}=0 .
\]
The same pairings vanish for \(L_y y\) by \eqref{mom:gram} and
\eqref{mom:resid}. Since \(L_y\) and \(\partial R_y\) are monic of
order \(d\) with zero coefficient at \(\partial^{d-1}\), their
difference has order at most \(d-2\). Pair its value on \(y\)
successively with \(y^{(j)}\) for \(j=0,\ldots,d-3\). At step \(j\),
all coefficients of order greater than \(d-2-j\) have already
vanished, and all lower terms pair to zero by \eqref{mom:gram}.
The remaining coefficient vanishes because the antidiagonal
pairing is nonzero. For \(d=2\) the difference already has order
at most zero. Thus \(L_y=\partial R_y+\mu_y\) for some \(\mu_y\in D\).

Taking the adjoint and using Lemma~\ref{res:skew}, we obtain
\[
 \begin{aligned}
 \mathscr{P}&=\partial R_b\partial+\mu_b\partial+q_b,\\
 -\mathscr{P}^\dagger&=\partial R_b\partial+\mu_b\partial+\mu_b'-q_b\\
           &=\partial R_a\partial+\mu_a\partial+q_a .
 \end{aligned}
\]
If \(R_a-R_b\) were nonzero, \(\partial(R_a-R_b)\partial\) would
have order at least two. Comparison therefore gives
\(R_a=R_b=:R\), \(\mu_a=\mu_b=:\mu\) and
\begin{equation}\label{res:mu}
 q_a+q_b=\mu',\qquad \rho_y'=-\mu y-q_yU .
\end{equation}

By \eqref{mom:gram}, \(\rho_y\cdot U=\beta\), since only the leading
derivative of \(R_y y\) pairs nontrivially with \(U\). Differentiating
\(\rho_y\cdot y^{(d-2)}=0\) and using \eqref{res:mu} gives
\[
 \rho_y^2=\rho_y\cdot y^{(d-1)}
         =-\rho_y'\cdot y^{(d-2)}=c_0\mu .
\]
Differentiating this equality and using
\(\rho_y\cdot y=0\), \(\rho_y\cdot U=\beta\), we obtain
\[
 c_0\mu'=2\rho_y\cdot\rho_y'
       =-2\mu(\rho_y\cdot y)-2q_y(\rho_y\cdot U)
       =-2\beta q_y .
\]
Adding the equations for \(a\) and \(b\) and using
\(q_a+q_b=\mu'\) gives
\[
 (c_0+\beta)\mu'=Cc_0\mu'=0.
\]
Since \(Cc_0\ne0\) and \(\beta\ne0\), this proves \(\mu'=q_a=q_b=0\).
In particular the common equation is \((\partial R+\mu)y=0\).
No division by the bilinear square \(\rho_y^2\) is required.
\end{proof}

\subsection{Return to the original constants}

\begin{proof}[Proof of Proposition~\ref{mom:ordinary}]
Suppose that some original orbit column has a metric component of
negative order. Apply Lemma~\ref{res:average} to this column.
Lemmas~\ref{res:operators} and~\ref{res:common} give a common
scalar equation. We use this equation to extend the pairings of
Lemma~\ref{res:pairings} to all derivatives. Set
\[
       F_{ij}=a^{(i)}\cdot b^{(j)}+C\,a^{(i)}\cdot a^{(j)} .
\]
By \eqref{mom:gram}, \(F_{0j}=0\) for \(0\le j<d\). The common
equation and its derivatives express \(a^{(j)}\) and \(b^{(j)}\)
for \(j\ge d\) as linear combinations of the respective jets of
orders \(0,\ldots,d-1\), with identical scalar coefficients.
Hence \(F_{0j}=0\) for all \(j\). Since \(C\) is constant,
\(F_{i+1,j}=F_{ij}'-F_{i,j+1}\), so induction gives \(F_{ij}=0\)
for all \(i,j\).

\smallskip
\noindent\emph{Constant exterior products.}
On \(\bigwedge^d D^N\) the bilinear form induced by the dot product
is specified on decomposable vectors by
\[
 (v_1\wedge\cdots\wedge v_d)\cdot(w_1\wedge\cdots\wedge w_d)
       =\det(v_i\cdot w_j)_{1\le i,j\le d}.
\]
Set
\[
 W_y=y\wedge y'\wedge\cdots\wedge y^{(d-1)}
        \qquad(y=a,b).
\]
The first \(d-1\) factors are linearly independent by invertibility
of \(G_y\). The last is independent of them since its pairing with
\(U\) is \(\beta\ne0\) and all earlier factors are orthogonal to \(U\).
This is already impossible if \(d>N\). Otherwise \(W_y\ne0\).
Write the common equation as \(y^{(d)}+\sum_{j=0}^{d-2}h_jy^{(j)}=0\).
Differentiating any factor before the last gives a repeated
factor. Thus
\[
 W_y'=y\wedge\cdots\wedge y^{(d-2)}\wedge y^{(d)}
     =-\sum_{j=0}^{d-2}h_j\,
       y\wedge\cdots\wedge y^{(d-2)}\wedge y^{(j)}=0 .
\]
Since \(F_{ij}=0\), the \(d\)-by-\(d\) mixed Gram matrix is
\(-C\) times the corresponding matrix for \(a\). Taking determinants
gives
\begin{equation}\label{mom:wedge}
             W_a\cdot W_b=(-C)^d W_a\cdot W_a .
\end{equation}

\smallskip
\noindent\emph{Descent to the original real structure.}
To interpret this identity over the original complex constants,
let \(W=A'\wedge A''\wedge\cdots\wedge A^{(d)}\) in the original
one-variable germ field. Write \(\mathsf{Tay}_z,\mathsf{Tay}_w\)
for the one-variable Taylor maps before the substitution by
\(\varphi\). We have \(W_a=\mathsf{Tay}_z(W)(x)\). Since this map is
injective and commutes with differentiation, \(W_a'=0\) gives
\(W'=0\). Thus \(W\) is a nonzero element of \(\bigwedge^d\C^N\).
In the original variables \(B=A^*\), so the wedge of its first
\(d\) derivatives is the constant \(\bar W\). Both Taylor maps fix
\(\C\). Under \(\eta=\varphi(x)=\epsilon x\) the \(j\)th derivative
acquires the factor \(\epsilon^j\). Consequently
\[
 W_a=W,\qquad
 W_b=\epsilon^{d(d+1)/2}\mathsf{Tay}_w(\bar W)(\epsilon x)
    =\epsilon^{d(d+1)/2}\bar W .
\]
In particular no involution on the enlarged formal field is
needed. In the orthonormal basis \(e_I\) indexed by increasing
\(d\)-tuples, write \(W=\sum_I W_I e_I\). Then
\[
 |W\cdot W|=\left|\sum_I W_I^2\right|\le
 \sum_I |W_I|^2=W\cdot\bar W=\|W\|^2 .
\]
Taking absolute values in \eqref{mom:wedge} and using
\(|\epsilon|=1\) gives
\[
 0<\|W\|^2=C^d|W\cdot W|\le C^d\|W\|^2 ,
\]
contrary to \(C=1/(d+2)\). This use of positivity takes place
entirely over the original constants.

The average retained the nonzero leading coefficient \(L\) of the
chosen column. The contradiction therefore excludes negative
order for every original orbit column. Lemma~\ref{form:regular}
places each of the corresponding triples in \(D[[t]]\), proving
the proposition.
\end{proof}

\begin{remark}[The case of quadratic contact]
For \(d=2\) the moment functions in scalar arguments are
\(R_2(u)=(u-1)^2\) and \(M_2(u,v)=2/((u-1)(v-1))\).
The only possible pole has leading parameter \(3\), \(C=1/4\) and
\(L=48\). Thus the possible pole starts with \(48t^{-4}\) and has
no \(t^{-3}\) term. The operator \(R_y\) is then \(\partial\).
Even in this case a nonzero formal vector can have vanishing
bilinear square.
\end{remark}

\section{Moving-prime bounds and proof of the main theorem}\label{den:section}

\subsection{Recovering all coordinates from residue roots}
We return to \(P_j\) in the original variables. At this point
the assertion about formal solutions must give an estimate for the
entire sequence, with a bound independent of the order of the
derivative. We use all the residue roots to avoid possible
cancellation in a single embedding.

\begin{lemma}\label{moving:coordinates}
For each moving \(p\in\mathcal P\) there is \(b_p\in\R\)
such that \(\ord_p u\ge b_p\) for every \(u\in\mathscr U\).
\end{lemma}
\begin{proof}
Fix a moving prime \(p\). For each of the \(b\) distinct residue
roots \(\alpha\) of the minimal polynomial of \(\theta\), take the
transverse embedding of Proposition~\ref{geo:transverse} and the
matrix \(\mathcal Y_\alpha\) of Proposition~\ref{form:columns}.
By Proposition~\ref{mom:ordinary} every original column gives a
triple of ordinary power series. Applying Lemma~\ref{form:regular}
in this embedding gives
\[
 \begin{gathered}
   P_j\mathcal Y_\alpha\in D[[t]]^{N\times r},\qquad
   P_j=(P_j\mathcal Y_\alpha)\mathcal Y_\alpha^{-1},\\
   \ord_t P_j\ge\ord_t(\mathcal Y_\alpha^{-1})=:B_{p,\alpha}
                       \qquad(j\ge0).
 \end{gathered}
\]
These bounds use the original columns, each chosen before \(j\)
varies. The averaging in Section~\ref{mom:res} was used solely in
the proof of regularity.
Choose all these embeddings and matrices first. Define
\(b_p=\min_\alpha B_{p,\alpha}\), a finite minimum.

Take \(y_j\) in \eqref{den:coordinates}. If \(y_j=0\),
the coordinates all vanish. Otherwise put
\[
 m_j=\min_{0\le i<b}\ord_p u_{ij},\qquad
 Q_j(Y)=\sum_{i=0}^{b-1}p^{-m_j}u_{ij}Y^i\in(D_0)_{(p)}[Y].
\]
The image of \(Q_j\) in \(k_p[Y]\) is nonzero and has degree
less than \(b\). Hence it is nonzero at some residue root
\(\alpha\). By Proposition~\ref{geo:transverse} the expansion of
\(Q_j(\theta)=p^{-m_j}y_j\) in this embedding lies in
\(\Omega[[x,t]]\), and its evaluation at \((0,0)\) is that
nonzero value. In particular the coefficient of \(t^0\) is a
nonzero element of \(\Omega[[x]]\), so it remains nonzero in
the extended coefficient field. Thus
\[
 0=\ord_t(p^{-m_j}y_j)=\ord_t y_j-m_j,\qquad
 \ord_p u_{ij}\ge m_j=\ord_t y_j\ge B_{p,\alpha}\ge b_p .
\]
The choice of \(\alpha\) may depend on \(j\) and on the matrix
entry. The number \(b_p\) depends on neither.
Writing \(\mu\) for the row index to distinguish it from a root,
we have proved, for this fixed moving \(p\),
\[
 \inf_{\substack{j\ge0,\ 0\le i<b\\1\le\mu\le N,\ 1\le\ell\le r}}
 \ord_p u_{ij}^{\mu\ell}
 \ \ge\ \min_{\alpha}B_{p,\alpha}>-\infty .
\]
\end{proof}

\subsection{Separation and minimality}
\begin{proposition}\label{den:separation}
The entries of the matrices \(P_j\), \(j\ge0\), lie in a common
finite-dimensional \(\mathcal K_w\)-subspace of \(E\).
On some nonempty subdisc, \(X_z\) has finite separation rank.
\end{proposition}
\begin{proof}
By Lemma~\ref{den:localize} the set \(\mathcal P\) is finite.
Lemma~\ref{fixed:coordinates} supplies the bounds for its fixed
members and at infinity. Lemma~\ref{moving:coordinates} supplies
the remaining bounds. Proposition~\ref{crit:bound} gives both
\(\dim_{\mathcal K_w}L_P<\infty\) and \(d_w(Z)<\infty\).
On a bidisc about the chosen real-slice point, \(Z\) is
holomorphic and \(X_z(z)=Z(z,\bar z)\). Proposition~\ref{rank:test}
therefore gives \(r_{\mathrm{sep}}(X_z)=d_w(Z)<\infty\).
\end{proof}

\begin{proof}[Proof of Theorem~\ref{main}]
Suppose \(H\) is nonzero at some point. On a conformal disc where
\(H\) is nowhere zero, Section~\ref{geo} gives the complexified
immersion equations. Proposition~\ref{finiteK} and the choice of
basis in Section~\ref{orbit} give the differential system used in
\eqref{den:recurrence} on a nonempty subdisc. By
Proposition~\ref{den:separation}, after a further restriction \(X_z\)
has finite separation rank. Proposition~\ref{den:finite} then gives
\(H=0\) on this subdisc, a contradiction.
\end{proof}

\appendix

\section{The formal differential field and the transverse equation}\label{appendix:formal}

We give the formal construction used in Section~\ref{form:solutions}.
For the general theory of formal linear differential equations see
\cite[Chapter~3]{vdPS}. We need control of the coefficient fields,
the ramification and the powers of the formal logarithm. In particular
the second derivation must act on the exponents as well as the
coefficients.

\subsection{The algebra and its two derivations}

Keep the algebraically closed characteristic-zero field
\((\mathcal C,\partial_x)\) of \eqref{form:valuation}. Fix a splitting
\(\mathcal C=\Q\oplus V\) as \(\Q\)-vector spaces. For an algebraically
closed field \(D\) extending \(\mathcal C\) with a derivation extending
\(\partial_x\), including \(D=\mathcal C\), put
\[
 \mathcal P_D=\bigcup_{e\ge1}D((t^{1/e})),\qquad
 \mathcal Q=\bigcup_{e\ge1}t^{-1/e}\mathcal C[t^{-1/e}].
\]
The inclusions for \(e\mid e'\) send \(t^{1/e}\) to
\((t^{1/e'})^{e'/e}\). Any finite collection has a common ramification
index given by a common multiple of the individual indices.
Thus \(\mathcal P_D\) is a field, with order \(v\) equal to the least
exponent of a nonzero coefficient and \(v(0)=+\infty\).
The additive group \(\mathcal Q\) consists of finite sums of strictly
negative rational powers with coefficients in \(\mathcal C\).

Adjoin an indeterminate \(\ell\) and take the group algebra
\(\mathfrak B_D=\mathcal P_D[\ell][\mathcal Q\oplus V]\).
This is the free \(\mathcal P_D[\ell]\)-module with basis
\(E(Q)t^\alpha\), \((Q,\alpha)\in\mathcal Q\oplus V\). All sums over
this basis have finite support. The unit is \(E(0)t^0\), and the
multiplication is the bilinear extension of
\[
 (E(Q)t^\alpha)(E(Q')t^{\alpha'})
      =E(Q+Q')t^{\alpha+\alpha'} .
\]
In particular \(E(Q)\) is a formal symbol with inverse \(E(-Q)\).
For \(\beta=a+\alpha\) with \(a\in\Q\), \(\alpha\in V\), we put
\(t^\beta=t^a(E(0)t^\alpha)\), using \(t^a\in\mathcal P_D\).
This convention gives the usual addition law for all exponents
in \(\mathcal C\) and a unique expansion in the stated basis.
The indices involved in any two elements generate a finitely
generated torsion-free abelian group, hence a free abelian group.
Its group algebra is a Laurent polynomial ring over
\(\mathcal P_D[\ell]\) and is a domain. This proves that
\(\mathfrak B_D\) is a domain. Define
\(\mathfrak S_D=\Frac\mathfrak B_D\).

For \(f=\sum_j a_jt^{j/e}\) put
\[
 \delta f=\sum_j (j/e)a_jt^{j/e},\qquad
 \partial_x f=\sum_j(\partial_x a_j)t^{j/e},\qquad
 \partial_t=t^{-1}\delta .
\]
These definitions are independent of the choice of \(e\).
On the successive extensions use the product and quotient rules
together with the identities
\begin{equation}\label{df:derivations}
 \begin{gathered}
 \delta\ell=1,\qquad \partial_x\ell=0,\\
 \delta(E(Q)t^\alpha)=(\delta Q+\alpha)E(Q)t^\alpha,\\
 \partial_x(E(Q)t^\alpha)=
      \bigl(\partial_x Q+(\partial_x\alpha)\ell\bigr)E(Q)t^\alpha .
 \end{gathered}
\end{equation}
The logarithmic derivatives are additive in the group index, so the
rules respect multiplication. They hold also with \(\beta\) in place
of \(\alpha\) since \(\partial_x a=0\) for \(a\in\Q\). On a basis
monomial the commutator vanishes by
\[
 \partial_x(\delta Q+\alpha)
 =\delta\bigl(\partial_xQ+(\partial_x\alpha)\ell\bigr).
\]
It vanishes on \(\mathcal P_D[\ell]\) directly. Thus \(\partial_x\)
commutes with \(\delta\) and, since it kills \(t\), with \(\partial_t\).

\subsection{Constants in the fraction field}

\begin{lemma}\label{form:constants}
The field of \(\partial_t\)-constants of \(\mathfrak S_D\) is \(D\).
Its field of joint constants for \(\partial_t,\partial_x\) is
\(D^{\partial_x}\), which is algebraically closed.
\end{lemma}
\begin{proof}
The kernels of \(\delta\) and \(\partial_t\) coincide. For a nonzero
fraction select a free basis of the subgroup generated by the indices
in the numerator and denominator. Denote the corresponding monomials
by \(y_1,\ldots,y_k\). Take \(e\) common to the Puiseux coefficients
and to the exponential parts of the basis monomials. With
\(L=D((t^{1/e}))(\ell)\), our fraction lies in
\[
 L(y_1,\ldots,y_k)\ \subset\ L((y_1))\cdots((y_k)).
\]
The inclusion is injective because distinct Laurent monomials have
distinct group indices. In each successive Laurent series field the
formula
\[
 \delta\Bigl(\sum_j f_j y_i^j\Bigr)
   =\sum_j\bigl(\delta f_j+j(\delta y_i/y_i)f_j\bigr)y_i^j
\]
defines a derivation since \(\delta y_i/y_i\in L\). It agrees with
the original derivation on rational functions. For a constant fraction
it follows by successive coefficient comparison that each nonzero
coefficient \(f\in L\) at group index \((Q,\alpha)\) satisfies
\[
 \delta f/f=-\delta Q-\alpha .
\]

Expand \(L\) in \(D(\ell)((t^{1/e}))\) by first grouping each
polynomial in \(\ell\) according to powers of \(t^{1/e}\), then
inverting nonzero denominators. This is injective by independence of
the powers of \(\ell\) over \(D\) in every coefficient. If the first
term of \(f\) is \(t^b f_0(\ell)\), \(f_0\ne0\), then
\[
 \frac{\delta f}{f}=b+\frac{f_0'(\ell)}{f_0(\ell)}+O(t^{1/e}).
\]
Here the prime denotes rational function differentiation in \(\ell\).
There are no negative powers, forcing \(Q=0\). The logarithmic
derivative of a nonzero rational function in \(\ell\) vanishes at
infinity, as follows by writing it as the difference of the logarithmic
derivatives of two polynomials. Hence if it is constant it is zero.
We obtain \(\alpha=-b\in V\cap\Q=\{0\}\).
Only the zero group index survives. At this index the coefficient
\(f_j(\ell)\) of \(t^{j/e}\) satisfies
\(f_j'+(j/e)f_j=0\). The same argument gives \(f_j=0\) for
\(j\ne0\), and \(f_0\in D\) since the characteristic is zero.
Conversely \(D\) is killed by \(\delta\).

The joint constants are therefore \(D^{\partial_x}\). If an element
of \(D\) is algebraic over this constant field with minimal polynomial
\(m\), differentiation gives \(m'(a)\partial_x a=0\) at that element
\(a\). Separability gives \(\partial_x a=0\). Since \(D\) is
algebraically closed this proves the assertion.
\end{proof}

\subsection{One solution of a scalar equation}

We use scalar operators with coefficients on the left and
multiplication given by composition, so that
\(\delta a=a\delta+\delta(a)\).

\begin{lemma}\label{fs:scalar}
For \(P=\sum_{i=0}^n a_i\delta^i\) over
\(\mathcal P_{\mathcal C}\), with \(n\ge1\) and \(a_n\ne0\), the
equation \(Py=0\) has a solution
\[
 y_0=E(Q)t^\beta\left(1+\sum_{j\ge1}c_jt^{j/e}\right),
 \qquad Q\in\mathcal Q,\quad \beta,c_j\in\mathcal C
\]
for some positive integer \(e\).
\end{lemma}
\begin{proof}
For a nonzero Puiseux series \(a\) denote by
\(\operatorname{lc}_t(a)\) the coefficient at \(t^{v(a)}\).
Start with a common ramification index for the \(a_i\) and \(m=n\).
At a general stage the \(a_i\) denote the current coefficients and
\(m\ge1\) is a distinguished index with \(a_m\ne0\). Form
\[
 b=\max_{\substack{0\le i<m\\ a_i\ne0}}
            \frac{v(a_m)-v(a_i)}{m-i}
\]
with value \(-\infty\) for an empty set. If \(b>0\), put
\[
 w=\min_i\{v(a_i)-bi\},\qquad
 P_b(T)=\sum_{v(a_i)-bi=w}\operatorname{lc}_t(a_i)T^i .
\]
Initially \(m\) is the largest index attaining this minimum, by the
definition of \(b\) and \(m=n\). We verify below that this remains
true at every positive step. At least one smaller index attains the
minimum. Factoring out the lowest power of \(T\) from \(P_b\) thus
leaves a nonconstant polynomial with nonzero constant term. Choose
a nonzero root \(c\) of \(P_b\), of multiplicity \(m_1\ge1\).

Write \(y=E(-ct^{-b}/b)y_1\). Conjugation by this monomial replaces
\(P\) by
\[
 \widetilde P=\sum_i a_i(\delta+ct^{-b})^i
             =\sum_j\widetilde a_j\delta^j .
\]
To compute its terms of minimum weight, assign \(t^u\delta^j\)
weight \(u-bj\). Moving \(\delta\) past \(t^{-b}\) introduces the
correction \(-bt^{-b}\) of weight \(-b\), whereas the product has
weight \(-2b\). More generally differentiation of a coefficient
does not decrease its valuation and removes one operator factor,
raising the weight by at least \(b\). Consequently all terms of
weight \(w\) are computed by the commutative binomial formula.
Explicitly,
\[
 v(\widetilde a_j)\ge w+bj,\qquad
 [t^{w+bj}]\widetilde a_j=[T^j]P_b(T+c).
\]
The least index of equality is \(m_1\), by the multiplicity of \(c\).

Replace \(m\) by \(m_1\) and use the new coefficients.
The strict inequalities below \(m_1\) give a next slope strictly
less than \(b\). For every \(b'<b\) and \(i>m_1\), the weight of
index \(i\) relative to \(m_1\) increases by
\((b-b')(i-m_1)>0\) when the slope changes from \(b\) to \(b'\).
Thus at the next positive slope the new \(m\) is again the largest
minimizer. The same comparison applies at slope zero when the
procedure stops.

To see termination, if \(m_1=m\) then \(P_b(T)\) is a nonzero
multiple of \((T-c)^m\). The coefficient of \(T^{m-1}\) is nonzero
in characteristic zero, and \(b=v(a_m)-v(a_{m-1})\) belongs to the
current value group. If \(m_1<m\), a minimizing \(i<m\) shows
that \(b\) lies in \(\frac{1}{e(m-i)}\Z\) when the current group
is \(\frac1e\Z\). We may then multiply the ramification index by
\(m-i\le m\). These are the only possible enlargements, since
conjugation uses just \(t^{-b}\), field operations and \(\delta\).
The positive integer \(m\) decreases only finitely often.
In fact if the initial index is \(e_0\), the final common index
is at most \(e_0 n!\). At each strict drop the multiplier is at
most the old \(m\), and these old values are distinct integers
between \(2\) and \(n\). Each new lattice contains its predecessor. Hence all
positive slopes lie in one discrete subgroup of \(\Q\), in which
a strictly decreasing sequence of positive elements is finite.

At termination \(b\le0\) implies \(v(a_i)\ge v(a_m)\) for \(i<m\).
The comparison above gives strict inequality for \(i>m\) if any
such indices exist. Divide by \(t^{v(a_m)}\) and write the resulting
operator as
\[
 \sum_{k\ge0} t^{k/e} P_k(\delta),\qquad
 P_k\in\mathcal C[T],\qquad \deg P_0=m\ge1 ,
\]
where \(e\) is the final ramification index. Among the finitely many
roots of \(P_0\) choose \(\beta\) for which
\(P_0(\beta+j/e)\ne0\) for every integer \(j>0\). Indeed, successive
positive shifts to other roots cannot revisit a root. On substituting
\(t^\beta\sum_{j\ge0}c_jt^{j/e}\), the lowest equation is
\(P_0(\beta)c_0=0\). Set \(c_0=1\) and solve uniquely for \(j\ge1\)
from
\[
 P_0(\beta+j/e)c_j
     =-\sum_{k=1}^j P_k\bigl(\beta+(j-k)/e\bigr)c_{j-k}.
\]
Every coefficient vanishes by this recursion. Restoring the extracted
monomials gives \(E(Q)\), where \(Q\) is the finite sum of the
terms \(-ct^{-b}/b\). This gives the required solution.
\end{proof}

\subsection{Formal primitives and a full system of solutions}

\begin{lemma}\label{df:primitive}
The map \(\delta\colon\mathfrak B_{\mathcal C}\to
\mathfrak B_{\mathcal C}\) is surjective.
\end{lemma}
\begin{proof}
For a summand \(E(Q)t^\alpha g\) it suffices to find a primitive
\(E(Q)t^\alpha u\). By \eqref{df:derivations} the equation becomes
\[
 (\delta+\delta Q+\alpha)u=g,\qquad
 u\in\mathcal P_{\mathcal C}[\ell].
\]
Take \(u=0\) for \(g=0\). Otherwise take \(e\) such that every
exponent occurring in \(g\) or \(Q\) belongs to \(\frac1e\Z\)
and write \(g=\sum_p t^p g_p(\ell)\) over the lattice
\(p\in\frac1e\Z\). Put \(p_0=v(g)=\min\{p:g_p\ne0\}\) and
\(d=\deg_\ell g\). We seek polynomial coefficients \(u_p\) of
uniformly bounded degree, so the resulting series belongs to
\(\mathcal C((t^{1/e}))[\ell]\).

If \(Q\ne0\), write
\(\delta Q=at^{-b}+\sum_{-b<h<0} a_h t^h\) with \(a\ne0\),
\(b>0\) and only finitely many terms. Set \(u_r=0\) for
\(r<p_0+b\). For \(p=p_0,p_0+1/e,\ldots\) put
\[
 u_{p+b}=a^{-1}\left(
 g_p-(\partial_\ell+p+\alpha)u_p
             -\sum_{-b<h<0}a_h u_{p-h}\right).
\]
Every index on the right is smaller than \(p+b\).
No term below \(p_0\) can occur in the equation, and this recursion
solves it at all remaining powers. Polynomial differentiation cannot
increase degree, so \(\deg_\ell u_r\le d\) for all nonzero \(u_r\).

If \(Q=0\), the equation decouples as
\((\partial_\ell+p+\alpha)u_p=g_p\). For \(c=p+\alpha\ne0\) set
\[
 u_p=\sum_{j=0}^d(-1)^j c^{-j-1}\partial_\ell^j g_p .
\]
Applying \(\partial_\ell+c\) cancels successive terms and leaves
\(g_p\) since \(\partial_\ell^{d+1}g_p=0\). At the single possible
index with \(c=0\) set
\[
 u_p=\sum_{j=0}^d [\ell^j]g_p\,\frac{\ell^{j+1}}{j+1}.
\]
This fixes the integration constant at zero. The degree bound is
now \(d+1\), and all indices below \(p_0\) have zero coefficient.
Summing the finitely many primitives proves the lemma.
\end{proof}

The scalar reduction in the next proof uses the cyclic vector
construction of Katz \cite[Theorem~2]{KatzCV}. Over our field it
suffices to choose one constant \(c\) for which substitution of
\(t-c\) leaves the cyclic determinant nonzero.

\begin{lemma}\label{form:existence}
Every system \(\partial_t Y=M_tY\) of size \(r\ge1\) over
\(\mathcal C((t))\) has a fundamental matrix with entries in
\(\mathfrak B_{\mathcal C}\), invertible over \(\mathfrak S_{\mathcal C}\).
\end{lemma}
\begin{proof}
We first reduce the system to one scalar equation. For a row \(b\)
define \(\nabla b=\partial_t b+bM_t\). Thus
\(\partial_t(bY)=(\nabla b)Y\) on solution columns.
Adjoin an indeterminate \(u\) with \(\partial_tu=1\) and put
\(b(u)=\sum_{j=0}^{r-1}b_j u^j/j!\). By the product rule
\[
 (\nabla^i b)(0)=\sum_{j=0}^i\binom{i}{j}\nabla^{i-j}b_j
        \qquad(0\le i<r).
\]
Since the last term is \(b_i\), choose the \(b_i\) successively to
make this value the row \(e_{i+1}^{\mathsf T}\).
The determinant with rows \(b(u),\nabla b(u),\ldots,\nabla^{r-1}b(u)\)
is a polynomial in \(u\) with constant coefficient one. Substitution
\(u=t-c\) commutes with \(\partial_t\). The distinct choices
\(c\in\mathcal C\) yield distinct elements \(t-c\) of the coefficient
field, only finitely many of which are roots of the determinant.
Choose a nonroot and denote the resulting row by \(b\) and the
invertible matrix of rows by \(S\).

Write \(\nabla^r b=\sum_{i=0}^{r-1}d_i\nabla^i b\). Then \(SY\)
is the column of \(y=bY\) and its first \(r-1\) derivatives, and
\(y\) satisfies
\[
 \partial_t^r y=\sum_{i=0}^{r-1}d_i\partial_t^i y .
\]
Conversely the derivative column of any such \(y\) is carried by
\(S^{-1}\) to a solution of the system. Indeed its companion matrix
is \((\partial_t S+SM_t)S^{-1}\) by the row recursion.
The identity
\(\partial_t^i=t^{-i}\delta(\delta-1)\cdots(\delta-i+1)\)
for \(i\ge1\) writes this equation in powers of \(\delta\) without
altering its order.

We now prove by induction that any scalar operator \(P\) of order
\(n\ge1\) over \(\mathcal P_{\mathcal C}\) has \(n\) solutions in
\(\mathfrak B_{\mathcal C}\) independent over \(\mathcal C\).
The solution \(y_0\) of Lemma~\ref{fs:scalar} proves the base case.
It is a unit since its monomial and the Puiseux series of constant
term one are both invertible. Its logarithmic derivative
\(v_0=\delta y_0/y_0\) lies in \(\mathcal P_{\mathcal C}\) by
\eqref{df:derivations}. Successively subtracting left multiples
of \(\delta-v_0\) to cancel the highest remaining power of \(\delta\)
gives \(P=P_1(\delta-v_0)+a\) with scalar remainder \(a\). Application
to \(y_0\) gives \(a=0\). For \(n>1\) apply induction to the
order \(n-1\) operator \(P_1\), obtaining independent solutions
\(f_1,\ldots,f_{n-1}\). By Lemma~\ref{df:primitive} choose \(u_i\)
with \(\delta u_i=f_i/y_0\) and put \(y_i=y_0u_i\). Then
\[
 (\delta-v_0)y_i=y_0\delta u_i=f_i,\qquad Py_i=0.
\]
Applying \(\delta-v_0\) to a constant linear relation among the
\(y_i\), including \(y_0\), shows first that all coefficients with
\(i\ge1\) vanish, then that the coefficient of \(y_0\) vanishes.

By Lemma~\ref{form:constants}, \(\mathcal C\) is the full field of
\(\partial_t\)-constants of \(\mathfrak S_{\mathcal C}\). The
Wronskian of these solutions is therefore nonzero. To recall the
criterion, divide every function by the first nonzero function
\(y_0\). The product rule factors \(y_0^n\) out of the determinant
by a triangular row transformation. Expansion along the resulting
first column gives the Wronskian of the \(n-1\) derivatives
\(\partial_t(y_i/y_0)\). A constant relation among these derivatives
would integrate to a constant relation among the original functions.
Induction from one function proves the criterion. Applying it with
\(n=r\) and multiplying the Wronskian matrix on the left by
\(S^{-1}\) gives the asserted fundamental matrix.
\end{proof}

\section{An arithmetic property of the diagonal moment}\label{appendix:integer}

For integers \(a>d+1\) put \(A=a-d+1\). As seen in the proof of
Lemma~\ref{mom:sign}, the normalized moment \(M_d(a,a)/(d(d-1))\)
is the integral \(I(h,i,j,k,\ell)\) of Rhin and Viola
\cite[Eq.~(1.4)]{RV} with
\[
 (h,i,j,k,\ell)=(0,A-1,A-1,0,2A+d-3).
\]
Since \(i+j-\ell=1-d<0\), the criterion of Krattenthaler and
Rivoal \cite[Theorem~8]{KR} gives rationality, also immediate
from the finite sum. Proposition~\ref{res:critical} requires the
exclusion of one particular rational value. We prove this here.

\begin{lemma}\label{mom:integer}
If \(d\ge2\) is even and \(a>d+1\) is an integer, then
\[
 M_d(a,a)=
 \sum_{\substack{i,j\ge1\\i+j\le d}}
 \frac{(d)_{i+j}}{(a-1)_i(a-1)_j}\ne2 ,
 \qquad (z)_j=\prod_{h=0}^{j-1}(z-h).
\]
\end{lemma}

\begin{proof}
\emph{A strictly decreasing function.}
Put \(n=d-2\), \(B=(n+1)(n+2)\), and \(A=a-d+1\).
The integers in question have \(A\ge3\). For real \(A>0\) set
\[
 \mathcal M(A)=B\int_0^1\!\!\int_0^1 (uv)^{A-1}
             \big[1-(1-u)(1-v)\big]^n\,du\,dv .
\]
The integral converges by comparison with \(B/A^2\). The integrand
decreases strictly in \(A\) at every point of the open square.
Consequently \(\mathcal M\) decreases strictly as well.

For \(a>d+1\), the substitutions \(y=1/u,\ z=1/v\) transform the
integral into
\[
 B\int_1^\infty\!\!\int_1^\infty
       y^{-a}z^{-a}(y+z-1)^n\,dy\,dz=M_d(a,a),
\]
as in \eqref{mom:int}. To see the equality directly, expand
\((1+(y-1)+(z-1))^n\). The term of bidegree \((i-1,j-1)\)
in \(y-1,z-1\) has coefficient
\((n)_{i+j-2}/((i-1)!(j-1)!)\). Integrating by parts gives
\[
 \int_1^\infty y^{-a}(y-1)^{i-1}\,dy
       =\frac{(i-1)!}{(a-1)_i}.
\]
Since \(B(n)_{i+j-2}=(d)_{i+j}\), the finite sum is the stated moment.

\emph{Bounds with integer coefficients.}
Write \(D_j(A)=\prod_{h=0}^j(A+h)^2\). Define the following
polynomials for \(0\le j\le n\), with the recursions starting at \(j=1\),
\begin{equation}\label{dm:rec}
 \begin{aligned}
 h_0&=B, &h_j&=-j(n-j+1)h_{j-1},\\
 F_0&=B-2A^2, &F_j&=(A+j)^2F_{j-1}+h_j.
 \end{aligned}
\end{equation}
In fact \(h_j=(-1)^j j!(n)_jB\). The integral of the \(j\)-th
binomial term in \(\mathcal M\), including its factor \(B\), equals
\[
 (-1)^jB\binom nj
 \left(\int_0^1 u^{A-1}(1-u)^j\,du\right)^2
 =\frac{h_j}{D_j(A)}.
\]
Here integration by parts gives the integral inside the square as
\(j!/\prod_{h=0}^j(A+h)\). Thus
\[
 \frac{F_j}{D_j}=-2+\sum_{i=0}^j\frac{h_i}{D_i},
 \qquad \mathcal M(A)-2=\frac{F_n}{D_n}.
\]
For \(n\ge4\) the third and fourth derivatives of \((1-x)^n\)
on \([0,1]\) have signs \(\le0\) and \(\ge0\), respectively.
Taylor's formula at zero therefore bounds \((1-x)^n\) from above
by its quadratic polynomial and from below by its cubic polynomial.
Taking \(x=(1-u)(1-v)\) and integrating against the positive weight gives
\begin{equation}\label{dm:bounds}
       \frac{F_3}{D_3}\le\mathcal M(A)-2\le\frac{F_2}{D_2}.
\end{equation}

\emph{The interval for \(n\ge20\).}
For \(k=8,12\) put \(S_k=(n^2+n+k)/2\) and \(A_k=\sqrt{S_k}\).
We prove
\begin{equation}\label{res:bracket}
              \mathcal M(A_8)>2>\mathcal M(A_{12}).
\end{equation}
By \eqref{dm:bounds} it suffices to check the signs of
\(F_3(A_8)\) and \(F_2(A_{12})\). We record the arithmetic in
detail because the leading powers of \(n\) cancel in the upper bound.
For fixed \(k\), write \(S=S_k\) and reduce \(F_j\) using \(A^2=S\),
so \(F_j(A_k)=p_j+q_jA_k\). Multiplying by
\(S+j^2+2jA\) in \eqref{dm:rec} gives
\[
 \begin{aligned}
 (p_0,q_0)&=(2n+2-k,0),\\
 p_j&=(S+j^2)p_{j-1}+2jS q_{j-1}+h_j,\\
 q_j&=2jp_{j-1}+(S+j^2)q_{j-1}.
 \end{aligned}
\]
The first step gives \(p_1=(S+1)(2n+2-k)-nB\) and
\(q_1=4n+4-2k\). At the next step \(h_2=2n(n-1)B\).
For \(k=12\) this yields
\[
 \begin{aligned}
 2p_2&=-3n^4+24n^3-271n^2+174n-2360,\\
 q_2&=2n^3-36n^2+58n-480.
 \end{aligned}
\]
For \(k=8\) the same step followed by \(h_3=-6n(n-1)(n-2)B\)
gives
\[
 \begin{aligned}
 2p_2&=-n^4+24n^3-141n^2+122n-864,\\
 q_2&=2n^3-24n^2+46n-216,\\
 4p_3&=-n^6+23n^5-407n^4+1181n^3\\
     &\qquad{}-8752n^2+4036n-43200,\\
 q_3&=n^5-14n^4+109n^3-820n^2+856n-5400.
 \end{aligned}
\]
Writing \(w=n-20\ge0\) shows that the coefficients of \(A_k\)
in the two desired remainders are positive, since
\[
 \begin{aligned}
 q_2\big|_{k=12}&=2w^3+84w^2+1018w+2280,\\
 q_3\big|_{k=8}&=w^5+86w^4+2989w^3+52120w^2\\
              &\qquad{}+450856w+1515720 .
 \end{aligned}
\]
We can therefore replace \(A_{12}\) by an upper bound and \(A_8\)
by a lower bound. The bounds follow on squaring from
\[
 (3n/4+1)^2-S_{12}=n^2/16+n-5>0,\qquad
 S_8-(2n/3)^2=n^2/18+n/2+4>0 .
\]
For the first remainder this gives
\[
 F_2(A_{12})\le p_2+(3n/4+1)q_2
              =-13n^3-128n^2-215n-1660<0 .
\]
For the second,
\[
 \begin{aligned}
 12F_3(A_8)&\ge12p_3+8nq_3=P(n),\\
 P(n)&=5n^6-43n^5-349n^4-3017n^3\\
     &\qquad{}-19408n^2-31092n-129600 .
 \end{aligned}
\]
Indeed \(P(20)=93909360>0\), and \(P(n)/n^5\) is strictly
increasing for \(n>0\). Its linear term has positive slope and
every inverse power has a negative coefficient. This proves
\eqref{res:bracket}.

If \(\mathcal M(A)=2\), strict decrease forces \(A_8<A<A_{12}\).
For integral \(A\) the even integer \(2A^2-n(n+1)\) is then strictly
between \(8\) and \(12\), hence equals \(10\). It follows that
\[
                  8A^2-(2n+1)^2=39 .
\]
Modulo three this says \(A^2+(2n+1)^2\equiv0\). The only squares
modulo three are \(0,1\), so both \(A\) and \(2n+1\) are multiples
of three. The left side is now divisible by nine, whereas \(39\)
is not.

\emph{The finite range.}
For \(d=2\), \(\mathcal M(A)=2/A^2\le1/2\) for \(A\ge2\).
For the other even \(d\le20\), the table gives consecutive integers
bracketing the level \(2\), with \(m(A)=\lfloor100\mathcal M(A)\rfloor\).
\[
 \begin{array}{c|rrrrrrrrr}
 d&4&6&8&10&12&14&16&18&20\\ \hline
 A_{\mathrm{lo}}&2&3&4&6&7&9&10&11&13\\
 m(A_{\mathrm{lo}})&241&266&284&216&234&201&216&228&206\\
 m(A_{\mathrm{lo}}+1)&118&161&193&164&184&166&181&194&180
 \end{array}
\]
For an explicit integer calculation of each entry start with
\((U,V,H)=(B,A^2,B)\). For \(j=1,\ldots,n\) replace the triple
simultaneously by
\[
 \big((A+j)^2U-j(n-j+1)H,\ (A+j)^2V,\ -j(n-j+1)H\big).
\]
Induction using \eqref{dm:rec} gives
\((U,V,H)=(F_j+2D_j,D_j,h_j)\) after step \(j\). At the last step
the entry is the integer \(m\) such that
\(mV\le100U<(m+1)V\). For example, at \(d=4,\ A=2\) one obtains
\[
 (12,4,12)\longmapsto (84,36,-24)\longmapsto (1392,576,48),
 \qquad m=241.
\]
For the closest lower endpoint to the level \(2\) in the table,
\(d=14,\ A=9\), the reduced fraction is
\(5305234043/2629090800\), strictly between \(201/100\) and
\(202/100\). In every column the first value of \(m\) exceeds
\(200\) and the second is below \(200\). Strict decrease excludes
equality at every integer.
\end{proof}

\section*{Acknowledgment of AI assistance}
The author used ChatGPT in this work.The author takes full responsibility for the content of the paper.


\begin{thebibliography}{99}
\raggedright
\bibitem{AM}
K.~Akutagawa and S.~Maeta,
\emph{Biharmonic properly immersed submanifolds in Euclidean spaces},
Geom. Dedicata \textbf{164} (2013), 351--355.
\doi{10.1007/s10711-012-9778-1}.

\bibitem{BHH}
A.~Bachmayr, D.~Harbater and J.~Hartmann,
\emph{Differential Galois groups over Laurent series fields},
Proc. Lond. Math. Soc. (3) \textbf{112} (2016), no.~3, 455--476.
\doi{10.1112/plms/pdv070}.

\bibitem{Survey}
B.-Y.~Chen,
\emph{Recent developments of biharmonic conjecture and modified
biharmonic conjectures}, in \emph{Pure and Applied Differential
Geometry---PADGE 2012}, Shaker Verlag, 2013, 81--90.
\arxiv{1307.0245}.

\bibitem{Chen19}
B.-Y.~Chen,
\emph{Chen's biharmonic conjecture and submanifolds with parallel
normalized mean curvature vector},
Mathematics \textbf{7} (2019), no.~8, Paper No.~710.
\doi{10.3390/math7080710}.

\bibitem{CI}
B.-Y.~Chen and S.~Ishikawa,
\emph{Biharmonic surfaces in pseudo-Euclidean spaces},
Mem. Fac. Sci. Kyushu Univ. Ser.~A Math. \textbf{45} (1991),
no.~2, 323--347.
\doi{10.2206/kyushumfs.45.323}.

\bibitem{CFL_SW}
S.~Chen, R.~Feng, Z.~Li, M.~F.~Singer and S.~M.~Watt,
\emph{Telescopers for differential forms with one parameter},
Selecta Math. (N.S.) \textbf{30} (2024), no.~3, Paper No.~36, 23~pp.
\doi{10.1007/s00029-024-00926-6}.

\bibitem{Dre}
T.~Dreyfus,
\emph{A density theorem in parametrized differential Galois theory},
Pacific J. Math. \textbf{271} (2014), no.~1, 87--141.
\doi{10.2140/pjm.2014.271.87}.

\bibitem{FHYhyp}
Y.~Fu, M.-C.~Hong and D.~Yang,
\emph{Biharmonic hypersurfaces in space forms},
preprint, 2026. \arxiv{2610.04165}.

\bibitem{FHY}
Y.~Fu, M.-C.~Hong and D.~Yang,
\emph{Biharmonic submanifolds in nonpositive space forms},
preprint, 2026. \arxiv{2611.04159}.

\bibitem{KatzCV}
N.~M.~Katz,
\emph{A simple algorithm for cyclic vectors},
Amer. J. Math. \textbf{109} (1987), no.~1, 65--70.
\doi{10.2307/2374551}.

\bibitem{Ked}
K.~S.~Kedlaya,
\emph{Good formal structures for flat meromorphic connections, I: Surfaces},
Duke Math. J. \textbf{154} (2010), no.~2, 343--418.
\doi{10.1215/00127094-2010-041}.

\bibitem{KR}
C.~Krattenthaler and T.~Rivoal,
\emph{How can we escape Thomae's relations?}
J. Math. Soc. Japan \textbf{58} (2006), no.~1, 183--210.
\doi{10.2969/jmsj/1145287098}.

\bibitem{Maeta}
S.~Maeta,
\emph{Biharmonic rotational surfaces in the four-dimensional Euclidean
space are minimal}, preprint, 2026. \arxiv{2605.09587}.

\bibitem{MaetaWI}
S.~Maeta,
\emph{Biharmonic Wintgen ideal submanifolds in Riemannian manifolds
of constant sectional curvature}, preprint, 2026.
\arxiv{2606.25791v2}.

\bibitem{Ost}
A.~Ostrowski,
\emph{Sur les relations alg\'ebriques entre les int\'egrales ind\'efinies},
Acta Math. \textbf{78} (1946), 315--318.
\doi{10.1007/BF02421605}.

\bibitem{vdPS}
M.~van der Put and M.~F.~Singer,
\emph{Galois Theory of Linear Differential Equations},
Grundlehren der mathematischen Wissenschaften, vol.~328,
Springer, Berlin, 2003.
\doi{10.1007/978-3-642-55750-7}.

\bibitem{RV}
G.~Rhin and C.~Viola,
\emph{On a permutation group related to \(\zeta(2)\)},
Acta Arith. \textbf{77} (1996), no.~1, 23--56.
\doi{10.4064/aa-77-1-23-56}.

\bibitem{Wang}
Z.~Wang,
\emph{Minimality and nonlinear spectral rigidity of hypersurfaces
in real space forms}, preprint, 2026. \arxiv{2610.00214}.

\bibitem{YuPair}
J.-D.~Yu,
\emph{Notes on Calabi--Yau ordinary differential equations},
Commun. Number Theory Phys. \textbf{3} (2009), no.~3, 475--493.
\doi{10.4310/CNTP.2009.v3.n3.a2}.
\end{thebibliography}
\end{document}